\documentclass[10pt,reqno]{amsart}

\ifdefined\XeTeXversion\else
  \usepackage[T1]{fontenc}
  \usepackage[utf8]{inputenc}
  \usepackage{lmodern}
\fi
\usepackage{amsmath,amssymb,amsthm,mathtools,mathrsfs}
\usepackage{cite}
\usepackage{enumerate}
\ifdefined\XeTeXversion\else\usepackage{microtype}\fi
\usepackage[
  colorlinks=true,
  linkcolor=blue,
  citecolor=black,
  urlcolor=black,
]{hyperref}

\hypersetup{
  pdftitle={Banach space with KMP but without RNP},
  pdfauthor={Longfa Sun and Yinghua Sun}
}
\ifdefined\XeTeXversion
  \AtBeginDvi{}
\else
  \ifdefined\pdfpagewidth
    \pdfpagewidth=\paperwidth
    \pdfpageheight=\paperheight
  \fi
\fi
\calclayout
\numberwithin{equation}{section}

\newtheorem{maintheorem}{Theorem}
\newtheorem{problem}{Problem}

\newtheorem{theorem}{Theorem}[section]
\newtheorem{proposition}[theorem]{Proposition}
\newtheorem{lemma}[theorem]{Lemma}
\newtheorem{corollary}[theorem]{Corollary}
\theoremstyle{definition}

\theoremstyle{remark}
\newtheorem{remark}[theorem]{Remark}
\theoremstyle{plain}
\DeclareMathOperator{\rk}{rk}
\DeclareMathOperator{\arity}{arity}
\DeclareMathOperator{\ext}{ext}
\newcommand{\TV}{\mathrm{TV}}
\providecommand{\restriction}{\upharpoonright}
\newcommand{\headnote}[1]{\par\addpenalty{-250}\addvspace{7pt}\noindent\textbf{#1}\enspace\ignorespaces}
\newcommand{\KM}{Krein--Milman}
\newcommand{\RN}{Radon--Nikod\'ym}

\allowdisplaybreaks[1]
\makeatletter
\@ifundefined{subjclassname@2020}{%
  \@namedef{subjclassname@2020}{\textup{2020} Mathematics Subject Classification}%
}{}
\def\@settitle{\begin{center}
  \vspace{12pt}
  {\Large\bfseries\@title\par}
\end{center}}
\makeatother

\begin{document}
\title[Banach space with KMP but without RNP]%
  {Banach space with KMP but without RNP}
\author[L. Sun]{Longfa Sun}
\address[L. Sun]{Hebei Key Laboratory of Physics and Energy Technology, School of Mathematics and Physics, North China Electric Power University, Baoding 071003, China}
\email{sun.longfa@ncepu.edu.cn}

\author{Yinghua Sun}
\address[Y. Sun]{School of Mathematical Sciences, Xiamen University, Xiamen 361005, China}
\email{sunak87@163.com}

\thanks{
This work is supported by the Fundamental Research Funds for the Central Universities (Grant No. 2025MS178).}

\renewcommand{\shortauthors}{L. Sun and Y. Sun}
\date{}


\begin{abstract}
We give a negative answer to a question of J.~Diestel concerning the relation between the \KM\ and \RN\ properties. More precisely, we construct a separable real Banach space $X$ with separable dual which has the \KM\ property and fails the \RN\ property. We also show that $X$ contains a nonempty closed bounded convex set $Y$ such that $\ext Y$ contains a dense $G_\delta$ subset of $Y$ and
\[
 Y\cap\ext\bigl(\overline Y^{w^*}\bigr)=\varnothing,
\]
where the weak-star closure is taken in $X^{**}$. The failure of the \RN\ property is witnessed by a vector measure on the Cantor space. To establish the \KM\ property, we use a family of ordered trees to modify a barycenter in successive steps. At each step, we control the sum of the absolute values of the associated functions.
\end{abstract}
\maketitle
\begingroup
\setlength{\parskip}{5pt}
\tableofcontents
\endgroup
\clearpage

\section{Introduction}\label{sec:1}

The \KM\ and \RN\ properties arose from two classical problems in functional analysis. The first concerns the description of convex sets by their extreme points. The second concerns the representation of vector measures by integrable functions. In 1940, Krein and Milman \cite{KM40} proved that every nonempty compact convex subset of a Hausdorff locally convex space is the closed convex hull of its extreme points. For a reflexive Banach space $X$, their theorem applies to every nonempty closed bounded convex subset of $X$. Indeed, such a set is weakly compact, and the weak and norm closures of a convex set coincide.

In the same year, Dunford and Pettis \cite{DunP} established the \RN\ theorem for measures with values in a separable dual space. In 1943, Phillips \cite{Phil} obtained the corresponding result for reflexive spaces. Thus reflexive spaces provided an early instance in which the two conclusions hold simultaneously.

Throughout this paper, all Banach spaces are real. For a Banach space $X$, let $\mathscr C(X)$ be the family of all nonempty closed bounded convex subsets of $X$. Given $D\in\mathscr C(X)$, recall that $x\in D$ is an \emph{extreme point} of $D$ if
\[
 u,v\in D,\qquad x=\frac{u+v}{2}\quad\Longrightarrow\quad u=v=x.
\]
We denote the set of all extreme points of $D$ by $\ext D$. The space $X$ has the \emph{\KM\ property} (KMP) if
\[
 D=\overline{\operatorname{conv}}^{\|\cdot\|}(\ext D)
 \qquad\text{for every }D\in\mathscr C(X).
\]
The space $X$ has the \emph{\RN\ property} (RNP) if, for every finite positive measure space $(\Omega,\Sigma,\nu)$ and every countably additive measure $m:\Sigma\to X$ satisfying
\[
 m\ll\nu\qquad\text{and}\qquad |m|(\Omega)<\infty,
\]
there exists a Bochner integrable function $g\in L^1(\nu;X)$ such that
\[
 m(E)=\int_E g\,d\nu\qquad(E\in\Sigma).
\]
Here $|m|$ denotes the variation of $m$.

In 1966, Lindenstrauss \cite{Lin66} proved that $\ell_1$ has KMP. In the same year, Bessaga and Pe{\l}czy\'nski \cite{BP66} extended this result to all separable dual spaces. This gives a second class of spaces with both properties. The case of $\ell_1$ already shows why one must go beyond weak compactness, since its closed unit ball is not weakly compact.

The connection between RNP and the geometry of convex sets became clearer through the study of dentability. For $D\in\mathscr C(X)$, $x^*\in X^*$ and $\eta>0$, put
\[
 S(D,x^*,\eta)=\{x\in D:x^*(x)>\sup_D x^*-\eta\}.
\]
Such a set is called a \emph{slice} of $D$. We say that $D$ is \emph{dentable} if it has slices of arbitrarily small diameter. Rieffel introduced dentability and proved that dentability of every nonempty bounded subset of $X$ implies RNP \cite[p.~78]{Phelps}. Maynard \cite{May} obtained a characterization in terms of $\sigma$-dentability. Davis and Phelps \cite{DP} and, independently, Huff \cite{Huff} proved the converse of Rieffel's result. In particular,
\[
 X\text{ has RNP}\iff
 \inf_{\substack{x^*\in X^*\\ \eta>0}}\operatorname{diam}S(D,x^*,\eta)=0
 \quad\text{for every }D\in\mathscr C(X).
\]
It suffices to consider closed convex hulls. Indeed, passing from a bounded set to its closed convex hull preserves the supremum of each functional. Moreover, each slice of the hull restricts to a slice of the original set. Another characterization, due to Chatterji \cite{Chat}, is that every $L^1$-bounded $X$-valued martingale converges almost surely in norm.

These results suggest that one should compare the existence of extreme points with the existence of slices of small diameter. In 1972, J.~Diestel asked whether KMP and RNP are equivalent (see Phelps \cite[p.~78]{Phelps}).\footnote{For the date, we follow Diestel and Uhl, \href{https://doi.org/10.1090/surv/015}{\emph{Vector Measures}} (1977), p.~209. They also record the question as \href{https://doi.org/10.1216/RMJ-1976-6-1-1}{Problem~8} in Rocky Mountain J. Math. \textbf{6} (1976), p.~23, referring to the January 1973 version of their survey (p.~1). Huff and Morris \cite[p.~157]{HM76} give January 1973. See also the reference to Diestel's Kent State lecture notes in \cite[p.~90, reference~7]{Phelps}. W.~J.~Davis states the implication $\mathrm{KMP}\Rightarrow\mathrm{RNP}$ as Problem~1 in his \href{https://www.numdam.org/article/SAF_1973-1974____A1_0.pdf}{S\'eminaire Maurey--Schwartz expos\'e} (1973--74, no.~0, p.~0.10). On pp.~0.7 and 0.11, he refers to notes of Diestel dated 1972.}
Lindenstrauss proved the implication
\[
 \mathrm{RNP}\quad\Longrightarrow\quad\mathrm{KMP}.
\]
His proof is reproduced in \cite[Theorem~2]{Phelps}. Thus the question reduces to the following problem.

\begin{problem}\label{prob:A}
Does every Banach space with the \KM\ property have the \RN\ property?
\end{problem}

To see what is at issue in Problem~\ref{prob:A}, let us compare two refinements of the notion of an extreme point. A point $x\in D$ is \emph{strongly exposed} by $x^*\in X^*$ if $x^*(x)=\sup_D x^*$ and
\[
 x_n\in D,\quad x^*(x_n)\longrightarrow x^*(x)
 \quad\Longrightarrow\quad \|x_n-x\|\longrightarrow0 .
\]
Phelps \cite[Theorem~9]{Phelps} proved that $X$ has RNP if and only if every $D\in\mathscr C(X)$ is the norm-closed convex hull of its strongly exposed points. Thus one may ask whether, in the definition of KMP, the extreme points can always be replaced by the strongly exposed points \cite[p.~89]{Phelps}.

There is also a formulation in terms of a single point of each set. By a result of Lindenstrauss \cite{Lin66}, it suffices for KMP that each $D\in\mathscr C(X)$ have an extreme point. Identify $X$ with its canonical image in $X^{**}$. A point of $D$ is a \emph{preserved extreme point} if it is extreme in the weak-star closure of $D$ in $X^{**}$. Bourgain \cite[Corollary~4]{B78} characterized RNP in terms of these points. The two results can be written as follows.
\[
 \begin{aligned}
 X\text{ has KMP}&\iff \ext D\ne\varnothing
 &&(\forall D\in\mathscr C(X)),\\
 X\text{ has RNP}&\iff D\cap\ext\bigl(\overline D^{w^*}\bigr)\ne\varnothing
 &&(\forall D\in\mathscr C(X)).
 \end{aligned}
\]
The requirement that the assertion hold for \emph{every} $D$ is essential. For instance, finding a single set with extreme points and no preserved extreme point only proves that the ambient space fails RNP.

Problem~\ref{prob:A} has an affirmative answer for several important classes of Banach spaces. Huff and Morris \cite{HM} settled the problem for dual Banach spaces. Bourgain and Talagrand \cite{BT} proved the equivalence for Banach lattices, and Schachermayer \cite{S85} established it for Banach spaces isomorphic to their squares. More recently, Aliaga, Gartland, Petitjean and Proch\'azka \cite{AGPP} showed that the Lipschitz-free space over a metric space $M$ has KMP if and only if it has RNP. Both properties are equivalent in this case to pure $1$-unrectifiability of the completion of $M$.

One may also ask the same question for an individual closed bounded convex set. A set $D\in\mathscr C(X)$ has KMP if each nonempty closed convex subset of $D$ is the closed convex hull of its extreme points. It has RNP if each such subset is dentable.
Ghoussoub, Godefroy and Maurey developed ideas of Bourgain and introduced the notion of strong regularity (see \cite[p.~2]{Ros} and \cite{GGMS}). A set $D$ is \emph{strongly regular} if, for every nonempty convex subset $H$ of $D$ and every $\varepsilon>0$, there exist slices $S_1,\ldots,S_n$ of $H$ and numbers $\beta_j\ge0$ such that
\[
 \sum_{j=1}^n\beta_j=1,\qquad
 \operatorname{diam}\Bigl(\sum_{j=1}^n\beta_j S_j\Bigr)<\varepsilon.
\]
Schachermayer \cite{S87} proved the equivalence of KMP and RNP for strongly regular closed bounded convex sets. Suppose that $D$ is non-dentable and that each slice of $D$ contains convex combinations of slices of $D$ of arbitrarily small diameter. By Rosenthal's theorem \cite[Theorem~2]{Ros}, $D$ then contains a nonempty closed convex non-dentable subset $W$ on which the weak and norm topologies coincide. If $x\in\ext W$, then $x$ is also a point of weak-to-norm continuity on $W$. By the theorem of Lin, Lin and Troyanski \cite{LLT}, $x$ would be a denting point of $W$. Hence $W$ would have slices of arbitrarily small diameter containing $x$. Thus $\ext W=\varnothing$.

For a closed bounded convex set with KMP in a separable Banach space, L\'opez-P\'erez and Medina \cite{LM} proved that strong regularity is equivalent to the convex point of continuity property. The latter means that each nonempty closed convex subset has a point of continuity for the identity map from the weak topology to the norm topology. For a recent discussion of Problem~\ref{prob:A} in the general case, we refer to Dantas, Doucha, Jung and Raunig \cite[pp.~42--43]{DDJR}.

We give a negative answer to Problem~\ref{prob:A}. More precisely, we prove the following theorem.\nopagebreak[4]

\begin{maintheorem}\label{thm:1}
There exists a separable real Banach space $X$ with separable dual such that
\[
 X\text{ has the \KM\ property and fails the \RN\ property.}
\]
\end{maintheorem}

Since KMP and RNP are isomorphic invariants, the space in Theorem~\ref{thm:1} is isomorphic to no dual space, Banach lattice or Lipschitz-free space, and $X\not\simeq X\oplus X$. Its dual, however, has RNP. Indeed, by the results of Uhl and Stegall \cite[Theorems~A and~2]{Ste},
\[
 X^*\text{ has RNP}
 \iff
 E^*\text{ is separable for every separable closed subspace }E\subset X,
\]
and each such $E^*$ is a quotient of the separable space $X^*$.

The construction also gives an example at the level of a single convex set. In the space $X$ of Theorem~\ref{thm:1}, there are a set $Y\in\mathscr C(X)$ and a dense $G_\delta$ subset $Y_0$ of $Y$ such that
\[
 Y_0\subset\ext Y,\qquad Y\cap\ext\bigl(\overline Y^{w^*}\bigr)=\varnothing.
\]
Thus even a norm-dense set of extreme points need not supply a single preserved extreme point. Moreover, the diameters of all convex combinations of slices of $Y$ have a common positive lower bound. Hence $Y$ fails strong regularity. Since $Y$ has KMP by Theorem~\ref{thm:1}, the result of L\'opez-P\'erez and Medina \cite{LM} shows that $Y$ also fails the convex point of continuity property.

\subsection*{Outline of the proof}
Argyros and Deliyanni \cite[preprint, Section~1.b and Proposition~1.5]{AD} constructed a space $E$ with separable dual. The space $E$ fails RNP, yet KMP and RNP are equivalent on its closed bounded convex subsets. We use a related interpolation construction. The choice of the auxiliary norm is central to obtaining KMP on the whole space.

Let $K=\{0,1\}^{\mathbb N}$ carry the fair product measure $\lambda$, and let $M(K)$ be the space of finite signed Borel measures with the total variation norm. In Section~\ref{sec:2}, we use clopen step functions on $K$ to define a Banach space $Z$ and an injective contraction
\[
 b:M(K)\longrightarrow Z^{**},\qquad
 (b\mu)(\phi)=\int_K\phi\,d\mu
 \quad(\phi\text{ a clopen step function}).
\]
We apply the interpolation method of Davis, Figiel, Johnson and Pe{\l}czy\'nski \cite[Section~2, Lemma~1]{DFJP} with scales adapted to the norm of $Z$. This gives a continuous linear injection $J:X\to Z$ that takes closed bounded convex sets to closed sets. Identifying $X$ with its image under $J$, we obtain an $X$-valued measure
\[
 \mathbf m(U)=b(\mathbf1_U\lambda),\qquad
 |\mathbf m|(U)\le\Bigl(\sum_{n\ge1}n^{-3/2}\Bigr)^{1/2}\lambda(U)
 \quad(U\subset K\text{ Borel}).
\]
A density $g$ would satisfy $(Jg(t))(\mathbf1_{I_s(t)})=1$ for almost every $t$ and all $s$, where $I_s(t)$ is the cylinder of depth $s$ containing $t$. These evaluations tend to zero for every element of $Z$. Thus $X$ fails RNP.

The set $Y$ just mentioned is obtained by taking the images of probability densities. More precisely, with the above identification, we put
\[
 Y=\overline{\{b(f\lambda): f\ge0,\ \|f\|_1=1\}}^{\|\cdot\|_X}.
\]
For slices $S_1,\ldots,S_n$ of $Y$, Remark~\ref{rem:2.3} gives
\[
 \operatorname{diam}_X\Bigl(\sum_{j=1}^n\beta_j S_j\Bigr)\ge\frac1{\|J\|}
 \qquad\Bigl(\beta_j\ge0,\ \sum_{j=1}^n\beta_j=1\Bigr).
\]
We determine the extreme points of its weak-star closure and construct $Y_0$ in Appendix~\ref{sec:A}.

We turn to the proof of KMP. For later use, we recall the reduction to a set without extreme points (see \cite[Theorem~2.19 and Remark~2.20]{Pisier}). Suppose that KMP fails for a set $D\in\mathscr C(X)$ in the sense that
\[
 D\ne\overline{\operatorname{conv}}^{\|\cdot\|}(\ext D).
\]
If $\ext D=\varnothing$, we take $D_0=D$. Otherwise, by strict separation, we can choose $x\in D$ and $x^*\in X^*$ with
\[
 \eta:=x^*(x)-\sup_{u\in\ext D}x^*(u)>0.
\]
Put $R=1+\sup_{u\in D}\|u\|$. By the Bishop--Phelps theorem, there is a functional $u^*$ attaining its supremum on $D$ such that $\|u^*-x^*\|<\eta/(4R)$. Then
\[
 u^*(x)-\sup_{u\in\ext D}u^*(u)
 \ge\eta-2R\|u^*-x^*\|>\eta/2.
\]
Consequently, the nonempty closed face $D_0=\{u\in D:u^*(u)=\sup_Du^*\}$ is disjoint from $\ext D$. If a midpoint of two points of $D$ belongs to this face, both points maximize $u^*$ and hence belong to $D_0$. It follows that $\ext D_0\subset D_0\cap\ext D=\varnothing$. In either case, rescaling $D_0$ by a positive constant, we obtain
\[
 D_0\subset B_X,\qquad C:=J(D_0)\subset B_Z,\qquad
 C\in\mathscr C(Z),\qquad \ext C=\varnothing.
\]
Here we use the injectivity of $J$ and the closedness of $J(D_0)$ in $Z$.

For $y\in Z$ and $\psi\in Z^*$, write $y(\psi)=\psi(y)$. The scales in Section~\ref{sec:2} determine integers $k_i\to\infty$. For arbitrarily large $i$, we construct a point $y_i\in C$ and clopen step functions $\psi_1,\ldots,\psi_i$ such that
\begin{equation}\label{eq:1.1}
 \begin{aligned}
 y_i(\psi_h)&\ge\kappa,\qquad
 \|\psi_h\|_{Z^*}\le C_2 k_i &&(1\le h\le i),\\
 \sum_{h=1}^i|\psi_h(t)|&\le2 &&(t\in K).
 \end{aligned}
\end{equation}
The constants $\kappa>0$ and $C_2<\infty$ are independent of $i$. The point $y_i$ may depend on $i$, but all $i$ evaluations use this same point. Hence a single application of~\eqref{eq:2.6} gives a measure $\mu_i\in M(K)$ with
\[
 \|y_i-b\mu_i\|_{Z^{**}}\le k_i^{-5},
 \qquad \|\mu_i\|_{\TV}\le i^{3/4}.
\]
Summing before estimating the integral, we obtain
\begin{align*}
 \kappa i
 &\le y_i\Bigl(\sum_{h=1}^i\psi_h\Bigr)\\
 &\le \int_K\sum_{h=1}^i|\psi_h|\,d|\mu_i|
       +k_i^{-5}\sum_{h=1}^i\|\psi_h\|_{Z^*}
 \le 2i^{3/4}+C_2 i k_i^{-4}.
\end{align*}
Division by $i$ gives the contradiction
\[
 0<\kappa\le 2i^{-1/4}+C_2 k_i^{-4}\longrightarrow0.
\]
The proof of KMP therefore reduces to obtaining the two lines of~\eqref{eq:1.1} simultaneously.

To obtain the first line, we need a new function with a large value at a point close to the current point in the norm of $Z$. At a proposed barycenter $w$, two lists of functions give an exact cancellation,
\[
 s_u^+=w(F_u^+),\quad s_v^-=w(F_v^-)
 \quad\Longrightarrow\quad
 w(s_v^-F_u^+-s_u^+F_v^-)=0.
\]
This identity allows $\sum_u s_u^+$ to be large. We approximate the coefficients by rational numbers and arrange the pairs in a forest of $k_i$ ordered trees. The norm allows us to retain the plus list in any one tree. Lemma~\ref{lem:3.1} compares this forest with the other forests that enter the norm. Write $x_h$ for the input and $x'_h$ for the output at step $h$, before we move back to the dense set used in Section~\ref{sec:9}. We obtain
\[
 \|x'_h-x_h\|_Z\le\xi_i,\qquad i\xi_i\longrightarrow0.
\]

The second line of~\eqref{eq:1.1} concerns all points of $K$, including those where functions from different steps are large. In Section~\ref{sec:4}, we associate operators on measures with arrays labeled by tuples of points of $K$. The projections $P_\rho$ act on measures by taking their absolutely continuous parts with respect to $\rho$.

The choice of a representing law in Section~\ref{sec:5} reflects the assumption $\ext C=\varnothing$. In a space with RNP, Edgar's noncompact Choquet theorem \cite{Edg} represents points of a separable closed bounded convex set by probabilities giving full measure to its extreme points. Here Lemma~\ref{lem:5.1} represents each $x\in C$ by a law in $Z^{**}$ with
\[
 e_t\in\overline C^{w^*}\setminus Z\quad\chi\text{-almost surely},
 \qquad \int e_t\,d\chi(t)=x.
\]
The crucial feature is that the barycenter stays in $C$ under every change of probability by a density,
\[
 f\ge0,\quad \int f\,d\chi=1
 \quad\Longrightarrow\quad \int f(t)e_t\,d\chi(t)\in C.
\]
Both integrals are weak-star integrals in $Z^{**}$. We use the singular parts of approximating measures for $e_t$ to choose operators of least admissible tuple length $q$. For $q>1$, Section~\ref{sec:6} shows that failure of the required estimate would allow us to delete a coordinate, contrary to minimality. The case $q=1$ is treated directly. Section~\ref{sec:7} gives bounds on a common finite partition that remain usable when we change the point and its law.

Conditioning on a set of probability $1-\rho$, with $0\le\rho<1$, omits a part of the input. In Section~\ref{sec:8}, we restore it by applying the same affine map to every point of the subtree. For $0<\rho<1$, let $f^-$ denote the normalized density of the omitted part. The map on densities satisfies
\[
 \mathcal R(g)=(1-\rho)g+\rho f^-,
 \qquad
 \mathcal R\Bigl(\frac1n\sum_{j=1}^n g_j\Bigr)
 =\frac1n\sum_{j=1}^n\mathcal R(g_j).
\]
The averaging identities of Section~\ref{sec:3} thus hold for the full input. In Section~\ref{sec:9}, we iterate the construction, controlling the loss in each earlier evaluation until we reach $y_i=x'_i$. Appendix~\ref{sec:A} also shows why restriction to a nontrivial clopen set cannot be implemented by a bounded operator from $X$ to $Z$.

\section{The norm and the interpolation space}\label{sec:2}

\subsection{Arrays and scalar tests}

In this section, we construct the spaces $Z$ and $X$. We first define a countable family $\Gamma$ of clopen step functions on $K$. The norm of $b(f\lambda)$ in $Z$ will be given by
\[
 \|b(f\lambda)\|_Z=\sup_{\phi\in\Gamma}
 \left|\int_K\widehat\phi f\,d\lambda\right|
 \qquad(f\in L^1(\lambda)).
\]
For the construction of $\Gamma$, we shall need finite lists of functions. To each function in the list, we associate a point of $K^q$, called its label. The functions in $\Gamma$ are obtained by taking linear combinations of the entries of such lists. We specify the coefficients and the normalization $\phi\mapsto\widehat\phi$ below.

Let $\lambda$ be the fair product probability measure on $K=\{0,1\}^{\mathbb N}$, where $\mathbb N=\{1,2,\ldots\}$. For $s\ge1$, let $\mathcal F_s$ be the finite algebra generated by the first $s$ coordinates and $I_s(z)$ its atom containing $z$. We denote the product algebra on $K^q$ by $\mathcal F_s^q$ and the $j$th coordinate projection by $\pi_j$. For $U\subset K$, let
\[
 [U]_q:=\{\tau\in K^q:\tau_j\in U\text{ for at least one }j\}.
\]

For integers $q\ge1$ and $1\le d\le D$, an \emph{array} of arity $q$ with time interval $[d,D]$ is a finite list
\[
 U:=(u_a,\tau_a)_a,\quad u_a:K\to\mathbb Q,\quad \tau_a\in K^q.
\]
Each $u_a$ is $\mathcal F_D$-measurable, and each coordinate of $\tau_a$ is an eventually zero sequence. We allow repeated labels and the empty list. We require
\begin{equation}\label{eq:2.1}
 \sum_a|u_a(z)|\le1,\quad
 \sum_{a:\,\tau_a\notin[I_d(z)]_q}|u_a(z)|\le2^{-d}
 \quad(z\in K).
\end{equation}
We call the second sum in~\eqref{eq:2.1} the leakage at depth $d$. Thus, except for a sum of at most $2^{-d}$, each term $|u_a(z)|$ has a label with some coordinate in $I_d(z)$. A \emph{mask} on $U$ is a family $(b_a)_a$ of rational numbers in $[-1,1]$. It determines the \emph{scalar test}
\[
 \phi:=\sum_a b_a u_a,\quad b_a\in[-1,1]\cap\mathbb Q.
\]
We regard the array, its rank, its interval and the rule by which it is obtained as part of the definition of a test. In particular, two tests may be equal as functions and have different ranks or intervals. We call $d(\phi):=d$ the actual start of $\phi$ and $D(\phi):=D$ its end.

For a test of rank $r\ge0$ and arity $q$, we use the normalization
\[
 a(r,q):=(r+1)q,\quad \widehat\phi:=\frac{\phi}{a(r,q)}.
\]
In forming a test of rank $l>r$, we shall impose a restriction on how early a test $\phi$ of rank $r$ can be used. For this purpose, we associate to $\phi$ an integer $u_l(\phi)=u_l(U)\le d(\phi)$, called its \emph{usable start}. It is the same for all masks on $U$. Suppose that all tests of rank less than $l$ and their usable starts have been defined. For $1\le s\le D$, let $\mathcal A_l(s,D)$ be the set of all finite sums
\[
 \sum_h c_h\widehat\phi_h,\quad c_h\in\mathbb Q,\quad
 \sum_h|c_h|\le1,\quad \rk\phi_h<l,\quad
 u_l(\phi_h)\ge2s,\quad D(\phi_h)\le D.
\]
We include the empty sum. In particular, $\mathcal A_l(s,D)$ is closed under rational absolutely convex combinations.

\subsection{Two operations}

We fix the number of rounds $R_m$ and the number of slots per round $N_m$ by
\begin{equation}\label{eq:2.2}
 R_1:=100,\quad N_m:=R_m^{100},\quad R_{m+1}:=N_m^{100}.
\end{equation}
An increasing sequence $(k_i)$ chosen below will determine a nondecreasing integer-valued function $G$ with
\[
 1\le G(s)\le s^{\frac{1}{10}},\quad G(s)\to\infty.
\]

At rank zero, we take precisely the single-entry arrays of arity one
\[
 (\mathbf1_{I_d(z)},\tau),\quad \tau\in I_d(z),\quad [d,D]=[d,d],
\]
with $\tau$ eventually zero as above. At each positive rank $r$, we use the following two rules.

\headnote{Rule G.}
We admit an array satisfying~\eqref{eq:2.1} at $[d,D]$ if every scalar test $\phi$ on the array satisfies
\[
 \phi\in G(d)\mathcal A_r(d,D).
\]
Here membership concerns the function, and the representation may depend on the mask. It suffices to check the finitely many sign masks. Indeed, if there are $n$ entries, then
\[
 (b_a)_{a=1}^n=\sum_{\sigma\in\{-1,1\}^n}
 \left(\prod_{a=1}^n\frac{1+\sigma_a b_a}{2}\right)\sigma.
\]
The coefficients on the right hand side are nonnegative rational numbers with sum one. To obtain the $j$th coordinate of the sum, we use
\[
 \sum_{\sigma_j=\pm1}\sigma_j\frac{1+\sigma_j b_j}{2}=b_j,
 \qquad
 \sum_{\sigma_a=\pm1}\frac{1+\sigma_a b_a}{2}=1\quad(a\ne j).
\]
The same argument applies to the terminal slots in rule S.

\headnote{Rule S.}
We use a forest of $k\ge2$ ordered rooted trees, with at most $k$ nodes on any path, counting the root. A node of code $m$ consists of $R_m$ consecutive rounds of $N_m$ consecutive slots each. A slot is either terminal or itself a node. We visit the roots in order and the nodes in preorder, completing each slot before passing to the next. The intervals $[d_v,D_v]$ of the terminal slots are strictly successive in this order. We require
\[
 d_v\ge N_m\quad\text{for every node of code $m$ on the path to $v$},
\]
including the immediate parent.

The address of a node specifies its root and the successive round and slot indices on the path to it. We assign its code by an injective function of $r,q,k$, its address and the entire preceding record in preorder. The record contains the codes already used and the choices of slot types already made. For each completed terminal slot, it also contains the two arrays with their labels, the envelope and the interval. The final masks, the interval retained from the forest and the choice of alternative arrays described below are separate choices. Representations in absolutely convex hulls enter only as existence conditions. Thus the records are finite and range over a countable set.

For a node with code $m$, we require
\[
 m\ge k,\qquad m>m'\ \text{for each earlier code }m',
 \qquad m>D_v\ \text{for each earlier terminal slot }v.
\]
To see that the coding function can be fixed in advance, enumerate the formal data described above, without imposing admissibility. At each step, choose an unused integer satisfying the finitely many lower bounds in the record. Consequently, equality of two codes implies equality of $r,q,k$, the addresses and the entire preceding records. The arrays to be chosen at the node itself need not agree.

Each terminal slot $v$ carries two arrays of arity $q$, called ordinary and alternative. Both satisfy~\eqref{eq:2.1} at $[d_v,D_v]$, and every scalar test on either array belongs to $\mathcal A_r(d_v,D_v)$. We choose a rational clopen step function $W_v$ such that
\[
 \sum_a|u_a|\le W_v\le1
\]
for each of the two arrays separately. We call $W_v$ the envelope of $v$. Suppose that $W_{ab}$ is the envelope of slot $(a,b)$ in a node of code $m$. The requirement on each round and the definition of the envelope $W$ of the node are given by
\[
 \sum_{b=1}^{N_m}W_{ab}\le1\quad(1\le a\le R_m),\quad
 W:=\frac{1}{R_m}\sum_{a=1}^{R_m}\sum_{b=1}^{N_m}W_{ab}.
\]
This recursion ensures $0\le W\le1$ at every node.

We use the ordinary arrays throughout, except that we may choose the alternative arrays throughout one root. We retain any nonempty consecutive interval of terminal slots and concatenate the chosen arrays, multiplying the functions in slot $v$ by
\begin{equation}\label{eq:2.3}
 \omega_v:=\frac{1}{k}\prod_{m\text{ on the path to }v}\frac{1}{R_m}.
\end{equation}
The interval of the resulting array is $[d,D]$, where $d$ is the first retained start and $D$ the last retained end. Here we include terminal slots with empty arrays. If $W_g$ denotes the envelope of root $g$ and $u_{va}$ are the chosen entries before multiplication by $\omega_v$, the recursion gives
\[
 \sum_{v\ \mathrm{retained}}\omega_v\sum_a|u_{va}|
 \le\sum_{v\ \mathrm{retained}}\omega_v W_v
 \le\frac1k\sum_{g=1}^k W_g\le1.
\]
For any retained $v$, $I_{d_v}(z)\subset I_d(z)$. Thus a label outside $[I_d(z)]_q$ also lies outside $[I_{d_v}(z)]_q$. Since the $d_v$ are distinct and $\omega_v\le1/k\le1/2$, the leakage in~\eqref{eq:2.1} is at most
\[
 \sum_v\omega_v2^{-d_v}\le\frac{1}{2}\sum_{s\ge d}2^{-s}=2^{-d}.
\]
We may shorten the retained interval and mask any unwanted entries by zero without changing the weights or the codes. Changing an underlying array, however, may affect every subsequent code.

\headnote{Usable starts.}
For a test $\phi$ of rank $r$ and $l>r$, we usually take $u_l(\phi)=d(\phi)$. In rule S, let $E$ be the end of the entire first root. The precise convention is
\[
 u_l(\phi):=
 \begin{cases}
 E & \text{if rule S skips the first root and }l<E,\\
 d(\phi)&\text{otherwise}.
 \end{cases}
\]
In particular, $u_l(\phi)$ is nondecreasing in $l$. For any sequence of tests of fixed rank $r$ and arity with $d(\phi_n)\to\infty$, there are a subsequence and a fixed $l>r$ such that
\[
 u_l(\phi_{n_j})\to\infty.
\]
Indeed, if $u_{r+1}(\phi_n)=d(\phi_n)$ for infinitely many $n$, take $l=r+1$ and the corresponding subsequence. Otherwise, we may assume that all tests are given by rule S and skip their first root. Denote its end by $E_n$. If $(E_n)$ is unbounded, take $E_{n_j}\to\infty$. Then $u_{r+1}(\phi_{n_j})=E_{n_j}$ for all sufficiently large $j$. If $(E_n)$ is bounded, choose $l>\max\{r,\sup_n E_n\}$. In this case, $u_l(\phi_n)=d(\phi_n)$.

In Section~\ref{sec:3}, the first root will be empty. Retaining just a later root may then leave $d(\phi)>E$ but $u_{L+1}(\phi)=E$ when $L+1<E$. Thus an application of rule G at rank $L+1$ using this test must have $2s\le E$, however late the retained root starts. The actual start still determines the depth in~\eqref{eq:2.1} and the estimate~\eqref{eq:2.4} below.

\headnote{Choice of parameters.}
For $i\ge1$, let $L_i:=i^2$. We choose integers $k_i>2^{(i+2)^8}$ recursively. Once $k_i$ is fixed, consider, for each $1\le r,q\le L_i$, the first root with parameters $r,q,k_i$ and code $m_1$. We take every slot terminal, both arrays empty and the envelope zero. Assigning consecutive single times beginning at $N_{m_1}$, we obtain the end
\[
 E=N_{m_1}+R_{m_1}N_{m_1}-1.
\]
We choose $k_{i+1}$ larger than all these ends and than $2^{(i+3)^8}$. Now let
\[
 G(s):=\max\bigl(\{1\}\cup\{i^2:k_i\le s\}\bigr).
\]
For every such first root, we have
\[
 2k_i\le N_{m_1}\le E<k_{i+1},\qquad G(E)=G(k_i)=i^2.
\]
Since $i^{20}\le k_i$, it follows that $G(s)\le s^{1/10}$. The first codes were fixed independently of $G$.

\subsection{The space of limits of measures}

Let $\Gamma$ be the countable family of scalar tests, with their data. We define $Z$ as the closed linear span in $\ell_\infty(\Gamma)$ of the vectors
\[
 b(f\lambda):=\left(\int\widehat\phi f\,d\lambda\right)_{\phi\in\Gamma},
 \quad f\in L^1(\lambda).
\]
By~\eqref{eq:2.1}, $\|\phi\|_\infty\le1$. Hence $f\mapsto b(f\lambda)$ is a linear contraction with dense range in $Z$, and $Z$ is separable. Each normalized test $\widehat\phi$ defines a coordinate functional on $Z$ of norm at most one. Since the indicators of cylinders are rank zero tests, every clopen step function $u$ is a finite linear combination of normalized tests. The corresponding functional on $Z$ is uniquely determined by
\[
 b(f\lambda)(u)=\int_K uf\,d\lambda\qquad(f\in L^1(\lambda)).
\]
Indeed, two representations of $u$ give the same value at each $b(f\lambda)$ and hence at every $y\in Z$. We use the same notation for $u$ and this functional and write $y(u)$ for its value at $y$. In particular,
\[
 \|y\|_Z=\sup_{\phi\in\Gamma}|y(\widehat\phi)|\qquad(y\in Z).
\]

For every test, we have
\begin{equation}\label{eq:2.4}
 \int|\phi|\,d\lambda\le2^{-d(\phi)}.
\end{equation}
We use induction on the rank of $\phi$. For rank zero, the inequality follows from $\lambda(I_d(z))=2^{-d}$. Suppose that it holds for all tests of rank less than $r$. If $\sum_h c_h\widehat\phi_h\in\mathcal A_r(s,D)$ is given by the defining representation, then $d(\phi_h)\ge u_r(\phi_h)\ge2s$. Consequently,
\[
 \left\|\sum_h c_h\widehat\phi_h\right\|_{L^1(\lambda)}
 \le\sum_h|c_h|\,2^{-d(\phi_h)}\le2^{-2s}.
\]
Applying this inequality to a test of rank $r$ with $d=d(\phi)$, we obtain
\[
 \int|\phi|\,d\lambda\le
 \begin{cases}
 G(d)2^{-2d}\le2^{-d} &\text{in rule G},\\
 \displaystyle\sum_v\omega_v2^{-2d_v}\le\sum_{s\ge d}2^{-2s}\le2^{-d}
 &\text{in rule S}.
 \end{cases}
\]
For bounded $f$, it follows that
\[
 |b(f\lambda)(\widehat\phi)|
 \le\min\left\{2^{-d(\phi)}\|f\|_\infty,\frac{\|f\|_1}{a(r,q)}\right\}.
\]
Given $y\in Z$ and $\delta>0$, choose a bounded $f$ such that $\|y-b(f\lambda)\|_Z<\delta$. For every $\phi\in\Gamma$, we have
\[
 |y(\widehat\phi)|
 \le\delta+\min\left\{2^{-d(\phi)}\|f\|_\infty,\frac{\|f\|_1}{a(r,q)}\right\}.
\]
Letting first $s\to\infty$ and then $\delta\to0$, we obtain
\[
 \lim_{s\to\infty}\sup_{d(\phi)\ge s}|y(\widehat\phi)|=0,\quad
 \lim_{s\to\infty}\sup_{a(r,q)\ge s}|y(\widehat\phi)|=0.
\]
The first limit is uniform in the rank and the arity. We shall need a converse to this decay for certain elements of $Z^{**}$.

\begin{lemma}\label{lem:2.1}
The following assertions hold.
\begin{enumerate}
\item[\textup{(i)}] The normalized tests have norm-dense linear span in $Z^*$.
\item[\textup{(ii)}] The map $b$ extends to an injective linear contraction
\[
 b:M(K)\to Z^{**},\quad (b\mu)(\phi)=\mu(\phi)
 \quad\text{for every clopen step function }\phi.
\]
On each total variation ball, this map is weak-star to weak-star continuous.
\item[\textup{(iii)}] For every $e\in\overline{bM(K)}^{\|\cdot\|}\setminus Z$, there are integers $r\ge0$, $q\ge1$ such that
\begin{equation}\label{eq:2.5}
 p_{r,q}(e):=\lim_{s\to\infty}\sup\{|e(\phi)|:\rk\phi\le r,\ \arity\phi=q,\ u_{r+1}(\phi)\ge s\}>0.
\end{equation}
We take the supremum of the empty set here to be zero.
\end{enumerate}
\end{lemma}

\begin{proof}
We first show that the weak-star closure of the normalized tests is contained in their norm-closed linear span. We shall use the same description of the limits in the proof of \textup{(iii)}.

\headnote{The closed span of the tests.}
Let $F:=\overline{\operatorname{span}}\{\widehat\phi:\phi\in\Gamma\}$ in $Z^*$. Put
\[
 Q_r:=\overline{\{\widehat\phi:\rk\phi\le r\}}^{w^*},\quad
 Q:=\overline{\{\widehat\phi:\phi\in\Gamma\}}^{w^*}.
\]
These sets are compact metrizable since $Z$ is separable and they lie in $B_{Z^*}$. For any weak-star compact $P\subset F\cap B_{Z^*}$, we have
\[
 \overline{\operatorname{co}}^{w^*} P
 =\left\{\int_P z^*\,d\eta(z^*):\eta\text{ a Borel probability on }P\right\}
 \subset F.
\]
To see this, note that $F$ is norm separable since $\Gamma$ is countable. Each norm open set in $F$ is a countable union of closed balls in $F$. The intersection of such a ball with $P$ is weak-star closed in $P$. Thus the identity map from $P$ to $F$ is Borel measurable for the norm topology of $F$. Being bounded and separably valued, it is Bochner integrable for every Borel probability $\eta$ on $P$. Its integral $b_\eta\in F$ satisfies
\[
 b_\eta(y)=\int_P z^*(y)\,d\eta(z^*)\qquad(y\in Z).
\]
This identity shows that $\eta\mapsto b_\eta$ is continuous for the weak convergence of probabilities and the weak-star topology of $Z^*$. The probabilities on $P$ form a compact space in which the finitely supported probabilities are dense. The latter have image $\operatorname{co}P$, which proves the formula.

We prove by induction that $Q_r\subset F$. Let $\rk\phi_n\le r$ and $\widehat\phi_n\xrightarrow{w^*}z^*$. If either the actual starts or the normalizing factors are unbounded, we pass to a subsequence along which the corresponding quantity tends to infinity. The estimates following~\eqref{eq:2.4} give $z^*=0$. Otherwise, we may assume that the rank and arity are fixed and that $d(\phi_n)\le d_0$ for every $n$. At rank zero, there are only finitely many cylinders of depths at most $d_0$. Passing to a subsequence, we have $\widehat\phi_n=c_n\mathbf1_I$ for one cylinder $I$ and $c_n\to c\in[-1,1]$. Hence $z^*=c\mathbf1_I\in F$.

Suppose that $r\ge1$ and $Q_{r-1}\subset F$. We may assume that all $\phi_n$ have rank $r$ and are obtained by the same rule. In rule G, since $G(d(\phi_n))/a(r,q)\le G(d_0)$, we have
\[
 \widehat\phi_n\in G(d_0)\operatorname{co} Q_{r-1},\qquad
 z^*\in G(d_0)\overline{\operatorname{co}}^{w^*} Q_{r-1}\subset F.
\]
Here we used the symmetry of $Q_{r-1}$, the fact that $0\in Q_{r-1}$ and the preceding formula with $P=Q_{r-1}$.

Consider rule S. We claim that, after passage to a subsequence, the first $t$ retained slots have bounded starts for some fixed integer $t\ge0$. Either no further slot remains or the start of the next slot tends to infinity. We count the empty slots as well.

Indeed, examine the retained positions in their order. At each position, pass to a subsequence on which there is no such position, its start tends to infinity, or its start is a fixed integer $d_v$. In the first two cases, we stop. In the third case, we have
\[
 k\le m,\qquad N_m\le d_v
 \quad\text{for every code }m\text{ on the path to }v.
\]
There are only finitely many possible codes on this path. Its length is at most $k$, and a node of code $m$ has $R_mN_m$ slots. We can therefore fix $k$, the root, the codes on the path and the round and slot indices, including the indices of $v$ itself.

If this procedure did not stop, we would obtain infinitely many distinct terminal paths, every finite collection of which occurs in a single forest. In particular, paths with a common initial segment have the same codes along that segment. Their union has at most $k$ roots and at most $k$ node levels. Each level is finite by induction, since each node has a fixed code and finitely many slots. This contradicts the distinctness of the terminal paths and proves the claim.

Denote the normalized contributions of the prefix and suffix by $x_n^*$ and $w_n^*$. Then
\[
 \widehat\phi_n=x_n^*+w_n^*,\quad
 x_n^*\in t\operatorname{co} Q_{r-1},\quad w_n^*\overset{w^*}{\to}0.
\]
In fact, if $\theta_{nv}$ is the masked function in the $v$th terminal slot of the prefix, then
\[
 x_n^*=\sum_{v=1}^t\frac{\omega_{nv}}{a(r,q)}\,\theta_{nv},
 \qquad \theta_{nv}\in\mathcal A_r(d_{nv},D_{nv})
 \subset\operatorname{co}Q_{r-1}.
\]
Each factor $\omega_{nv}/a(r,q)$ is at most one. For a nonempty suffix, $w_n^*$ is itself a normalized test obtained by retaining this suffix with the same weights. Its actual start tends to infinity, so the first limit following~\eqref{eq:2.4} gives $w_n^*\xrightarrow{w^*}0$. It follows that $z^*\in t\overline{\operatorname{co}}^{w^*}Q_{r-1}\subset F$, which completes the induction.

A sequence of normalized tests with ranks tending to infinity converges weak-star to zero. Hence $Q\subset F$. By symmetry,
\[
 \sup_{z^*\in Q}z^*(y)=\sup_{\phi\in\Gamma}|y(\widehat\phi)|
 =\|y\|_Z=\sup_{z^*\in B_{Z^*}}z^*(y)\qquad(y\in Z).
\]
By the Hahn--Banach separation theorem and the barycenter formula applied to $Q$, we have
\[
 B_{Z^*}=\overline{\operatorname{co}}^{w^*}Q\subset F.
\]
This proves (i).

\headnote{Extension to measures.}
For $\mu\in M(K)$, we use the absolutely continuous measures
\[
 \mu_s:=\sum_{I\text{ atom of }\mathcal F_s}
 \frac{\mu(I)}{\lambda(I)}\,\lambda\restriction I,\quad
 \|\mu_s\|_{\TV}\le\|\mu\|_{\TV}.
\]
The norm estimate follows from $\sum_{I}|\mu(I)|\le\|\mu\|_{\TV}$. If $\phi$ is constant on each atom of $\mathcal F_{s_0}$, then we have for every $s\ge s_0$
\[
 (b\mu_s)(\phi)
 =\sum_{I\text{ atom of }\mathcal F_s}
   \frac{\mu(I)}{\lambda(I)}\int_I\phi\,d\lambda
 =\mu(\phi).
\]
The sequence $(b\mu_s)$ is contained in the weak-star compact ball $\|\mu\|_{\TV}B_{Z^{**}}$. Any two of its weak-star cluster points agree on all clopen step functions and hence, by \textup{(i)}, on $Z^*$. Denote its weak-star limit by $b\mu$. Then
\[
 \|b\mu\|\le\|\mu\|_{\TV},\quad (b\mu)(\phi)=\mu(\phi).
\]
The identity on clopen step functions and \textup{(i)} imply linearity and agreement with the original map. Since the cylinders determine a measure, $b$ is injective. Given $z^*\in Z^*$, choose clopen step functions $w_n$ with $\|z^*-w_n\|_{Z^*}\to0$. For every $M>0$,
\[
 \sup_{\|\mu\|_{\TV}\le M}|(b\mu)(z^*)-\mu(w_n)|
 \le M\|z^*-w_n\|_{Z^*}\longrightarrow0.
\]
As $\mu\mapsto\mu(w_n)$ is weak-star continuous, this proves \textup{(ii)}.

\headnote{Proof of \textup{(iii)}.}
Suppose $e\in\overline{bM(K)}^{\|\cdot\|}$ and $p_{r,q}(e)=0$ for every $r,q$. We first verify both decay estimates for $e$. For any $\mu\in M(K)$, we have
\[
 |e(\widehat\phi)|\le\|e-b\mu\|+\frac{\|\mu\|_{\TV}}{a(r,q)}.
\]
Taking the supremum over $a(r,q)\ge s$ and letting $s\to\infty$ gives an upper bound $\|e-b\mu\|$, which can be made arbitrarily small. Suppose now that $d(\phi_n)\to\infty$ and $|e(\widehat\phi_n)|\ge\delta>0$. By what we have just proved, the normalizing factors are bounded. Passing to a subsequence, we may fix the rank $r$ and arity $q$. The observation on usable starts allows us to pass to a further subsequence on which $u_l(\phi_n)\to\infty$ for some fixed $l>r$. Then
\[
 p_{l-1,q}(e)\ge\limsup_n|e(\phi_n)|
 =a(r,q)\limsup_n|e(\widehat\phi_n)|\ge\delta,
\]
which is a contradiction. This proves the two decay estimates for $e$.

We now prove by induction that $e$ is weak-star continuous on each $Q_r$. It suffices to show that for tests of rank at most $r$,
\[
 \widehat\phi_n\overset{w^*}{\to}z^*
 \quad\Longrightarrow\quad e(\widehat\phi_n)\to e(z^*).
\]
Indeed, let $\varrho$ be a metric for the weak-star topology on $B_{Z^*}$ and let $z_n^*\to z^*$ in $Q_r$. For fixed $n$, there is a sequence of normalized tests of rank at most $r$ converging to $z_n^*$. If the displayed implication holds, we may choose one of them, say $\widehat\phi_n$, such that
\[
 \varrho(\widehat\phi_n,z_n^*)+|e(\widehat\phi_n)-e(z_n^*)|<1/n.
\]
Then $\widehat\phi_n\xrightarrow{w^*}z^*$, and the same implication gives $e(z_n^*)\to e(z^*)$.

We now prove the implication. Starting with any subsequence, it suffices to find a further subsequence on which $e(\widehat\phi_n)\to e(z^*)$. If the starts or the normalizing factors tend to infinity along a subsequence, then the estimates for $Z$ give $z^*=0$. The corresponding estimates for $e$ give $e(\widehat\phi_n)\to0$ along the same subsequence. Otherwise, we may fix the rank, arity and rule as in \textup{(i)}. At rank zero, the convergence $c_n\mathbf1_I\to c\mathbf1_I$ is in norm. For $r\ge1$, the case of ranks less than $r$ follows from the induction hypothesis. In the case of rank $r$, the decompositions in \textup{(i)} give
\[
 \widehat\phi_n=M\int_{Q_{r-1}}x^*\,d\eta_n(x^*)+w_n^*,
 \quad w_n^*\overset{w^*}{\to}0,\quad e(w_n^*)\to0.
\]
In rule G, we take $M=G(d_0)$ and $w_n^*=0$. In rule S, take $M=\max\{t,1\}$ and let $w_n^*$ be the suffix contribution. In either case, $\eta_n$ is a finitely supported probability, with any remaining mass placed at zero. Pass to a subsequence such that $\eta_n\to\eta$ weakly. For every $y\in Z$,
\[
 z^*(y)=\lim_n\widehat\phi_n(y)
 =M\lim_n\int_{Q_{r-1}} x^*(y)\,d\eta_n(x^*)
 =M\int_{Q_{r-1}} x^*(y)\,d\eta(x^*).
\]
Hence $z^*=M b_\eta$. The induction hypothesis gives continuity of $e$ on $Q_{r-1}$, and consequently
\[
 \lim_n e(\widehat\phi_n)
 = M\lim_n\int_{Q_{r-1}}e(x^*)\,d\eta_n(x^*)
 = M\int_{Q_{r-1}} e(x^*)\,d\eta(x^*)=e(z^*).
\]
The last equality follows by applying the bounded linear functional $e$ to the Bochner integral. This completes the induction. For tests with unbounded ranks, we can pass to a subsequence on which the normalizing factors tend to infinity. Both limits are then zero. The same approximation by tests now proves continuity of $e$ on $Q$.

Let $z_n^*\xrightarrow{w^*}z^*$ in $B_{Z^*}$. By \textup{(i)} and its proof, write $z_n^*=b_{\eta_n}$ for probabilities $\eta_n$ on $Q$. Every subsequence has a further subsequence on which $\eta_n\to\eta$ weakly. As above, $b_\eta=z^*$ and
\[
 e(z_n^*)=\int_Q e(x^*)\,d\eta_n(x^*)
 \longrightarrow\int_Q e(x^*)\,d\eta(x^*)=e(z^*).
\]
This proves weak-star continuity of $e$ on $B_{Z^*}$.

Finally, given $\delta>0$, continuity at zero gives $y_1,\ldots,y_p\in Z$ and $\gamma>0$ such that
\[
 z^*\in B_{Z^*},\quad \max_{1\le j\le p}|z^*(y_j)|<\gamma
 \quad\Longrightarrow\quad |e(z^*)|<\delta.
\]
Thus for $F_0=\operatorname{span}\{y_1,\ldots,y_p\}$, we have
\[
 \|e\restriction F_0^\perp\|\le\delta,\quad
 F_0^\perp=\{z^*\in Z^*:z^*|_{F_0}=0\}.
\]
By the Hahn--Banach theorem, this restriction extends to $e_0\in Z^{**}$ with $\|e_0\|\le\delta$. Since $e-e_0$ vanishes on $F_0^\perp$, its value at $z^*$ depends only on $z^*|_{F_0}$. It therefore defines an element of $F_0^{**}=F_0$. Identifying $F_0$ with its canonical image, we obtain
\[
 \operatorname{dist}(e,Z)\le\|e-(e-e_0)\|=\|e_0\|\le\delta.
\]
As $\delta$ is arbitrary and $Z$ is closed in $Z^{**}$, we have $e\in Z$. This proves \textup{(iii)}.
\end{proof}

The two norms on the space of clopen step functions need not be comparable in both directions.

\begin{remark}\label{rem:2.2}
There is no $c_0>0$ such that
\[
 \|b(f\lambda)\|_Z\ge c_0\|f\|_1\quad(f\in L^1(\lambda)).
\]
Otherwise, $L^1(\lambda)$ would embed isomorphically in $Z$. By Hahn--Banach, its dual $L^\infty(\lambda)$ would then be a quotient of the separable space $Z^*$, although $L^\infty(\lambda)$ is nonseparable. In particular, the ratio $\|u\|_{Z^*}/\|u\|_\infty$ is unbounded on nonzero clopen step functions. Indeed, if the ratio were at most $M$, approximating $\operatorname{sgn} f$ in $L^1(|f|\lambda)$ by clopen step functions of modulus at most one would yield
\[
 \|f\|_1=\sup_{\|u\|_\infty\le1,\ u\text{ clopen step}} |b(f\lambda)(u)|
 \le M\|b(f\lambda)\|_Z.
\]
\end{remark}

\subsection{Interpolation and failure of RNP}

We now apply the interpolation construction of~\cite[Section~2, Lemma~1]{DFJP} in the form suggested by~\cite[preprint, Section~1.b]{AD}. Let
\[
 D:=\overline{\{b(f\lambda):\|f\|_1\le1\}}^{\|\cdot\|_Z}.
\]
By Lemma~\ref{lem:2.1}\textup{(ii)}, $b(B_{M(K)})$ is weak-star compact in $Z^{**}$ and contains $D$. Conversely, for $\mu\in B_{M(K)}$, the measures $\mu_s$ in the proof of that lemma satisfy $b\mu_s\in D$ and $b\mu_s\xrightarrow{w^*}b\mu$. Thus
\[
 \overline D^{w^*}=b(B_{M(K)}).
\]
For $n\ge1$, put
\[
 A_n:=n^{\frac{3}{4}},\quad \epsilon_n:=\min(k_n^{-5},N_n^{-5}),\quad
 B_n:=\overline{A_nD+\epsilon_n B_Z}^{\|\cdot\|_Z}.
\]
Let $|\cdot|_n$ be the Minkowski functional of $B_n$. Since $\epsilon_n B_Z\subset B_n\subset(A_n+\epsilon_n)B_Z$, we have
\[
 \frac{\|y\|_Z}{A_n+\epsilon_n}\le |y|_n
 =\inf\{t>0:y\in tB_n\}\le\frac{\|y\|_Z}{\epsilon_n}.
\]
We define the space $X$ and the inclusion $J:X\to Z$ by
\[
 X:=\left\{y\in Z:\|y\|_X:=\left(\sum_{n\ge1}|y|_n^2\right)^{\frac{1}{2}}<\infty\right\},\quad Jy=y.
\]

The diagonal map $y\mapsto(y,y,\ldots)$ embeds $X$ isometrically in $(\bigoplus_n(Z,|\cdot|_n))_2$. Its range is closed since convergence in each coordinate yields the same limit in $Z$. Each coordinate space and its dual are separable by the equivalence of norms and Lemma~\ref{lem:2.1}\textup{(i)}. The same holds for the sum and its dual, so $X$ is a separable Banach space with separable dual. In fact,
\[
 \overline{J^*Z^*}^{\|\cdot\|_{X^*}}=X^*.
\]
Indeed, given $x^*\in X^*$, extend it by the Hahn--Banach theorem to a functional $(z_n^*)_n$ in the $\ell_2$-sum of the coordinate duals. Denote the dual norm of $|\cdot|_n$ by $|\cdot|_n^*$. For $y\in B_X$, we have
\[
 \left|x^*(y)-J^*\left(\sum_{n=1}^p z_n^*\right)(y)\right|
 \le\sum_{n>p}|z_n^*|_n^*|y|_n
 \le\left(\sum_{n>p}(|z_n^*|_n^*)^2\right)^{1/2}\longrightarrow0,
\]
uniformly in $y$. Here each $z_n^*$ belongs to $Z^*$ by equivalence of the norms.

Suppose $\|y_j\|_X\le M$ and $Jy_j\to y$ in $Z$. For every $p$,
\[
 \sum_{n=1}^p |y|_n^2=\lim_j\sum_{n=1}^p |Jy_j|_n^2\le M^2.
\]
Thus $y\in X$ and $\|y\|_X\le M$. For $x^*\in X^*$ and $z^*\in Z^*$,
\[
 |x^*(y_j-y)|\le 2M\|x^*-J^*z^*\|_{X^*}+\|z^*\|_{Z^*}\|Jy_j-y\|_Z.
\]
First, let $j\to\infty$ and then approximate $x^*$ by $J^*z^*$. This gives $y_j\rightharpoonup y$ in $X$. Since closed convex subsets of $X$ are weakly closed, $J$ takes closed bounded convex sets to closed sets in $Z$.

We now show that $X$ fails RNP. Since $A_nD\subset B_n$ and $b(f\lambda)\in\|f\|_1D$ for every $f\in L^1(\lambda)$, we have
\[
 |b(f\lambda)|_n\le\frac{\|f\|_1}{A_n},\quad
 \|b(f\lambda)\|_X\le\left(\sum_{n\ge1}n^{-\frac{3}{2}}\right)^{\frac{1}{2}}\|f\|_1.
\]
Consequently,
\[
 \mathbf m(U)=b(\mathbf1_U\lambda),\quad U\subset K\text{ measurable},
\]
is an $X$-valued measure. Indeed, for pairwise disjoint measurable sets $U_j$ with union $U$, the preceding estimate gives
\[
 \left\|\mathbf m(U)-\sum_{j=1}^p\mathbf m(U_j)\right\|_X
 \le\left(\sum_{n\ge1}n^{-3/2}\right)^{1/2}\sum_{j>p}\lambda(U_j)
 \longrightarrow0.
\]
Summing over finite measurable partitions of $U$ yields
\[
 |\mathbf m|(U)=\sup_{\{U_j\}}\sum_j\|\mathbf m(U_j)\|_X
 \le\left(\sum_{n\ge1} n^{-3/2}\right)^{1/2}\lambda(U).
\]
Thus $\mathbf m\ll\lambda$ and $|\mathbf m|(K)<\infty$. If $\mathbf m$ had a Bochner density $g$, then for every cylinder $I$ and measurable set $U$,
\[
 \int_U (Jg(t))(\mathbf1_I)\,d\lambda(t)
 =(J\mathbf m(U))(\mathbf1_I)=\lambda(U\cap I).
\]
By scalar uniqueness and countability of the cylinders, we can fix $t$ for which $(Jg(t))(\mathbf1_I)=\mathbf1_I(t)$ for every $I$. Taking $I=I_s(t)$, we obtain
\[
 (Jg(t))(\mathbf1_{I_s(t)})=1\quad\text{for every }s.
\]
On the other hand, the decay following~\eqref{eq:2.4} implies $(Jg(t))(\mathbf1_{I_s(t)})\to0$. This contradiction proves that $X$ fails RNP.

We next examine the geometry of the set of probability densities in $X$.

\begin{remark}\label{rem:2.3}
The space $X$ is not strongly regular. Recall that strong regularity requires every nonempty bounded convex subset to admit convex combinations of slices of arbitrarily small diameter~\cite{S87}. For a nonempty bounded convex set $Y\subset X$, a slice has the form
\[
 S(Y,x^*,\eta):=\{y\in Y:x^*(y)>\sup_Y x^*-\eta\},
 \quad x^*\in X^*,\quad\eta>0.
\]
Consider the bounded closed convex set
\[
 Y:=\overline{\left\{b(f\lambda):f\ge0,\ \int f\,d\lambda=1\right\}}^{\|\cdot\|_X}.
\]
We claim that every convex combination of slices of $Y$ has $X$-diameter at least $1/\|J\|$.

Let $S_j=S(Y,x_j^*,\eta_j)$ for $1\le j\le n$. By density of $J^*Z^*$ and Lemma~\ref{lem:2.1}\textup{(i)}, there are clopen step functions $w_j$ with
\[
 \sup_{y\in Y}|x_j^*(y)-(Jy)(w_j)|<\frac{\eta_j}{3}.
\]
Choose a cylinder on which $w_j$ attains its maximum. If $y=b(f\lambda)$ for a probability density $f$ supported on this cylinder, then $(Jy)(w_j)=\max_K w_j$. Since $\sup_{z\in Y}(Jz)(w_j)=\max_K w_j$, we have
\[
 x_j^*(y)>\max_K w_j-\eta_j/3
 \ge\sup_Y x_j^*-2\eta_j/3.
\]
Thus $y\in S_j$. Choose $d$ with $G(d)\ge2n$. In each of the chosen cylinders, select two points so that all $2n$ points are distinct. At a common depth $D\ge2d$ sufficiently large, their cylinders $I_j^+,I_j^-$ are pairwise disjoint and lie in the corresponding chosen cylinders.

Label each indicator by an eventually zero point of its subcylinder. The resulting array satisfies~\eqref{eq:2.1} with zero leakage. Since every mask is a combination of $2n$ rank zero tests with coefficients of modulus at most one, rule G admits the array at rank one and arity one on $[d,D]$. Let
\[
 \widehat\phi=\frac{1}{2}\sum_{j=1}^n(\mathbf1_{I_j^+}-\mathbf1_{I_j^-}),\quad
 y_j^\pm:=b\left(\frac{\lambda\restriction I_j^\pm}{\lambda(I_j^\pm)}\right)\in S_j.
\]
For $\beta_j\ge0$ with $\sum_j\beta_j=1$, disjointness implies
\[
 1=\left(J\sum_j\beta_j(y_j^+-y_j^-)\right)(\widehat\phi)
 \le\|J\|\left\|\sum_j\beta_j(y_j^+-y_j^-)\right\|_X.
\]
This proves the assertion for $\sum_j\beta_j S_j$.
\end{remark}

We shall use the following uniform approximation in $Z^{**}$. Let
\[
 \mathcal K:=\overline{J(B_X)}^{w^*}\cap B_{Z^{**}}.
\]
For every $e\in\mathcal K$ and every $n$, there is a measure $\mu\in M(K)$ such that
\begin{equation}\label{eq:2.6}
 \|\mu\|_{\TV}\le A_n,\quad\|e-b\mu\|_{Z^{**}}\le\epsilon_n.
\end{equation}
Indeed, $|y|_n\le\|y\|_X$, and $B_n$ is the closed unit ball of $|\cdot|_n$. By Lemma~\ref{lem:2.1}\textup{(ii)}, $b(A_nB_{M(K)})+\epsilon_n B_{Z^{**}}$ is weak-star compact. It contains $A_nD+\epsilon_n B_Z$ and hence its norm closure. Consequently,
\[
 J(B_X)\subset B_n\subset b(A_n B_{M(K)})+\epsilon_n B_{Z^{**}}.
\]
Taking weak-star closures gives~\eqref{eq:2.6}. Given a bounded closed convex subset of $X$, we may multiply it by a positive scalar so that it lies in $B_X$ and its image under $J$ lies in $B_Z$. By what we have proved above, this image is a closed convex set $C\subset\mathcal K\cap Z$. We continue to write $y(\phi)$ for the evaluation of $y$ at $\phi$.

\section{Comparison of two forests}\label{sec:3}

In this section, we estimate the distance in $Z$ between the initial and final points of a sequence of averages. At a node of code $m$, we start with $N_m$ copies of one point and change each copy once in each of $R_m$ rounds. In rule S, the lists of functions have weight $1/R_m$ at this node. The final points of the $N_m$ copies will be averaged with weight $1/N_m$.

Fix $i$ sufficiently large and let
\[
 k:=k_i,\quad L:=L_i,\quad 1\le r,q\le L.
\]
Consider a rule S forest of rank $r$ and arity $q$ with the empty first root of Section~\ref{sec:2}, ending at $E$. Every later root has height $L$. At height zero, all slots are terminal, and at height $h>0$, every slot is a node of height $h-1$. This is allowed since $L+1\le k$. Let $C\subset\mathcal K\cap Z$ be convex.

At a node of code $m$ after the first root, let $y\in C$ be the input. For $1\le b\le N_m$, we start with $y_b^0=y$. In round $a$, slot $(a,b)$ takes $y_b^{a-1}$ to $y_b^a\in C$. Let
\[
 v_{ab}:=y_b^a-y_b^{a-1},\quad y':=\frac{1}{N_m}\sum_{b=1}^{N_m}y_b^{R_m}.
\]
The point $y'$ is the output. When slot $(a,b)$ is a node of code $j$, we require its input and output to be $y_b^{a-1}$ and $y_b^a$, respectively. Since
\[
 y_b^{R_m}-y=\sum_{a=1}^{R_m}(y_b^a-y_b^{a-1})
 =\sum_{a=1}^{R_m}v_{ab}\qquad(1\le b\le N_m),
\]
the increment $V_m$ of node $m$ satisfies
\begin{equation}\label{eq:3.1}
 V_m:=y'-y=\frac{1}{N_m}\sum_{a,b}v_{ab},\quad
 v_{ab}=V_j\quad\text{at a slot of code }j.
\end{equation}
For $2\le g\le k$, the root of code $m_g$ takes $y^{g-1}$ to $y^g$. We require every point in the system to belong to $C$.

A terminal slot $v$ has window $[s_v,t_v]=[d_v,D_v]$. For a slot that is a node of code $j$, the window starts at $N_j$ and ends at the last terminal end of that node. The windows at any one node are strictly successive. Indeed, if the next slot is a node of code $j$, then $N_j\ge j$ exceeds the preceding terminal end. If it is terminal, the assertion follows from the order of the terminal intervals. For every slot $v=(a,b)$ of node $m$ and every normalized test of rank at most $L$, we require
\begin{equation}\label{eq:3.2}
 |v_{ab}(\widehat\phi)|\le N_m^{-4}\quad\text{if}\quad D(\phi)<s_v\text{ or }d(\phi)>t_v.
\end{equation}
For an array $U=(u_a,\tau_a)_a$, let
\[
 |y|_U=\sum_a|y(u_a)|.
\]
Let $U_g$ be the ordinary array of root $g$, with all the path factors $1/R_m$ in~\eqref{eq:2.3} but without the factor $1/k$. Our final assumption is
\begin{equation}\label{eq:3.3}
 |y^{g-1}|_{U_g}+|y^g|_{U_g}\le\frac{2}{k}\quad(2\le g\le k).
\end{equation}

These hypotheses suffice to control the total displacement, uniformly in the choice of the forest and the points.

\begin{lemma}\label{lem:3.1}
There are numbers $\xi_i$ depending only on the construction in Section~\ref{sec:2} such that every system satisfying~\eqref{eq:3.1}--\eqref{eq:3.3} satisfies
\[
 \|y^k-y^1\|_Z\le\xi_i,\quad i\xi_i\to0.
\]
\end{lemma}

\begin{proof}
We call the given forest the reference forest. For a rule S test, we call its forest the comparison forest. First, we estimate the contribution of those paths in the comparison forest on which the first code at least $m$ is strictly larger than $m$. We shall use this estimate twice, first for tests with usable start greater than $E$ and then for arbitrary tests.

For a normalized rule S test, we can select any collection of entries by setting the other coefficients equal to zero. If the selection is nonempty, we retain the interval from the first selected terminal slot to the last. The normalizing factor, the weights and all codes remain unchanged. Thus the selected sum is again a normalized test. For the empty selection, we take the zero function. Put
\[
 D'_m:=1+\sum_{j<m}R_jN_j.
\]
By~\eqref{eq:2.2}, $D'_1=1\le2R_1$, and
\[
 D'_m\le2R_m\quad\Longrightarrow\quad
 D'_{m+1}=D'_m+R_mN_m\le R_m(2+N_m)\le 2R_{m+1}.
\]
Thus $D'_m\le2R_m$ for all $m$. We also have $m\le R_m$ and $N_{m+1}=N_m^{10000}$.

\headnote{Comparison nodes with code larger than $m$.}
Fix a reference node of code $m$ after the empty root and a normalized rule S test of rank at most $L$. On each path of the comparison forest, stop at the first code $j\ge m$, if any. Discard paths stopping at $m$. We estimate the contribution to $V_m$ of any selection of retained entries below the stopping nodes with $j>m$.

Suppose that the comparison test has rank $p$, arity $Q$ and $k'$ roots. For a stopping node of code $j>m$, let
\[
 \lambda'_j:=\frac{1}{k'a(p,Q)}
 \prod_{\ell\text{ a strict ancestor code of }j}\frac1{R_\ell}.
\]
This is the coefficient of the node before multiplication by $1/R_j$. Summing over these stopping nodes, we obtain
\[
 \sum_j\lambda'_j\le1+D'_m.
\]
Indeed, the sum over the stopping nodes which are roots is at most $k'/(k'a(p,Q))\le1$. Every other stopping node occupies a slot of a node of code less than $m$. Since the codes in a forest are distinct, there are at most $\sum_{\ell<m}R_\ell N_\ell=D'_m-1$ such slots and each $\lambda'_j\le1$.

Denote the selected sum by $\psi$. For each round $c$ of node $j$ containing selected entries, let $I_{jc}$ be the interval from the first selected terminal start to the last selected terminal end. Let $\psi_{jc}$ be the part of $\psi$ in that round. For fixed $j$, the intervals $I_{jc}$ are pairwise disjoint. For a reference slot $v=(a,b)$, write
\[
 \psi=\psi_v^-+\psi_v^0+\psi_v^+,\qquad
 \psi_v^0=\sum_{I_{jc}\cap[s_v,t_v]\ne\varnothing}\psi_{jc},
\]
where $\psi_v^-$ is the sum over $\max I_{jc}<s_v$ and $\psi_v^+$ the sum over $\min I_{jc}>t_v$. Each of the three sums is a single masked test or zero. By~\eqref{eq:3.2},
\[
 |v_{ab}(\psi_v^-)|+|v_{ab}(\psi_v^+)|\le2N_m^{-4}.
\]

Apply~\eqref{eq:2.6} with index $m$ to $y_b^a$ and $y_b^{a-1}$. Taking the difference $\nu_{ab}$ of the corresponding measures and using $\|\psi_v^0\|_{Z^*}\le1$, we have
\[
 \|\nu_{ab}\|_{\TV}\le2m^{\frac{3}{4}}\le2m,\quad
 |v_{ab}(\psi_v^0)-\nu_{ab}(\psi_v^0)|\le2\epsilon_m\le2N_m^{-5}.
\]
The error $2\epsilon_m$ occurs only once for each $v$, since we have applied~\eqref{eq:2.6} to the sum $\psi_v^0$. By the envelope inequality for a round of node $j$, $\|\psi_{jc}\|_\infty\le\lambda'_j/R_j$. Hence
\[
 |\nu_{ab}(\psi_v^0)|
 \le 2m\sum_{I_{jc}\cap[s_v,t_v]\ne\varnothing}\frac{\lambda'_j}{R_j}.
\]

For each $j$, we have
\[
 \#\{(c,v):I_{jc}\cap[s_v,t_v]\ne\varnothing\}\le R_j+R_mN_m.
\]
Indeed, assign each intersecting pair to the interval with the earlier right endpoint, assigning a tie to $I_{jc}$. This endpoint belongs to the other interval. Since the intervals in each family are disjoint, no interval is assigned twice. By~\eqref{eq:3.1}, the resulting contribution is bounded by
\[
 \frac1{N_m}\sum_{v=(a,b)}|\nu_{ab}(\psi_v^0)|
 \le 2m\sum_j\lambda'_j\frac{R_mN_m+R_j}{N_mR_j}
 \le2m(1+D'_m)\left(\frac{R_m}{R_{m+1}}+\frac{1}{N_m}\right).
\]
There are $R_mN_m$ increments in~\eqref{eq:3.1}, each with coefficient $1/N_m$. It follows that $|V_m(\psi)|\le B(m)$, where
\begin{equation}\label{eq:3.4}
 B(m):=R_m(2N_m^{-4}+2N_m^{-5})
 +2m(1+D'_m)\left(\frac{R_m}{R_{m+1}}+\frac{1}{N_m}\right).
\end{equation}
Using $D'_m\le2R_m$, $m\le R_m$, $R_m=N_m^{1/100}$ and $R_{m+1}=N_m^{100}$ in~\eqref{eq:3.4}, we get
\[
 B(m)\le\frac{4R_m^2}{N_m}+\frac{12R_m^2}{N_m}
 =16N_m^{-98/100}.
\]
This bound is independent of the arity and depth of the comparison forest.

\headnote{Tests usable after the empty root.}
For every reference node $m$ after the first root, of height $h$, we claim that
\begin{equation}\label{eq:3.5}
 |V_m(\widehat\phi)|\le N_m^{-\frac{1}{2}}\quad\text{if}\quad
 \rk\phi\le h\quad\text{and}\quad u_{L+1}(\phi)>E.
\end{equation}
We induct on the rank of $\phi$, simultaneously for all nodes of sufficient height. A rank zero test has a single time, which lies in at most one window. The corresponding increment has norm at most two since $C\subset B_Z$. Applying~\eqref{eq:3.2} to the other increments in~\eqref{eq:3.1}, we obtain
\[
 |V_m(\widehat\phi)|\le\frac{2}{N_m}+R_mN_m^{-4}.
\]

Suppose that $1\le p=\rk\phi\le h$. If $\phi$ is given by rule G, then $d:=d(\phi)=u_{L+1}(\phi)>E$. Write
\[
 \phi=G(d)\sum_l c_l\widehat\theta_l,\qquad
 \sum_l|c_l|\le1,\qquad \rk\theta_l<p.
\]
The windows ending before $d$ contribute at most $R_mN_m^{-4}$ by~\eqref{eq:3.2}. At most one window contains $d$, and its contribution is at most $2/N_m$. Since $h\ge1$, every remaining window starts at $N_j>d$ for a child of code $j>m$. For every $\theta=\theta_l$, we have
\[
 u_{L+1}(\theta)\ge u_p(\theta)\ge2d>E.
\]
The child has height $h-1\ge\rk\theta$. By~\eqref{eq:3.1} and the induction hypothesis,
\[
 \begin{aligned}
 |v_{ab}(\widehat\phi)|=|V_j(\widehat\phi)|
 &\le\frac{G(d)}{a(p,\arity\phi)}
       \sum_l|c_l|\,|V_j(\widehat\theta_l)|\\
 &\le G(d)N_j^{-1/2}\le N_j^{-2/5}.
 \end{aligned}
\]
Here we used $G(d)\le d^{1/10}$ and $d<N_j$. Summing over the windows, we find
\[
 |V_m(\widehat\phi)|\le\frac{2}{N_m}+R_mN_m^{-4}+R_mN_{m+1}^{-\frac{2}{5}}.
\]

Suppose that $\phi$ is given by rule S. No retained path can contain code $m$. Indeed, such an equality would determine the preceding record, including the same first root with end $E\ge2k>L+1$. Since $d(\phi)\ge u_{L+1}(\phi)>E$, the entire first root would be omitted. The definition of usable start would then give $u_{L+1}(\phi)=E$, a contradiction.

Thus we may apply~\eqref{eq:3.4} to all retained paths reaching a code greater than $m$. The remaining terminal slots have parent codes less than $m$, so there are at most $D'_m$ of them. For each such slot $v$, write its masked function as $\sum_l c_{vl}\widehat\theta_{vl}$, where $\sum_l|c_{vl}|\le1$. Since $d_v\ge d(\phi)>E$, each $\theta=\theta_{vl}$ satisfies
\[
 \rk\theta<p,\quad u_{L+1}(\theta)\ge u_p(\theta)\ge2d_v>E.
\]
Let $j(a,b)$ denote the child code at $(a,b)$ in the reference node. The height of each child is $h-1\ge\rk\theta_{vl}$. Hence the induction hypothesis and~\eqref{eq:3.1} give
\[
 \begin{aligned}
 \left|V_m\left(\sum_l c_{vl}\widehat\theta_{vl}\right)\right|
 &\le\frac1{N_m}\sum_{a,b}\sum_l |c_{vl}|\,|V_{j(a,b)}(\widehat\theta_{vl})|\\
 &\le\frac{1}{N_m}\sum_{a,b}N_{j(a,b)}^{-1/2}\le R_mN_{m+1}^{-1/2}.
 \end{aligned}
\]
The remaining factor $\omega_v/a(p,\arity\phi)$ is at most one. Summing over these slots, we obtain
\[
 |V_m(\widehat\phi)|\le B(m)+D'_mR_mN_{m+1}^{-\frac{1}{2}}.
\]
To compare these bounds, put $N=N_m$. By~\eqref{eq:2.2}, $R_m=N^{1/100}$ and $N_{m+1}=N^{10000}$. Thus the rank zero and rule G bounds are both at most
\[
 2N^{-1}+N^{1/100-4}+N^{1/100-4000}\le4N^{-1},
\]
and the rule S bound is at most
\[
 16N^{-98/100}+2N^{2/100-5000}\le18N^{-98/100}.
\]
Both are at most $N^{-1/2}$ for all sufficiently large $i$ and all $m\ge k_i$. This completes the proof of~\eqref{eq:3.5}.

\headnote{Unrestricted tests.}
Let
\[
 V:=y^k-y^1=\sum_{g=2}^k V_{m_g},\quad
 b_j:=\sup_{\rk\phi\le j}|V(\widehat\phi)|\quad(0\le j\le L).
\]
First, consider tests of rank at most $L$. If $u_{L+1}(\phi)>E$, we apply~\eqref{eq:3.5} to the roots of height $L$ and obtain $|V(\widehat\phi)|\le kN_k^{-1/2}$. If $D(\phi)\le E$, all the windows of the later roots start after the test ends. By~\eqref{eq:3.1} and~\eqref{eq:3.2},
\[
 |V(\widehat\phi)|\le\sum_{g=2}^k R_{m_g}N_{m_g}^{-4}\le kN_k^{-3}.
\]
These two cases cover all rank zero tests. For a rule G test of rank $j\ge1$ with $d(\phi)\le E$, its representation by lower rank tests gives
\[
 |V(\widehat\phi)|\le G(d(\phi))b_{j-1}\le G(E)b_{j-1}=i^2b_{j-1}.
\]

Consider a rule S test of rank $j\ge1$. We divide its retained slots into three classes according as
\[
 D_v\le E,\qquad d_v\le E<D_v,\qquad d_v>E.
\]
The first class gives a test ending at or before $E$, with contribution at most $kN_k^{-3}$. By successiveness, the second class contains at most one slot. For this slot, write the masked function as $\sum_l c_l\widehat\theta_l$ with $\rk\theta_l<j$ and $\sum_l|c_l|\le1$. Its contribution to $V$ is at most
\[
 \frac{\omega_v}{a(j,\arity\phi)}\sum_l |c_l|\,|V(\widehat\theta_l)|\le b_{j-1}.
\]

Let $\psi$ be the part of $\widehat\phi$ corresponding to the third class. For each fixed $g$, $2\le g\le k$, partition the selected paths according to the first code at least $m_g$, if any. Let $\psi_g^{=}$ be the sum over paths on which this first code equals $m_g$, and let $\psi_g^{>}$ be the sum over paths on which it is strictly greater than $m_g$. Let $\psi_g^{<}$ be the sum over paths on which all codes are less than $m_g$. Thus
\[
 V(\psi)=\sum_{g=2}^k
 \bigl(V_{m_g}(\psi_g^{=})+V_{m_g}(\psi_g^{>})+V_{m_g}(\psi_g^{<})\bigr).
\]
The partition can depend on $g$. By~\eqref{eq:3.4}, $|V_{m_g}(\psi_g^{>})|\le B(m_g)$. In $\psi_g^{<}$, there are at most $D'_{m_g}$ terminal slots. In the representation of each such slot $v$, every lower rank test $\theta$ satisfies
\[
 \rk\theta\le j-1\le L-1,\qquad
 u_{L+1}(\theta)\ge u_j(\theta)\ge2d_v>E.
\]
We may therefore apply~\eqref{eq:3.5} to $\theta$ at each child of $m_g$, since the child has height $L-1$. As in the preceding induction,~\eqref{eq:3.1} gives a bound $R_{m_g}N_{m_g+1}^{-1/2}$ for each of these slots. Hence
\[
 \begin{aligned}
 |V_{m_g}(\psi_g^{>})|+|V_{m_g}(\psi_g^{<})|
 &\le B(m_g)+D'_{m_g}R_{m_g}N_{m_g+1}^{-1/2}\\
 &\le N_{m_g}^{-1/2}.
 \end{aligned}
\]
In particular, the use of~\eqref{eq:3.5} here requires no lower bound on the usable start of $\psi$ itself.

It remains to estimate the terms $V_{m_g}(\psi_g^{=})$. Put
\[
 M:=\{g:2\le g\le k,\ m_g\text{ occurs in the comparison forest}\}.
\]
Here we include even those roots which have been omitted from the test. By injectivity of the coding function, if $g\in M$, then the comparison forest has $k$ roots and its $g$th root has code $m_g$. If $g,g'\in M$ and $g<g'$, equality of the codes at $g'$ implies equality of the complete records of root $g$, including all ordinary arrays and their weights. The selected entries at a matching root therefore come from $U_g$ with at most two exceptions. The possible exceptions are the last matching root $\max M$ if $M\ne\varnothing$ and the root on which alternative arrays are used, if any. Setting the coefficients of the omitted entries equal to zero, we get
\[
 |V_{m_g}(\psi_g^{=})|\le \frac{1}{k}\bigl(|y^{g-1}|_{U_g}+|y^g|_{U_g}\bigr)\le\frac{2}{k^2}
\]
by~\eqref{eq:3.3}. At each exceptional root, the selected sum is still a normalized test and the envelope gives $\|\psi_g^{=}\|_\infty\le1/k$. Let $\mu_g$ and $\mu_{g-1}$ approximate $y^g$ and $y^{g-1}$, respectively, as in~\eqref{eq:2.6} with index $i$. Then
\[
 |V_{m_g}(\psi_g^{=})|\le
 \|\mu_g-\mu_{g-1}\|_{\TV}\|\psi_g^{=}\|_\infty+
 2\epsilon_i\|\psi_g^{=}\|_{Z^*}\le\frac{2A_i}{k}+2\epsilon_i.
\]

As there are at most two exceptional roots, we obtain
\[
 \sum_{g=2}^k|V_{m_g}(\psi_g^{=})|\le \frac{2}{k}+\frac{4A_i}{k}+4\epsilon_i\le\frac{10i}{k}.
\]
For a rule S test of rank $j$, we have therefore obtained
\[
 |V(\widehat\phi)|\le kN_k^{-3}+b_{j-1}+kN_k^{-1/2}+\frac{10i}{k}.
\]
Here $b_{j-1}$ occurs only once since there is at most one slot with $d_v\le E<D_v$. For rule G with $d(\phi)\le E$, the bound is $i^2 b_{j-1}$. We combine the bounds for both rules with the two initial estimates and the bound $b_{j-1}$ for all lower ranks. With $C_1=16$ and $b_{-1}=0$, we obtain
\[
 b_j\le(i^2+1)b_{j-1}+C_1\left(\frac{i}{k}+kN_k^{-\frac{1}{2}}\right)
 \quad(0\le j\le L).
\]
Set $H=1+i^2$ and $T=C_1(i/k+kN_k^{-1/2})$. Iterating this inequality gives
\[
 b_L\le T\sum_{j=0}^L H^j=T\frac{H^{L+1}-1}{H-1}\le TH^{L+1}.
\]
For $\rk\phi>L$, we use~\eqref{eq:2.6} at $y^1,y^k$ with index $i$ and $\|\widehat\phi\|_\infty\le1/(L+1)$ to obtain
\[
 |V(\widehat\phi)|\le\frac{2A_i}{L+1}+2\epsilon_i.
\]
Since the normalized tests determine the norm of $Z$, we may take
\[
 \xi_i:=C_1(1+i^2)^{i^2+1}
 \left(\frac{i}{k_i}+\frac{k_i}{\sqrt{N_{k_i}}}\right)
 +\frac{2i^{\frac{3}{4}}}{i^2+1}+2\epsilon_i.
\]
Indeed, $N_k\ge k^{100}$ implies $k/\sqrt{N_k}\le k^{-49}$. Since $\log k_i>(i+2)^8\log2$, we have
\[
 \log\frac{i^2(1+i^2)^{i^2+1}}{k_i}
 \le 2\log i+(i^2+1)\log(1+i^2)-(i+2)^8\log2\longrightarrow-\infty.
\]
Consequently,
\[
 i\xi_i\le 2C_1\frac{i^2(1+i^2)^{i^2+1}}{k_i}
 +2i^{-1/4}+2ik_i^{-5}\longrightarrow0.
\]
\end{proof}

\section{Limits of arrays as operators on measures}\label{sec:4}

In a scalar test, terms with different labels may cancel. We shall therefore associate to each array an operator which places the integral of each entry at its label. Throughout this section, $M(K^q)=C(K^q)^*$ is equipped with its weak-star topology unless otherwise specified. We say that a signed measure $\nu$ is carried by a Borel set $U$ if $|\nu|(U^c)=0$.

For an array $U=(u_a,\tau_a)_a$ of arity $q$, define
\[
 T_U\nu:=\sum_a\nu(u_a)\delta_{\tau_a}\in M(K^q),\quad \nu\in M(K).
\]
By~\eqref{eq:2.1},
\[
 \|T_U\nu\|_{\TV}\le\int\sum_a|u_a|\,d|\nu|\le\|\nu\|_{\TV}.
\]
We take the following closures in the product of the weak-star compact balls $\|\nu\|_{\TV}B_{M(K^q)}$ indexed by $\nu\in M(K)$. Let
\[
 \mathcal H_{r,q}:=\bigcap_{s\ge1}
 \overline{\{T_U:\rk U\le r,\ \arity U=q,\ u_{r+1}(U)\ge s\}}.
\]
Equivalently, $H\in\mathcal H_{r,q}$ if and only if there is a net of arrays $U_\alpha$ with
\[
 \begin{gathered}
 \rk U_\alpha\le r,\qquad \arity U_\alpha=q,\qquad u_{r+1}(U_\alpha)\to\infty,\\
 T_{U_\alpha}\nu\xrightarrow{w^*}H\nu\qquad(\nu\in M(K)).
 \end{gathered}
\]
Indeed, suppose that $H$ belongs to the intersection. For every product neighborhood $\mathcal V$ of $H$ and every $s$, we can choose $T_{U_{\mathcal V,s}}\in\mathcal V$ from the set inside the closure. Ordering the pairs $(\mathcal V,s)$ by decreasing neighborhoods and increasing $s$ gives the required net. The converse follows from the definition of closure.

By compactness of the product, $\mathcal H_{r,q}$ is compact. Its members are linear contractions since linearity passes to pointwise weak-star limits. On any countable set of inputs, the corresponding product is metrizable, so we may use a sequence there. Finally, $u_{r+2}(U)\ge u_{r+1}(U)$ for every array of rank at most $r$. Hence $\mathcal H_{r,q}\subset\mathcal H_{r+1,q}$.

We say that a linear operator $H:M(K)\to M(K^q)$ satisfies the \emph{support condition} if, for every Borel set $U\subset K$,
\[
 |\nu|(K\setminus U)=0\quad\Longrightarrow\quad
 |H\nu|(K^q\setminus[U]_q)=0.
\]
Every $H\in\mathcal H_{r,q}$ satisfies this condition. Indeed, suppose first that $U$ is clopen and $\nu$ is carried by $U$. For any array $V$ of actual start $d$ with $U\in\mathcal F_d$, we have $I_d(z)\subset U$ for $z\in U$. Thus by~\eqref{eq:2.1},
\[
 |T_V\nu|(K^q\setminus[U]_q)
 \le\int_U\sum_{\tau_a\notin[U]_q}|u_a(z)|\,d|\nu|(z)
 \le2^{-d}\|\nu\|_{\TV}.
\]
Since $d\ge u_{r+1}(V)$, the right hand side tends to zero along the approximating net. Testing against continuous functions supported on the clopen complement of $[U]_q$ proves the assertion. For compact $U$, take clopen $U_n\downarrow U$. Then $[U_n]_q\downarrow[U]_q$ since $q$ is finite. Finally, if $U$ is Borel, choose a compact $F\subset U$ with $|\nu|(U\setminus F)<\delta$. The compact case and $\|H\|\le1$ give
\[
 |H\nu|(K^q\setminus[U]_q)
 \le\|H\nu-H(\nu\restriction F)\|_{\TV}
 \le|\nu|(U\setminus F)<\delta.
\]
This proves the support condition.

For a finite positive measure $\rho$, we use the decomposition
\[
 \nu=P_\rho\nu+(\nu-P_\rho\nu),\quad
 P_\rho\nu\ll\rho,\quad \nu-P_\rho\nu\perp\rho.
\]
Thus $P_\rho$ is the contractive projection onto the band of measures absolutely continuous with respect to $\rho$. For a Borel map $p$, we denote pushforward by $p_*$, so $(p_*\nu)(B)=\nu(p^{-1}(B))$. The next lemma allows us to combine operators, restrict their outputs and delete coordinates while increasing the rank by just one.

\begin{lemma}\label{lem:4.1}
For finitely many $H_l\in\mathcal H_{r,q_l}$, bounded Borel functions $g_l$ on $K^{q_l}$ and Borel maps $p_l:K^{q_l}\to K^q$, consider the sum
\begin{equation}\label{eq:4.1}
 T\nu=\sum_l(p_l)_*\bigl(g_lP_{\rho_l}H_l\nu\bigr).
\end{equation}
Here each $\rho_l$ is a finite positive measure on $K^{q_l}$, and any of the projections may be omitted. We also allow $T$ to be a pointwise weak-star limit of such sums. In both cases, we assume that there is a common constant $C_0$ such that every sum used satisfies
\[
 \sum_l a(r,q_l)\|g_l\|_\infty\le C_0<\infty.
\]
If $\|T\|\le1$ and $T$ satisfies the support condition, then $T\in\mathcal H_{r+1,q}$.

More precisely, fix $s$ with $G(s)>C_0$ and an eventually zero label in each atom $B$ of $\mathcal F_s^q$. Let $F_B(\nu):=(T\nu)(B)$. For every finite set of inputs $\mathcal M\subset M(K)$ and $\delta>0$, there is a rule G array of rank $r+1$ at $[s,D]$ for some $D$, with the prescribed labels and entries $u_B$ satisfying
\[
 \sum_B|\nu(u_B)-F_B(\nu)|<\delta\quad(\nu\in\mathcal M).
\]
Suppose also that finitely many clopen step functions $c_{hB},v_h$ satisfy
\[
 \sum_B F_B(c_{hB}\nu)\le\nu(v_h)\quad(\nu\ge0,\ \text{all }h).
\]
For any $\alpha>0$, we may require, in addition,
\[
 \sum_B c_{hB}u_B\le v_h+\alpha\quad\text{pointwise for every }h.
\]
Entries with $F_B=0$ may be omitted.
\end{lemma}

\begin{proof}
We first approximate the numbers $F_B(\nu)$ for finitely many $\nu$, subject to the representation of every mask required by rule G. We then use the Hahn--Banach separation theorem to obtain the pointwise estimates, including~\eqref{eq:2.1}.

Fix $s$ as in the statement and regard each $F_B$ as an element of $C(K)^{**}$. Let $\mathcal D_s$ consist of tuples $(u_B)_B$ of rational clopen step functions such that, for some common end $D$,
\[
 \sum_B b_Bu_B\in G(s)\mathcal A_{r+1}(s,D)
 \quad\text{for every rational mask }(b_B)_B.
\]
We do not yet impose~\eqref{eq:2.1}. We claim that $(F_B)_B$ lies in the product weak-star closure of $\mathcal D_s$.

Suppose first that $T$ is given by a finite sum~\eqref{eq:4.1}. Fix a finite set $\mathcal M\subset M(K)$. For each $l$ and $\nu\in\mathcal M$, choose a Borel $\rho_l$-null set carrying $H_l\nu-P_{\rho_l}H_l\nu$. Let $E_l$ be the complement of the union of these sets over $\nu\in\mathcal M$. Since $P_{\rho_l}H_l\nu\ll\rho_l$, we have
\[
 P_{\rho_l}H_l\nu=\mathbf1_{E_l}H_l\nu\quad(\nu\in\mathcal M).
\]
If the projection is omitted, take $E_l=K^{q_l}$. For the vector of coefficients
\[
 w_{lB}:=g_l\mathbf1_{E_l}\mathbf1_{p_l^{-1}(B)},
\]
we have
\[
 F_B(\nu)=\sum_l\int w_{lB}\,d(H_l\nu)\quad(\nu\in\mathcal M),\qquad
 \sum_B|w_{lB}|\le\|g_l\|_\infty,
\]
where the last inequality follows from the disjointness of the sets $p_l^{-1}(B)$. Since $\sum_l a(r,q_l)\|g_l\|_\infty\le C_0<G(s)$, choose rational numbers $c_l>\|g_l\|_\infty$ with $\sum_l c_l a(r,q_l)<G(s)$. Put $\sigma_l=\sum_{\nu\in\mathcal M}|H_l\nu|$. Given $\eta>0$, we can find rational clopen step functions $g_{lB}$ such that
\[
 \sum_B\int|w_{lB}-g_{lB}|\,d\sigma_l<\eta,\quad
 \sup_z\sum_B|g_{lB}(z)|\le c_l
\]
for each $l$. To see this, let $P_n w$ denote the average of $w$ on each atom of $\mathcal F_n^{q_l}$ with respect to $\sigma_l$, with value zero on null atoms. Then
\[
 \sum_B|P_n w_{lB}|\le P_n\Bigl(\sum_B|w_{lB}|\Bigr)\le\|g_l\|_\infty.
\]
If $u$ is a clopen step function, then $P_nu=u$ almost everywhere for all sufficiently large $n$. Hence
\[
 \|P_n w_{lB}-w_{lB}\|_{L^1(\sigma_l)}
 \le2\|w_{lB}-u\|_{L^1(\sigma_l)}
\]
for all such $n$. By density of clopen step functions, we may choose $n$ so that the sum of these errors over $B$ is less than $\eta/2$. Since $\|g_l\|_\infty<c_l$ and there are finitely many averages, a sufficiently close rational approximation gives the two required inequalities.

By the definition of $\mathcal H_{r,q_l}$, choose an array $U_l=(u_{la},\tau_{la})_a$ of rank $r_l\le r$ and arity $q_l$, with $u_{r+1}(U_l)\ge2s$, such that
\[
 \sum_B|(T_{U_l}\nu-H_l\nu)(g_{lB})|<\eta
 \quad(\nu\in\mathcal M).
\]
Let $l_0$ be the number of summands in~\eqref{eq:4.1} and put $u_B:=\sum_{l,a}g_{lB}(\tau_{la})u_{la}$. Then for every $\nu\in\mathcal M$,
\[
 \begin{aligned}
 \sum_B|\nu(u_B)-F_B(\nu)|
 &\le\sum_l\sum_B|(T_{U_l}\nu-H_l\nu)(g_{lB})|\\
 &\quad+\sum_l\sum_B\int|g_{lB}-w_{lB}|\,d|H_l\nu|
 \le 2l_0\eta.
 \end{aligned}
\]
To check the representation of a rational mask $(b_B)_B$, let
\[
 \beta_{la}:=\frac{1}{c_l}\sum_B b_Bg_{lB}(\tau_{la}),\quad
 \phi_l:=\sum_a\beta_{la}u_{la}.
\]
Since $\beta_{la}\in[-1,1]\cap\mathbb Q$, each $\phi_l$ is a test on $U_l$. Consequently,
\[
 \sum_B b_Bu_B=\sum_l c_l a(r_l,q_l)\widehat\phi_l,\quad
 \sum_l c_l a(r_l,q_l)<G(s).
\]
Choose $D$ at least as large as all the ends. The coefficients $c_la(r_l,q_l)/G(s)$ are rational and have sum at most one. Since $u_{r+1}(U_l)\ge2s$ and $r_l<r+1$, we obtain
\[
 \frac1{G(s)}\sum_B b_Bu_B\in\mathcal A_{r+1}(s,D).
\]
Thus $(u_B)_B\in\mathcal D_s$. As $\eta>0$ and $\mathcal M$ were arbitrary, this proves the closure assertion for finite sums. For a pointwise weak-star limit, choose first a single sum approximating the finitely many values $(T\nu)(B)$ and then apply the preceding argument. Such a choice is possible because every $B$ is clopen and the bound $C_0$ is uniform.

If $F_B=0$, replace $u_B$ by zero. This does not increase the error and preserves membership in $\mathcal D_s$, since we may put $b_B=0$. We henceforth restrict $\mathcal D_s$ to tuples with these zero coordinates.

We next impose the uniform inequalities. To the given list, add all sign inequalities for the first part of~\eqref{eq:2.1}. These hold at the target since
\[
 \sum_B|F_B(\nu)|\le\|T\nu\|_{\TV}\le\nu(K)\quad(\nu\ge0).
\]
For every atom $I$ of $\mathcal F_s$ and $B$ disjoint from $[I]_q$, the support condition implies $F_B(\mathbf1_I\nu)=0$. We thus add, with upper bound zero, the inequalities corresponding to all choices of signs in
\[
 \mathbf1_I\sum_{B\cap[I]_q=\varnothing}\pm u_B\le0.
\]
Indeed, $[I]_q$ is a union of atoms of $\mathcal F_s^q$. Thus $B\cap[I]_q=\varnothing$ if and only if the prescribed label of $B$ misses $I$. Taking the maximum over the signs at $z\in I$ gives exactly the leakage sum.

For $u\in\mathcal D_s$, consider the finite vector of moment errors and the list of continuous functions
\[
 e_{\nu B}(u):=\nu(u_B)-F_B(\nu),\quad
 f_h(u):=\sum_B c_{hB}u_B-v_h,
\]
where $\nu\in\mathcal M$ and $h$ runs through the enlarged list. In the corresponding product of Euclidean space and copies of $C(K)$, let
\[
 \mathcal E:=\overline{\{(e(u),f(u)+w):u\in\mathcal D_s,\ w_h\ge0\text{ for all }h\}}^{\|\cdot\|}.
\]
If $u,u'\in\mathcal D_s$, we may take a common end by increasing the smaller one. The defining representations then give $\theta u+(1-\theta)u'\in\mathcal D_s$ for $0\le\theta\le1$ rational. Since $e,f$ are affine and $\mathcal E$ is closed, $\mathcal E$ is convex.

Suppose that $0\notin\mathcal E$. By strict separation and the representation of $C(K)^*$ by measures, there exist real numbers $a_{\nu B}$, signed measures $\nu_h$ and $\beta>0$ such that
\[
 \beta\le\sum_{\nu,B}a_{\nu B}e_{\nu B}(u)
       +\sum_h\nu_h(f_h(u)+w_h)
 \qquad(u\in\mathcal D_s,\ w_h\ge0).
\]
Fix $h$ and take $w_h=t w$ with $w\ge0$ continuous and $t>0$, keeping the other coordinates zero. Letting $t\to\infty$ shows that $\nu_h(w)\ge0$. Thus every $\nu_h$ is positive.

Apply the closure assertion to the finite set $\mathcal M\cup\{c_{hB}\nu_h:h,B\}$. There are $u^{(n)}\in\mathcal D_s$ such that
\[
 e_{\nu B}(u^{(n)})\to0,\qquad
 \nu_h(c_{hB}u_B^{(n)})\to F_B(c_{hB}\nu_h)
\]
for all the indicated indices. Taking $w_h=0$ and passing to the limit in the separating inequality, we obtain
\[
 \beta\le \sum_h\left(\sum_B F_B(c_{hB}\nu_h)-\nu_h(v_h)\right)\le0.
\]
Here the last inequality holds by the hypotheses and the inequalities added above, since $\nu_h\ge0$. This contradicts $\beta>0$, so $0\in\mathcal E$.

Choose a rational $0<\eta<2^{-s}$. By the definition of $\mathcal E$, we may choose $u\in\mathcal D_s$ and $w_h\ge0$ such that
\[
 \sum_B|e_{\nu B}(u)|<\eta\quad(\nu\in\mathcal M),\qquad
 \|f_h(u)+w_h\|_\infty<\eta\quad\text{for all }h.
\]
In particular, $f_h(u)\le\eta$. Taking the maximum over the signs in the two families of added inequalities, we see that the absolute sum is at most $1+\eta$ and the leakage is at most $\eta$. Put $\widetilde u_B=u_B/(1+\eta)$. Then~\eqref{eq:2.1} holds, and
\[
 \sum_B c_{hB}\frac{u_B}{1+\eta}-v_h
 \le\frac{\eta(1+\|v_h\|_\infty)}{1+\eta}.
\]
Moreover, for each $\nu\in\mathcal M$,
\[
 \sum_B|\nu(\widetilde u_B)-F_B(\nu)|
 \le\frac{\sum_B|e_{\nu B}(u)|+\eta\sum_B|F_B(\nu)|}{1+\eta}
 \le\frac{\eta(1+\|\nu\|_{\TV})}{1+\eta}.
\]
As the two lists are finite, choosing $\eta$ sufficiently small gives the prescribed bounds $\alpha$ and $\delta$. Rational scaling preserves membership in $\mathcal D_s$. Increasing $D$ to include the depths of the $\widetilde u_B$ and all ends in the representations, we obtain a rule G array $U$ of rank $r+1$ with usable start $s$.

Finally, let $\tau_B$ denote the prescribed label of $B$. For $f\in C(K^q)$, put $f_s=\sum_B f(\tau_B)\mathbf1_B$. Since
\[
 (T_U\nu)(f)-(T\nu)(f_s)
 =\sum_B f(\tau_B)\bigl(\nu(\widetilde u_B)-F_B(\nu)\bigr),
\]
we obtain for $\nu\in\mathcal M$
\[
 |(T_U\nu-T\nu)(f)|\le\delta\|f\|_\infty+
 \|\nu\|_{\TV}\|f_s-f\|_\infty.
\]
For any finite family of functions $f$, we have $\|f_s-f\|_\infty\to0$ uniformly over the family. We can take $s$ arbitrarily large with $G(s)>C_0$ and then $\delta$ arbitrarily small. Thus every product neighborhood of $T$ contains $T_U$ with $u_{r+2}(U)$ arbitrarily large, proving that $T\in\mathcal H_{r+1,q}$.
\end{proof}

When the coordinates range over disjoint clopen sets, the support condition allows us to separate their contributions to the output.

\begin{lemma}\label{lem:4.2}
Let $A=A_1\times\cdots\times A_q$ with the $A_j\subset K$ pairwise disjoint and clopen. Let $\rho$ be a positive measure carried by $A$ such that $(\pi_j)_*\rho\ll\gamma$ for every $j$, where $\gamma$ is a finite positive measure on $K$. For a linear contraction $H:M(K)\to M(K^q)$ satisfying the support condition, let
\[
 T:=P_\rho H,\quad h_j:=T(\gamma\restriction A_j),\quad f_\nu:=\frac{dP_\gamma\nu}{d\gamma}.
\]
Then, for every $\nu\in M(K)$,
\begin{equation}\label{eq:4.2}
 T\nu=\sum_{j=1}^q f_\nu(z_j)h_j,\quad
 (\pi_j)_*|h_j|\le\gamma\restriction A_j,\quad z=(z_1,\ldots,z_q)\in A.
\end{equation}
\end{lemma}

\begin{proof}
If $\nu\perp\gamma$, choose a Borel set $U$ carrying $\nu$ with $\gamma(U)=0$. The support condition places $H\nu$ on $[U]_q$, and
\[
 \rho([U]_q)\le\sum_{j=1}^q(\pi_j)_*\rho(U)=0.
\]
Thus $T\nu=0$. An input carried by the complement of $\bigcup_j A_j$ also contributes zero, since no tuple in $A$ meets that complement.

Fix $j$ and a Borel set $D\subset A_j$. Decompose $\gamma\restriction A_j$ into its restrictions to $D$ and $A_j\setminus D$. On $A$, only coordinate $j$ can meet $A_j$. The two outputs under $T$ are therefore carried by $\{z_j\in D\}$ and $\{z_j\in A_j\setminus D\}$, respectively. Since their sum is $h_j$,
\[
 T(\gamma\restriction D)=\mathbf1_{\{z_j\in D\}}h_j,\quad
 |h_j|(\{z_j\in D\})=\|T(\gamma\restriction D)\|_{\TV}\le\gamma(D).
\]
This proves the marginal estimate and, by linearity, the identity in~\eqref{eq:4.2} for simple densities. For $f\in L^1(\gamma)$, the same estimate implies
\[
 \|f(z_j)h_j\|_{\TV}=\int|f|\,d(\pi_j)_*|h_j|
 \le\int_{A_j}|f|\,d\gamma.
\]
Thus the term $f(z_j)h_j$ is independent of the representative of $f$ and depends continuously on $f$ in $L^1(\gamma)$. If $f_n$ are simple functions converging to $f_\nu$ in $L^1(\gamma)$, then
\[
 T\nu=T(P_\gamma\nu)=\lim_n T(f_n\gamma)
 =\lim_n\sum_{j=1}^q f_n(z_j)h_j
 =\sum_{j=1}^q f_\nu(z_j)h_j
\]
in the variation norm. This proves~\eqref{eq:4.2}.
\end{proof}

\section{Barycenters and singular measures}\label{sec:5}
Throughout the rest of the proof of Theorem~\ref{thm:1}, let $C$ be a nonempty convex subset of $\mathcal K\cap Z$, closed in $Z$, with $\ext C=\varnothing$. Given $x\in C$, we shall first represent $x$ as the barycenter of a probability measure concentrated on $\overline C^{w^*}\setminus Z$. We shall then apply Lemma~\ref{lem:2.1}\textup{(iii)} to the points in this representation.

\subsection{A representation of points of $C$}\label{sec:5.1}

In Section~\ref{sec:8}, we shall change the probability measure several times. For this reason, we need the additional assertion~\eqref{eq:5.1} in the following lemma.

\begin{lemma}\label{lem:5.1}
For every $x\in C$, there exist a probability measure $\chi$ on a standard Borel space and a weak-star measurable map $t\mapsto e_t$ on its completion such that
\[
e_t\in\overline C^{w^*}\subset\mathcal K,\quad
e_t\notin Z\ \text{almost surely},\quad
\int e_t\,d\chi(t)=x.
\]
Moreover, for every probability density $f$ with respect to $\chi$,
\begin{equation}\label{eq:5.1}
\int f(t)e_t\,d\chi(t)\in C.
\end{equation}
All integrals with values in the bidual are weak-star integrals.
\end{lemma}

\begin{proof}
Put $L:=\overline C^{w^*}$. Since $\mathcal K$ is weak-star closed, we have $L\subset\mathcal K\subset B_{Z^{**}}$. By Lemma~\ref{lem:2.1}\textup{(i)}, $Z^*$ is separable. Thus $L$ is weak-star compact and metrizable. By the Hahn--Banach theorem, $L\cap Z=\overline C^{\,w}=C$. Moreover, if $(x_j)$ is a norm dense sequence in $C$, then
\[
C=\bigcap_{n\ge1}\bigcup_{j\ge1}\left(L\cap\left(x_j+\frac{1}{n}B_{Z^{**}}\right)\right),
\]
since $Z$ is norm closed in $Z^{**}$ and $C$ is norm closed in $Z$. Each set in parentheses is weak-star closed. In particular, $C$ is a Borel subset of $L$.

We proceed by transfinite induction. For each countable ordinal $\alpha$ reached in the induction, we construct a probability measure on $L^{\alpha+1}$. For each $\beta<\alpha$, its marginal on $L^{\beta+1}$ must coincide with the measure already constructed at stage $\beta$. Denote the coordinate maps by $e_\beta$ and the completion of $\sigma(e_\xi:\xi\leq\beta)$ by $\mathcal D_\beta$. We shall show at each step that
\[
\mathbb E[e_\alpha(z^*)\mid\mathcal D_\beta]=e_\beta(z^*)
\quad(\beta\le\alpha,\ z^*\in Z^*)
\]
and, for each $\mathcal D_\alpha$-measurable $f$,
\[
 f\ge0,\quad \mathbb E f=1
 \quad\Longrightarrow\quad \mathbb E(fe_\alpha)\in C.
\]
For $\alpha=0$, we take $e_0=x$ almost surely. Both assertions hold in this case. We stop as soon as $\Pr(e_\alpha\in C)=0$.

Suppose that the measure has been defined up to $\alpha$ and that $E:=\{e_\alpha\in C\}$ has positive probability. Put $e_{\alpha+1}=e_\alpha$ on $E^c$. To define $e_{\alpha+1}$ on $E$, consider the Borel set
\[
\{(y,u,v)\in C^3:u\ne v,\ 2y=u+v\}.
\]
Since $\ext C=\varnothing$, each $y\in C$ belongs to the relative interior of a nondegenerate segment in $C$. Taking two points of the segment equidistant from $y$, we see that the section at $y$ is nonempty. By~\cite[Theorems~18.1 and~29.9]{Kechris}, we can choose $(u(y),v(y))$ measurably for the completed law of $e_\alpha$ on $E$. Take Borel versions outside a null set. Conditionally on $\mathcal D_\alpha$, give $u(e_\alpha)$ and $v(e_\alpha)$ probability $1/2$ each on $E$. This defines the required extension of the measure. For $z^*\in Z^*$, we have on $E$
\[
 \mathbb E[e_{\alpha+1}(z^*)\mid\mathcal D_\alpha]
 =\tfrac12\bigl(u(e_\alpha)+v(e_\alpha)\bigr)(z^*)=e_\alpha(z^*).
\]
The same equality holds on $E^c$ by definition. Taking conditional expectations with respect to $\mathcal D_\beta$, $\beta\leq\alpha$, proves the first assertion.

Let $f$ be a $\mathcal D_{\alpha+1}$-measurable probability density and put $\lambda:=\mathbb E(f\mathbf1_E)$. On $E$, the map $e_{\alpha+1}$ takes values in $C$ and is Bochner measurable in $Z$, since $Z$ is separable and its norm balls are Borel on $C$. If $\lambda>0$, the restriction of $f/\lambda$ to $E$ is a probability density on $E$. By closed convexity, we have
\[
\frac{\mathbb E(f\mathbf1_Ee_{\alpha+1})}{\lambda}\in C.
\]
If $\lambda<1$, then $\mathbf1_{E^c}\mathbb E[f\mid\mathcal D_\alpha]/(1-\lambda)$ is a $\mathcal D_\alpha$-measurable probability density. Since $e_{\alpha+1}=e_\alpha$ on $E^c$, the induction hypothesis gives
\[
\frac{\mathbb E(f\mathbf1_{E^c}e_{\alpha+1})}{1-\lambda}
=\mathbb E\left(\frac{\mathbf1_{E^c}\mathbb E[f\mid\mathcal D_\alpha]}{1-\lambda}e_\alpha\right)\in C.
\]
Thus $\mathbb E(fe_{\alpha+1})\in C$ by convexity, with coefficients $\lambda$ and $1-\lambda$. If either coefficient is zero, we use only the other term.

Let $\alpha$ be a countable limit ordinal. We first define a probability measure on $L^\alpha$ with all the prescribed marginals. Indeed, each marginal condition defines a closed subset of the weak-star compact space of probability measures on $L^\alpha$, since the coordinate projections are continuous. Given finitely many of these conditions, take the prescribed measure for the largest of the ordinals involved and put all the remaining coordinates equal to $x$. By consistency, this measure satisfies all the given conditions. The assertion follows by compactness.

Choose $\alpha_n<\alpha$ with $\alpha_n\uparrow\alpha$ and a norm dense sequence $(z_j^*)$ in $B_{Z^*}$. Fix $j$ and put $X_n:=e_{\alpha_n}(z_j^*)$. Then $|X_n|\leq1$ and $\mathbb E[X_m\mid\mathcal D_{\alpha_n}]=X_n$ for $m\geq n$. We show that $(X_n)$ converges almost surely. Given $\delta>0$, let
\[
 F_k:=\{|X_k-X_n|>\delta\}
       \cap\bigcap_{n\leq i<k}\{|X_i-X_n|\leq\delta\}
       \quad(n\leq k\leq m).
\]
Since $F_k\in\mathcal D_{\alpha_k}$, conditional Jensen's inequality yields
\[
 \delta^2\Pr(F_k)\leq\mathbb E\bigl(\mathbf1_{F_k}|X_k-X_n|^2\bigr)
 \leq\mathbb E\bigl(\mathbf1_{F_k}|X_m-X_n|^2\bigr).
\]
The $F_k$ are pairwise disjoint and $\mathbb E(X_mX_n)=\mathbb E X_n^2$. Summing over $k$, we obtain
\[
\delta^2\Pr\left(\max_{n\le k\le m}|X_k-X_n|>\delta\right)
\le\mathbb E|X_m-X_n|^2=\mathbb E X_m^2-\mathbb E X_n^2.
\]
Consequently, $b:=\lim_m\mathbb E X_m^2$ exists and $b\leq1$. Letting $m\to\infty$ and using the triangle inequality, we get
\[
 \Pr\left(\sup_{k,l\geq n}|X_k-X_l|>2\delta\right)
 \leq\frac{b-\mathbb E X_n^2}{\delta^2}\longrightarrow0.
\]
The events on the left decrease with $n$. Taking $\delta$ successively in $\mathbb Q\cap(0,\infty)$ proves almost sure convergence.

We may assume that the limits exist simultaneously for all $j$ outside one null set. At each such point, any two weak-star cluster points of $(e_{\alpha_n})$ agree on all $z_j^*$ and hence are equal. By compactness and metrizability of $L$, the sequence converges weak-star to some $e_\alpha\in L$. Assign the value $x$ on the exceptional set. This defines a measurable map on the completed space. Adjoining it as the last coordinate gives the measure on $L^{\alpha+1}$.

Fix $\beta<\alpha$, $D\in\mathcal D_\beta$ and $z^*\in Z^*$. For all sufficiently large $n$, we have $\beta\leq\alpha_n$. Thus, by bounded convergence and the induction hypothesis,
\[
\mathbb E\bigl(\mathbf1_D e_\alpha(z^*)\bigr)
=\lim_{n\to\infty}\mathbb E\bigl(\mathbf1_D e_{\alpha_n}(z^*)\bigr)
=\mathbb E\bigl(\mathbf1_D e_\beta(z^*)\bigr),
\]
which proves the conditional expectation identity. Since $e_\alpha$ is measurable with respect to the preceding coordinates modulo null sets,
\[
 \mathcal D_\alpha=\sigma\left(\bigcup_{n\geq1}\mathcal D_{\alpha_n}\right)
 \quad\text{modulo null sets}.
\]
Let $f$ be a $\mathcal D_\alpha$-measurable probability density and set $f_n:=\mathbb E[f\mid\mathcal D_{\alpha_n}]$. For any $\varepsilon>0$, choose a simple function $g$ measurable with respect to some $\mathcal D_{\alpha_N}$ with $\|f-g\|_1<\varepsilon$. Such functions are dense in $L^1$ since the union of the increasing $\sigma$-fields is a generating algebra. For $n\geq N$,
\[
 \|f_n-f\|_1
 \leq\|\mathbb E[f-g\mid\mathcal D_{\alpha_n}]\|_1+\|g-f\|_1
 <2\varepsilon.
\]
Each $f_n$ is a probability density. Applying the conditional expectation identity with $\beta=\alpha_n$ and then the induction hypothesis, we obtain
\[
\mathbb E(f_n e_\alpha)=\mathbb E(f_n e_{\alpha_n})\in C,\quad
\|\mathbb E((f_n-f)e_\alpha)\|_{Z^{**}}\leq\|f_n-f\|_1.
\]
It follows that $\mathbb E(fe_\alpha)$ is the norm limit of elements of $C$. This proves the second assertion at the limit ordinal.

It remains to show that $\Pr(e_\alpha\in C)=0$ for some countable ordinal $\alpha$. Fix a norm dense sequence $(z_j^*)$ in $B_{Z^*}$ and let
\[
F(e):=\sum_{j\ge1}2^{-j}e(z_j^*)^2\quad(e\in L).
\]
Put $b_\alpha:=\mathbb E F(e_\alpha)$. For $\beta\leq\alpha$, the conditional expectation identity gives
\[
 b_\alpha-b_\beta
 =\sum_{j\geq1}2^{-j}\mathbb E\bigl|(e_\alpha-e_\beta)(z_j^*)\bigr|^2\geq0.
\]
Here the marginal of $e_\beta$ is unchanged at stage $\alpha$. Moreover, if $u\ne v$ are the two points chosen at a successor step, then
\[
\frac{F(u)+F(v)}{2}-F\left(\frac{u+v}{2}\right)
=\frac{1}{4}\sum_{j\ge1}2^{-j}\bigl((u-v)(z_j^*)\bigr)^2>0.
\]
The inequality is strict since the $z_j^*$ separate points of $L$. Hence $\mathbb E[F(e_{\alpha+1})\mid\mathcal D_\alpha]-F(e_\alpha)$ is positive almost everywhere on $\{e_\alpha\in C\}$ and zero elsewhere. In particular,
\[
 \Pr(e_\alpha\in C)>0\quad\Longrightarrow\quad b_\alpha<b_{\alpha+1}.
\]
If the induction continued through all countable ordinals, we could choose $r_\alpha\in\mathbb Q\cap(b_\alpha,b_{\alpha+1})$ for each $\alpha<\omega_1$. Since $b_{\alpha+1}\leq b_\beta$ for $\alpha<\beta$, the $r_\alpha$ would be distinct, a contradiction.

At the first ordinal $\alpha$ for which $\Pr(e_\alpha\in C)=0$, take $\chi$ to be the distribution of $e_\alpha$ on $L$ and set $e_t=t$. Since $L\cap Z=C$, we have $e_t\notin Z$ almost surely. Taking $\beta=0$ gives $\int e_t\,d\chi(t)=x$. Finally, if $f$ is a probability density with respect to $\chi$, then $f(e_\alpha)$ is a probability density on the coordinate space. Thus
\[
 \int f(t)e_t\,d\chi(t)=\mathbb E\bigl(f(e_\alpha)e_\alpha\bigr)\in C,
\]
as desired.
\end{proof}

\subsection{Choice of measurable data}\label{sec:5.2}
We give the measurability details needed in Lemma~\ref{lem:5.2} and Proposition~\ref{prop:6.3}. On each variation ball in $M(K^q)$, the weak-star Borel $\sigma$-field is generated by the maps $\nu\mapsto\nu(B)$, $B$ clopen, since clopen step functions are uniformly dense in $C(K^q)$. For each such $B$, we have
\[
|\nu|(B)=\sup_{\mathcal Q}\sum_{D\in\mathcal Q}|\nu(D)|,
\]
where $\mathcal Q$ runs through the finite clopen partitions of $B$. Indeed, this supremum is the supremum of $\nu(g)$ over clopen step functions with $|g|\leq\mathbf1_B$ and equals $|\nu|(B)$ by regularity. There are only countably many such partitions. Thus $\nu\mapsto|\nu|$ is Borel. By the monotone class theorem, the integral of a bounded jointly Borel function against a positive Borel kernel is Borel. For signed kernels, apply this result to the positive and negative parts.

Let $\nu$ be a signed measure and $\gamma$ a positive measure on $K^q$. Put $\xi:=|\nu|+\gamma$ and denote by $I_n$ the atom of $\mathcal F_n^q$ containing $z$. We have
\[
u(z):=\lim_n\frac{\nu(I_n)}{\xi(I_n)}=\frac{d\nu}{d\xi}(z),\quad
v(z):=\lim_n\frac{\gamma(I_n)}{\xi(I_n)}=\frac{d\gamma}{d\xi}(z)
\quad\text{for $\xi$-almost every $z$.}
\]
Indeed, the ratios are the conditional expectations of the two derivatives with respect to $\mathcal F_n^q$. The derivatives are bounded by one in absolute value. The martingale argument in the proof of Lemma~\ref{lem:5.1} gives almost sure convergence, and approximation by clopen step functions gives convergence in $L^1(\xi)$ to the respective derivatives. Taking zero for undefined ratios and missing limits, we obtain versions jointly Borel in $\nu,\gamma$ and $z$. Since $\gamma$ and $\xi$ are equivalent on $\{v>0\}$ and $\gamma(\{v=0\})=0$, we obtain
\[
P_\gamma\nu=\mathbf1_{\{v>0\}}\nu,\quad
\frac{dP_\gamma\nu}{d\gamma}=\mathbf1_{\{v>0\}}\frac{u}{v}
\]
with the second expression taken to be zero on $\{v=0\}$. In particular, these choices of the projection and the density are Borel. For kernels on a completed probability space, we first take Borel versions on a set of full measure.

We next consider the simultaneous choice of the values of one operator on a finite or countable family of inputs. Let $\nu_{t,j}\in M(K)$ be Borel kernels with $\|\nu_{t,j}\|_{\TV}\leq M_j$ and put
\[
 Y:=\prod_j M_j B_{M(K^q)},\qquad
 \Phi_t(H):=(H\nu_{t,j})_j.
\]
Equip $Y$ with a metric $d$ inducing the product of the weak-star topologies. We claim that the set of pairs $(t,y)$ with $y\in\Phi_t(\mathcal H_{r,q})$ is Borel. In fact, for each fixed $t$, we have
\[
\Phi_t(\mathcal H_{r,q})=\bigcap_{s\ge1}
 \overline{\{(T_U\nu_{t,j})_j:\rk U\leq r,\ \arity U=q,\ u_{r+1}(U)\geq s\}}.
\]
To see this, let $\mathcal C_s$ be the closure of the corresponding set of operators $T_U$ in the full product of Section~\ref{sec:4}. For fixed $t$, $\Phi_t$ is continuous in the product topology. Since $\mathcal C_s$ is compact, its image is precisely the $s$th closure on the right. If $y$ belongs to all these closures, the decreasing compact sets $\mathcal C_s\cap\Phi_t^{-1}(\{y\})$ are nonempty. An operator in their intersection realizes $y$ and belongs to $\mathcal H_{r,q}$. The converse is immediate.

It follows that $y\in\Phi_t(\mathcal H_{r,q})$ if and only if for every $s,n\geq1$ there exists an array $U$ as above with
\[
 d\bigl(y,(T_U\nu_{t,j})_j\bigr)<1/n.
\]
For fixed $U$, this is a Borel condition on $(t,y)$, and the family of arrays is countable. This proves the claim.

We may now impose any further Borel conditions on $(t,y)$. The projection of the resulting Borel set onto the parameter space is analytic and hence universally measurable by~\cite[Theorem~29.7]{Kechris}. By the Jankov--von Neumann selection theorem~\cite[Theorems~18.1 and~29.9]{Kechris}, we can choose $y$ universally measurably on this projection. Thus the tuple is measurable for the completed probability. We shall only use the existence of an operator realizing the chosen tuple.

\subsection{Singularity of the marginals}\label{sec:5.3}
Fix $x\in C$ and the law of Lemma~\ref{lem:5.1}. By~\eqref{eq:2.6}, each $e_t$ is in the norm closure of $bM(K)$. The seminorms~\eqref{eq:2.5} are Borel on bounded balls, being defined by countable suprema and limits. Since $e_t\notin Z$ almost surely, it follows from Lemma~\ref{lem:2.1}\textup{(iii)} and countability that we can choose integers $r_0\geq0$, $q_0\geq1$ and a rational $0<d_0\leq1$ with
\[
T_*:=\{t:p_{r_0,q_0}(e_t)>d_0\},\quad \chi(T_*)>0.
\]

Before approximating $e_t$, fix the constants in~\eqref{eq:6.1}--\eqref{eq:6.3} below for every $1\leq q\leq q_0$. They depend only on $(r_0,q_0,d_0)$ and $q$. Choose the same rational $\varepsilon>0$ for all these arities so that~\eqref{eq:6.4} holds for each and $a(r_0,q_0)\varepsilon<d_0/8$. We now select a measurable kernel $\mu_t$ satisfying
\begin{equation}\label{eq:5.2}
\|e_t-b\mu_t\|\leq\varepsilon,\quad \|\mu_t\|_{\TV}\leq M<\infty.
\end{equation}
Indeed, take $n$ with $\epsilon_n\leq\varepsilon$ in~\eqref{eq:2.6} and let $M:=A_n$. By Lemma~\ref{lem:2.1}\textup{(ii)}, the norm constraint is weak-star closed on the two bounded sets, so the preceding selection theorem applies. Repeating the choice at accuracies $2^{-l}$ yields measurable kernels with
\[
\|e_t-b\mu_{t,l}\|\leq2^{-l},\quad \|\mu_{t,l}\|_{\TV}\leq M_l
\quad(l\geq1),
\]
where $M_l$ depends only on $l$.

We shall show that, on a set of positive probability, there exists a nonzero $H\mu_t$ all of whose marginals in variation are absolutely continuous with respect to one measure $\gamma_t$. The order of the quantifiers in \textup{(i)} below will be important.

\begin{lemma}\label{lem:5.2}
On a measurable subset of $T_*$ of positive probability, there is a uniformly bounded measurable family of positive measures $\gamma_t$ with the following properties.
\begin{enumerate}
\item[\textup{(i)}] For every fixed finite positive measure $\rho$ on $K$,
\[
\gamma_t\perp\rho\quad\text{for almost every $t$}.
\]
The exceptional set may depend on $\rho$.
\item[\textup{(ii)}] For almost every $t$, there are an integer $1\leq q\leq q_0$ and an operator $H\in\mathcal H_{r_0+3,q}$ such that
\begin{equation}\label{eq:5.3}
\|H\mu_t\|_{\TV}\geq\frac{d_0}{100\cdot 2^{q_0}},\quad
(\pi_j)_*|H\mu_t|\ll\gamma_t\quad(1\leq j\leq q).
\end{equation}
\end{enumerate}
\end{lemma}

\begin{proof}
We first show that the singular part of $\mu_t$ with respect to the average of the $|\mu_t|$ has a large value on some test. Put
\[
\theta_0:=\int|\mu_t|\,d\chi(t),\quad
a_t:=P_{\theta_0}\mu_t,\quad \sigma_t:=\mu_t-a_t.
\]
The densities of the $a_t$ with respect to $\theta_0$ are jointly measurable by Section~\ref{sec:5.2}. Since $L^1(\theta_0)$ is separable, $t\mapsto a_t$ is Bochner measurable in the variation norm. Indeed, its distance to each member of a countable dense subset of $L^1(\theta_0)\theta_0$ is measurable.

Write $p:=p_{r_0,q_0}$ and denote by $p_s$ the supremum in~\eqref{eq:2.5} before taking the limit. Then
\[
 p_s\downarrow p,\qquad p_s(e)\leq a(r_0,q_0)\|e\|,\qquad p|_Z=0,
\]
where the last assertion follows from the decay after~\eqref{eq:2.4}. For every measurable $B$ with $\chi(B)>0$, we claim that
\[
p\left(\int_B ba_t\,d\chi\right)
=p\left(\int_B(ba_t-e_t)\,d\chi\right)
\leq\int_B p(ba_t-e_t)\,d\chi.
\]
Indeed, by~\eqref{eq:5.1}, we have $\int_B e_t\,d\chi\in\chi(B)C\subset Z$, which proves the equality. For each test $\phi$ in the definition of $p_s$,
\[
 \left|\int_B(ba_t-e_t)(\phi)\,d\chi\right|
 \leq\int_B p_s(ba_t-e_t)\,d\chi.
\]
Take the supremum over $\phi$ and let $s\to\infty$. The right hand side converges by bounded convergence, since $p_s(ba_t-e_t)\leq a(r_0,q_0)(M+1)$.

Let $\mathcal D_n$ be increasing finite fields generating the parameter space modulo null sets. Dividing by $\chi(B)$ on each atom of positive measure yields
\[
p\bigl(b\mathbb E[a_t\mid\mathcal D_n]\bigr)
\le\mathbb E[p(ba_t-e_t)\mid\mathcal D_n].
\]
Both conditional expectations converge in $L^1$ to the respective functions, the first in the variation norm. This follows by approximation by simple functions as in the proof of Lemma~\ref{lem:5.1}. Passing to a common subsequence with almost sure convergence and using the continuity of $b$ and $p$, we get
\[
 p(ba_t)\leq p(ba_t-e_t)\quad\text{almost surely}.
\]
Since $e_t-ba_t=e_t-b\mu_t+b\sigma_t$, it follows from~\eqref{eq:5.2} that almost everywhere on $T_*$,
\[
 d_0<p(e_t)\leq p(ba_t)+p(e_t-ba_t)
 \leq 2p(b\sigma_t)+2a(r_0,q_0)\varepsilon.
\]
Our choice of $\varepsilon$ gives $p(b\sigma_t)>3d_0/8$. Discard the exceptional null set from $T_*$. Fix an enumeration of the tests. For every sufficiently large integer $s$, choose the first $\phi=\sum_a b_a u_a$ such that
\[
\rk\phi\leq r_0,\quad \arity\phi=q_0,\quad
u_{r_0+1}(\phi)\geq2s,\quad \sigma_t(\phi)>\frac{d_0}{4}.
\]
Such a test exists since $p_{2s}(b\sigma_t)\geq p(b\sigma_t)$ and both signs are allowed. For each $s$, this choice is measurable. Let
\[
\lambda_{t,s}:=\sum_a b_a\sigma_t(u_a)\delta_{\tau_a},\quad
\zeta_{t,s}:=\sum_a|\sigma_t|(|u_a|)\delta_{\tau_a}.
\]
By~\eqref{eq:2.1}, we have
\[
 |\lambda_{t,s}|\leq\zeta_{t,s},\qquad
 \zeta_{t,s}(K^{q_0})=\int\sum_a|u_a|\,d|\sigma_t|\leq M.
\]
We first choose a subsequence for these two measures. More precisely, there exist measurable integer-valued functions $s_n$ on $T_*$ such that for every $t\in T_*$,
\[
s_1(t)<s_2(t)<\cdots,\quad
(\lambda_{t,s_n(t)},\zeta_{t,s_n(t)})\to(\lambda_t,\zeta_t)
\quad\text{weak-star in both coordinates}.
\]
Indeed, let $Y$ be the compact metric product of the two measure balls and write $y_s(t):=(\lambda_{t,s},\zeta_{t,s})$. For each $n$, fix a finite Borel cover of $Y$ by sets of diameter less than $2^{-n}$. Start with the set $J_0$ of all sufficiently large $s$. Having chosen an infinite set $J_{n-1}(t)$, let $V$ be the first member of the $n$th cover for which
\[
 J_n(t):=\{s\in J_{n-1}(t):y_s(t)\in V\}
\]
is infinite. Put $s_0=0$ and $s_n(t)=\min\{s\in J_n(t):s>s_{n-1}(t)\}$. For fixed $V$, the condition that infinitely many indices qualify is the intersection over $m$ of the events that some $s\geq m$ qualifies. Induction therefore gives measurability. For $k,l\geq n$, $y_{s_k(t)}(t)$ and $y_{s_l(t)}(t)$ belong to the same member of the $n$th cover. This proves convergence and measurability of the limit. Since $\zeta_{t,s}\pm\lambda_{t,s}\geq0$ and $\lambda_{t,s}(K^{q_0})=\sigma_t(\phi)>d_0/4$, we get
\[
|\lambda_t|\leq\zeta_t,\quad \lambda_t(K^{q_0})\geq\frac{d_0}{4}.
\]
Denote by $U_{t,s}$ the array with entries $b_au_a$ and labels $\tau_a$, now with start $s$ and the original end. It is a rule G array of rank $r_0+1$ for $G(s)\geq a(r_0,q_0)$. Indeed, for a further mask $(c_a)$, the test $\psi=\sum_a c_ab_au_a$ on the original array satisfies
\[
 \psi=a(\rk\phi,q_0)\widehat\psi,\quad
 a(\rk\phi,q_0)\leq G(s),\quad u_{r_0+1}(\psi)\geq2s.
\]
Also, $I_{d(\phi)}(z)\subset I_s(z)$, so the second sum in~\eqref{eq:2.1} at the new start is bounded by $2^{-d(\phi)}\leq2^{-s}$. In particular,
\[
 T_{U_{t,s}}\sigma_t=\lambda_{t,s}.
\]

We now define
\[
\rho_t:=|\sigma_t|+\sum_{j=1}^{q_0}(\pi_j)_*\zeta_t,\quad
\theta:=\theta_0+\int\rho_t\,d\chi,\quad
\gamma_t:=\rho_t-P_\theta\rho_t,
\]
with $\rho_t=\gamma_t=0$ off $T_*$. In particular, $\gamma_t(K)\le(1+q_0)M$. The singular part of $\theta$ relative to $\theta_0$ is carried by a fixed $\theta_0$-null set $D$. Since
\[
\int|\sigma_t|(D)\,d\chi\leq\theta_0(D)=0,\quad \sigma_t\perp\theta_0,
\]
for almost every $t$, we can choose a $\theta_0$-null carrier of $\sigma_t$ and remove $D$ from it. The resulting set is $\theta$-null and still carries $\sigma_t$. Hence $\sigma_t\perp\theta$ almost surely. Since $|\sigma_t|\leq\rho_t$ on $T_*$, taking singular parts relative to $\theta$ gives $|\sigma_t|\leq\gamma_t$ almost everywhere on $T_*$.

To prove \textup{(i)}, fix $\rho\geq0$ and take a $\theta$-null carrier $D_\rho$ of $\rho-P_\theta\rho$. Then
\[
 \int\gamma_t(D_\rho)\,d\chi(t)\leq\theta(D_\rho)=0.
\]
Since $\gamma_t\perp\theta$, we have $\gamma_t\perp P_\theta\rho$. Moreover, $\gamma_t(D_\rho)=0$ almost surely, so $\gamma_t\perp(\rho-P_\theta\rho)$ almost surely. This proves \textup{(i)}.

We now choose a second subsequence. The measure $\theta$ has been fixed by the first choice. Take a countable dense set $(\nu_j)_{j\geq1}$ in the band $L^1(\theta)\theta$ with the variation norm. Apply the preceding selection argument to the sequence
\[
 \bigl(T_{U_{t,s_n(t)}}\nu_j\bigr)_{j\geq1}
 \ \in\ \prod_{j\geq1}\|\nu_j\|_{\TV}B_{M(K^{q_0})}
 \qquad(n\geq1).
\]
The product is compact and metrizable in the product of the weak-star topologies. Thus we obtain measurable indices $n_1(t)<n_2(t)<\cdots$ for which all the coordinates converge, while the limits $\lambda_t$ and $\zeta_t$ remain unchanged.

For fixed $t$, choose a cluster point $H_t$ of the resulting sequence of operators in the full product of Section~\ref{sec:4}. Since the usable starts tend to infinity, $H_t\in\mathcal H_{r_0+1,q_0}$. Set $S_t:=P_{\zeta_t}H_t$. For every $j$, the value $H_t\nu_j$ is the limit just obtained, independently of the choice of $H_t$. Hence $t\mapsto S_t\nu_j$ is measurable by Section~\ref{sec:5.2}. On the other hand, $H_t\sigma_t=\lambda_t$. Since $|\lambda_t|\leq\zeta_t$, we have
\[
S_t\sigma_t=P_{\zeta_t}\lambda_t=\lambda_t,\quad
(S_t\sigma_t)(K^{q_0})\geq\frac{d_0}{4}.
\]
If $\nu\perp\theta+\gamma_t$, choose a Borel carrier $U$ of $\nu$ with $(\theta+\gamma_t)(U)=0$. Since $\rho_t=P_\theta\rho_t+\gamma_t$, we have
\[
 \zeta_t([U]_{q_0})\leq\sum_{j=1}^{q_0}(\pi_j)_*\zeta_t(U)\leq\rho_t(U)=0.
\]
By the support condition, $H_t\nu$ is carried by $[U]_{q_0}$. Therefore
\[
\nu\perp\theta+\gamma_t\quad\Longrightarrow\quad S_t\nu=0.
\]

We next prove that, for almost every $t\in T_*$, the operator $S_tP_\theta$ is a pointwise weak-star limit of a sequence of operators $S_u$ with $u\in T_*$. The same sequence will work for all $\nu\in M(K)$.
For $t\in T_*$, let
\[
M(t):=\bigl((S_t\nu_j)(B)\bigr)_{j\geq 1,\ B\subset K^{q_0}\ \mathrm{clopen}}.
\]
Write $\chi_*:=\chi|_{T_*}/\chi(T_*)$ and take independent samples $(t_n)$ with common distribution $\chi_*$. By \textup{(i)} and Fubini's theorem, almost surely
\[
\gamma_{t_n}\perp\gamma_{t_m}\quad(n\ne m).
\]
Indeed, for each pair, the event is measurable since singularity is equivalent to
\[
\|\gamma_{t_n}-\gamma_{t_m}\|_{\TV}
=\|\gamma_{t_n}\|_{\TV}+\|\gamma_{t_m}\|_{\TV}.
\]
For fixed $t_m$, the set of $t_n$ satisfying this equality has full $\chi_*$-measure by \textup{(i)} with $\rho=\gamma_{t_m}$. Integrating in $t_m$ and intersecting over the countably many pairs proves the assertion.

The target space of $M$ is a countable product of real lines and has a countable base $\mathcal V$. For $V\in\mathcal V$ with $p_V:=\chi_*(M^{-1}(V))>0$ and any $N\geq1$, independence gives
\[
 \Pr\bigl(M(t_n)\notin V\text{ for all }n\geq N\bigr)
 =\lim_{m\to\infty}(1-p_V)^m=0.
\]
We can therefore fix a sample with the preceding singularity property for which every such $V$ is visited infinitely often. We also take all $t_n$ in the set of full $\chi_*$-measure where the preceding assertions hold.

The set $\bigcup_{V\in\mathcal V,\,p_V=0}M^{-1}(V)$ is $\chi_*$-null. For $t$ outside this set, take a decreasing neighborhood base $(V_k)$ of $M(t)$ in $\mathcal V$. Choose $n_k>n_{k-1}$ successively with $M(t_{n_k})\in V_k$. Then
\[
(S_{t_{n_k}}\nu_j)(B)\to(S_t\nu_j)(B)
\quad\text{for every $j$ and every clopen $B\subset K^{q_0}$.}
\]
Fix such a $t$. For $g\in C(K^{q_0})$ and a clopen step function $g_0$, contractivity gives
\[
 \limsup_k\bigl|((S_{t_{n_k}}-S_t)\nu_j)(g)\bigr|
 \leq2\|\nu_j\|_{\TV}\|g-g_0\|_\infty.
\]
By uniform approximation, the left hand side is zero. Given an arbitrary $\nu\in M(K)$, write
\[
\nu_a:=P_\theta\nu,\quad \nu_s:=\nu-P_\theta\nu.
\]
For every $j$, we have
\begin{align*}
|((S_{t_{n_k}}-S_t)\nu_a)(g)|
&\leq 2\|g\|_\infty\|\nu_a-\nu_j\|_{\TV}\\
&+|((S_{t_{n_k}}-S_t)\nu_j)(g)|.
\end{align*}
Taking the upper limit in $k$ and then approximating $\nu_a$ in variation by members of the dense set, we obtain
\[
S_{t_{n_k}}\nu_a\to S_tP_\theta\nu\quad\text{weak-star}.
\]

Consider now $\nu_s\perp\theta$. For $u=t$ or $u=t_n$, we have $P_{\gamma_u}\nu_a=0$ since $\gamma_u\perp\theta$. Moreover, $\nu_s-P_{\gamma_u}\nu_s$ is singular to $\gamma_u$ by definition and to $\theta$ since its variation is dominated by $|\nu_s|$. Thus
\[
\nu_s-P_{\gamma_u}\nu_s\perp\theta+\gamma_u,
\quad S_u\nu_s=S_uP_{\gamma_u}\nu_s=S_uP_{\gamma_u}\nu.
\]
For each pair $n<m$, choose disjoint complementary Borel carriers $E_{nm}$ and $E_{mn}$ of $\gamma_{t_n}$ and $\gamma_{t_m}$, respectively. Then $E_n:=\bigcap_{m\ne n}E_{nm}$ carries $\gamma_{t_n}$ and the $E_n$ are pairwise disjoint. Since $|P_{\gamma_{t_n}}\nu_s|$ is carried by $E_n$ and dominated by $|\nu_s|$, we obtain
\[
\sum_n\|S_{t_n}\nu_s\|_{\TV}
\leq\sum_n\|P_{\gamma_{t_n}}\nu_s\|_{\TV}
\leq\sum_n|\nu_s|(E_n)\leq\|\nu_s\|_{\TV}.
\]
Hence $S_{t_n}\nu_s\to0$ in variation along the entire sample. Combining the two parts, we obtain along the subsequence chosen from $M(t)$ alone
\[
S_{t_{n_k}}\nu\to S_tP_\theta\nu
\quad\text{weak-star for every $\nu\in M(K)$.}
\]
It follows that $\frac12(S_t-S_{t_{n_k}})$ converges pointwise weak-star to
\[
H':=\frac{1}{2}(S_t-S_tP_\theta)=\frac{1}{2} S_tP_{\gamma_t}.
\]
The last equality follows from $S_t\nu_s=S_tP_{\gamma_t}\nu$. Each difference $\frac12(S_t-S_{t_{n_k}})$ has the form~\eqref{eq:4.1} with $H_t,H_{t_{n_k}}$, projections $P_{\zeta_t},P_{\zeta_{t_{n_k}}}$, identity maps and multipliers $1/2,-1/2$. The cost is at most $a(r_0+1,q_0)$. Also, $\|H'\|\leq1/2$, and $H'$ satisfies the support condition since $|P_{\gamma_t}\nu|\leq|\nu|$ and $S_t$ satisfies it. Lemma~\ref{lem:4.1} gives $H'\in\mathcal H_{r_0+2,q_0}$. Finally,
\[
 P_{\gamma_t}a_t=0,\qquad P_{\gamma_t}\sigma_t=\sigma_t,
\]
since $a_t\ll\theta$ and $|\sigma_t|\leq\gamma_t$. Recalling $S_t\sigma_t=\lambda_t$, we get
\[
H'\mu_t=\frac{1}{2} S_t\sigma_t,\quad
|H'\mu_t|\leq\frac{1}{2}\zeta_t,\quad
\|H'\mu_t\|_{\TV}\geq\frac{d_0}{8}.
\]

We next turn to the marginal condition in~\eqref{eq:5.3}. Choose a Borel carrier $D_t$ of $\gamma_t$ with $\theta(D_t)=0$. For each nonempty $I\subset\{1,\dots,q_0\}$, let
\[
C_I:=\{z\in K^{q_0}:\{j:z_j\in D_t\}=I\}.
\]
Since $P_{\gamma_t}\mu_t$ is carried by $D_t$, the support condition for $S_t$ implies that $H'\mu_t$ is carried by $[D_t]_{q_0}$. This set is the disjoint union of the $2^{q_0}-1$ sets $C_I$. Hence there exists $I$ with
\[
|H'\mu_t|(C_I)\geq\frac{d_0}{8\cdot 2^{q_0}}.
\]
Let $q:=|I|$ and let $p_I$ retain the coordinates in $I$ in increasing order. Choose a Borel sign function $\sigma$ with $\sigma H'\mu_t=|H'\mu_t|$. Define
\[
H\nu:=(p_I)_*\bigl(\mathbf 1_{C_I}\sigma H'\nu\bigr).
\]
If $\nu$ is carried by $U$, then $P_{\gamma_t}\nu$ is carried by $U\cap D_t$. Consequently, $H'\nu$ is carried by $[U\cap D_t]_{q_0}$. Since
\[
 C_I\cap[U\cap D_t]_{q_0}\subset p_I^{-1}([U]_q),
\]
the operator $H$ satisfies the support condition. Also, $\|H\nu\|_{\TV}\leq\|H'\nu\|_{\TV}$, so Lemma~\ref{lem:4.1} gives $H\in\mathcal H_{r_0+3,q}$. We have
\[
 H\mu_t=(p_I)_*(\mathbf1_{C_I}|H'\mu_t|)\geq0,\qquad
 \|H\mu_t\|_{\TV}=|H'\mu_t|(C_I).
\]
For the $j$th retained coordinate $i_j\in I$, we have $z_{i_j}\in D_t$ on $C_I$. As $P_\theta\rho_t$ vanishes on $D_t$, it follows that
\[
(\pi_j)_*|H\mu_t|\leq
\frac{1}{2}\bigl((\pi_{i_j})_*\zeta_t\bigr)\restriction D_t
\leq\frac{1}{2}\rho_t\restriction D_t=\frac{1}{2}\gamma_t.
\]
This proves~\eqref{eq:5.3}.
\end{proof}

\section{Elimination of one coordinate}\label{sec:6}

In this section, we prove Proposition~\ref{prop:6.3}. For fixed $t$, we shall choose the least $q$ for which~\eqref{eq:6.5} holds. We first use this minimality to separate the $q$ coordinates and to determine the sign of each of the measures in~\eqref{eq:6.6}. We then compare two operators. By taking a suitable linear combination of their values at each point, we can make the coefficient of one coordinate vanish. Deleting this coordinate and applying minimality once more gives~\eqref{eq:6.7}.

\subsection{Constants and the choice of arity}\label{sec:6.1}

As mentioned in Section~\ref{sec:5.3}, we first fix $(r_0,q_0,d_0)$ and choose the constants for every $1\leq q\leq q_0$. The choice of $\varepsilon$ in~\eqref{eq:5.2} will be made afterwards. Put
\[
\ell_q:=r_0+3+8(q_0-q),\quad r:=\ell_q+1,\quad\eta_q:=\frac{10^{-5}}{q}.
\]
For a given $q$, we use the weights
\begin{equation}\label{eq:6.1}
a_{\mathrm F}:=a(r+1,q),\quad a_{\mathrm S}:=a(r+2,2q),\quad a_{\mathrm B}:=a(r+3,2q).
\end{equation}
Starting at $q_0$ and proceeding in decreasing order, we define positive rational numbers by
\begin{equation}\label{eq:6.2}
\begin{split}
\delta_{q_0}:=&\frac{d_0}{100\cdot 2^{q_0}},\quad a_q:=\frac{\delta_q}{100\cdot 2^q q^q},\\
\varepsilon'_q:=&\frac{a_q\eta_q}{10^6q},\quad\delta_{q-1}:=\varepsilon'_q\quad(q>1).
\end{split}
\end{equation}
Let $\delta_0:=0$. For each $q$, we abbreviate $a_q$ to $a$ and let
\begin{equation}\label{eq:6.3}
m_0:=\frac{a}{128},\quad M_0:=2a_{\mathrm F},\quad c:=\frac{1}{4M_0a_{\mathrm F}},\quad P_0:=\frac{2}{cm_0}.
\end{equation}
For each triple $(r_0,q_0,d_0)$, we fix one rational $\varepsilon>0$ with $a(r_0,q_0)\varepsilon<d_0/8$ and
\begin{equation}\label{eq:6.4}
a_{\mathrm F}\varepsilon<\frac{m_0}{4},\quad P_0a_{\mathrm B}\varepsilon<\varepsilon'_q
\quad(1\leq q\leq q_0).
\end{equation}
This is possible since the right hand sides are positive and there are only finitely many inequalities. We now choose $\mu_t$ and $M$ as in~\eqref{eq:5.2}.

For convenience, we give the ranks and arities used below. The letters F, S and B refer to the weights in~\eqref{eq:6.1}.
\begin{center}
\begin{tabular}{@{}clc@{}}
\hline
Rank bound & Object & Arity\\
\hline
$\ell_q$ & Initial operator at the chosen arity & $q$\\
$r=\ell_q+1$ & Restriction to disjoint coordinate sets and fixed signs & $q$\\
$r+1$ & Arrays for two finite samples, taken separately (F) & $q$\\
$r+2$ & One forest with paired entries (S) & $2q$\\
$r+3$ & Combined ordinary arrays of several forests (B) & $2q$\\
$r+4$ & Operator recovered from those pairs & $q$\\
$r+5$ & Operator after one coordinate is eliminated & $q-1$\\
\hline
\end{tabular}
\end{center}
The last row is used only for $q>1$. In this case, the new rank is below the bound at arity $q-1$, since
\[
 r+5=\ell_q+6<\ell_q+8=\ell_{q-1}.
\]

Fix $t$ for which~\eqref{eq:5.3} holds, and let $\mu:=\mu_t$ and $\gamma:=\gamma_t$. We choose the \emph{least} $q\in\{1,\ldots,q_0\}$ for which some $H_0\in\mathcal H_{\ell_q,q}$ satisfies
\begin{equation}\label{eq:6.5}
\|H_0\mu\|_{\TV}\geq\delta_q,\quad (\pi_j)_*|H_0\mu|\ll\gamma\quad(1\leq j\leq q).
\end{equation}
Indeed, the operator in~\eqref{eq:5.3} satisfies~\eqref{eq:6.5} at its arity, since $\ell_q\geq r_0+3$ and $\delta_q\leq\delta_{q_0}$ for every $1\leq q\leq q_0$. If $q>1$, we shall use the minimality of $q$ in the following form. For every $V\in\mathcal H_{\ell_{q-1},q-1}$,
\[
 (\pi_i)_*|V\mu|\ll\gamma\quad(1\leq i\leq q-1)
 \quad\Longrightarrow\quad\|V\mu\|_{\TV}<\delta_{q-1}.
\]

We first separate the coordinates and fix the signs of their contributions.

\begin{lemma}\label{lem:6.1}
With $q$ and $H_0$ as in~\eqref{eq:6.5}, there are pairwise disjoint clopen sets $A_1,\ldots,A_q\subset K$, signs $\theta_j\in\{-1,1\}$ and an operator $H\in\mathcal H_{r,q}$ with the following properties. Let
\[
A:=\prod_{j=1}^q A_j,\quad h:=H\mu,\quad h_j:=H(\gamma\restriction A_j).
\]
\begin{enumerate}
\item[\textup{(i)}] The measure $h$ satisfies
\[
h\geq0,\quad h(A)=h(K^q)=a,\quad (\pi_j)_*h\ll\gamma\quad(1\leq j\leq q).
\]
\item[\textup{(ii)}] For every $\nu\in M(K)$, we have
\begin{equation}\label{eq:6.6}
\begin{split}
H\nu=&\sum_{j=1}^q f_\nu(z_j)h_j,\quad \theta_jh_j=|h_j|,\\
|h_j|\sim& h,\quad (\pi_j)_*|h_j|\leq\gamma\restriction A_j\quad(1\leq j\leq q),
\end{split}
\end{equation}
where $\sim$ denotes mutual absolute continuity and $f_\nu$ is as in~\eqref{eq:4.2}.
\end{enumerate}
\end{lemma}

\begin{proof}
Let $\sigma$ be a Borel sign of $H_0\mu$, and let
\[
\lambda_0:=|H_0\mu|,\quad S\nu:=\sigma P_{\lambda_0}H_0\nu,\quad
R:=\{z\in K^q:z_i=z_j\text{ for some }i<j\}.
\]
Then $S\mu=\lambda_0$. Assume first that $q>1$. We claim that $\lambda_0(R)<\delta_{q-1}$. For $z\in R$, put
\[
 j(z):=\max\{j:z_j=z_i\text{ for some }i<j\}
\]
and let $p(z)$ be the tuple obtained by deleting $z_{j(z)}$. The sets $\{z\in R:j(z)=j\}$ are Borel, so $p$ is Borel on $R$. Extend $p$ to a Borel map on $K^q$ and set
\[
V\nu:=p_*(\mathbf1_R S\nu).
\]
If $\nu$ is carried by $U$, then $S\nu$ is carried by $[U]_q$. Every distinct coordinate value of $z\in R$ occurs in $p(z)$. Hence
\[
 R\cap[U]_q\subset p^{-1}([U]_{q-1}),\qquad
 \|V\nu\|_{\TV}\leq\|S\nu\|_{\TV}\leq\|\nu\|_{\TV}.
\]
Applying Lemma~\ref{lem:4.1} to $H_0$ with projection $P_{\lambda_0}$, multiplier $\mathbf1_R\sigma$ and map $p$, we have
\[
V\in\mathcal H_{\ell_q+1,q-1}\subset\mathcal H_{\ell_{q-1},q-1}.
\]
Since $V\mu=p_*(\mathbf1_R\lambda_0)$ and each coordinate of $p(z)$ is a coordinate of $z$, we get
\[
V\mu\ge0,\quad (V\mu)(K^{q-1})=\lambda_0(R),\quad
(\pi_i)_*V\mu\leq\sum_{l=1}^q(\pi_l)_*\lambda_0\ll\gamma.
\]
It follows from the minimality of $q$ that $\lambda_0(R)=\|V\mu\|_{\TV}<\delta_{q-1}$. For $q=1$, we have $R=\varnothing$ and $\lambda_0(R)=\delta_0=0$.

For $n\geq1$, put
\[
 F_n:=\{z\in K^q:I_n(z_i)\ne I_n(z_j)\text{ for }i<j\}.
\]
As $F_n\uparrow K^q\setminus R$, it follows from~\eqref{eq:6.2} and~\eqref{eq:6.5} that
\[
 \lim_{n\to\infty}\lambda_0(F_n)
 =\lambda_0(K^q)-\lambda_0(R)\geq\delta_q-\delta_{q-1}>\delta_q/2.
\]
Fix $n$ with $\lambda_0(F_n)\geq\delta_q/2$. Assign to each atom of $\mathcal F_n$ one of $q$ colors independently and uniformly. Let $A_j$ be the union of the atoms of color $j$ and $A=\prod_j A_j$. If $z\in F_n$, the $q$ colors at its coordinates are independent. If $z\notin F_n$, two of them must coincide. Thus
\[
 \mathbb E\lambda_0(A)=\int\Pr(z\in A)\,d\lambda_0(z)
 =q^{-q}\lambda_0(F_n)\geq\frac{\delta_q}{2q^q}.
\]
Choose a coloring with $\lambda_0(A)\geq\delta_q/(2q^q)$. Put $\rho:=\lambda_0\restriction A$. Then $\mathbf1_A S$ is a contraction satisfying the support condition. Moreover, $P_\rho(\mathbf1_A S)=\mathbf1_A S$ and $(\pi_l)_*\rho\ll\gamma$ for all $l$. By Lemma~\ref{lem:4.2},
\[
\mathbf1_A S\nu=\sum_l f_\nu(z_l)\widetilde h_l,\quad
\widetilde h_l:=\mathbf1_A S(\gamma\restriction A_l).
\]
In particular, $(\pi_l)_*|\widetilde h_l|\leq\gamma\restriction A_l$.

For each $j$, let
\[
u_j:=\frac{d\widetilde h_j}{d(\lambda_0\restriction A)},\quad
D_j:=\{z\in A:u_j(z)=0\}.
\]
Taking Borel versions of the derivatives, we have for every input $\nu$
\[
 \mathbf1_{D_j}S\nu
 =\mathbf1_{D_j}\sum_{l\ne j}f_\nu(z_l)\widetilde h_l.
\]
Suppose that $\nu$ is carried by $U$. Then $f_\nu=0$ $\gamma$-almost everywhere on $K\setminus U$. For each $l\ne j$,
\[
 \int_{\{z_l\notin U\}}|f_\nu(z_l)|\,d|\widetilde h_l|
 \leq\int_{A_l\setminus U}|f_\nu|\,d\gamma=0.
\]
For $q>1$, let $p_j$ delete coordinate $j$. Since all the coordinates $l\ne j$ are retained, the support condition holds for
\[
V_j\nu:=(p_j)_*(\mathbf1_{D_j}S\nu).
\]
It is contractive. Using the multiplier $\mathbf1_{D_j}\sigma$ in Lemma~\ref{lem:4.1} with $H_0$ as before, we obtain $V_j\in\mathcal H_{\ell_q+1,q-1}$. Since $V_j\mu=(p_j)_*(\mathbf1_{D_j}\lambda_0)\geq0$, its marginals are dominated by the corresponding marginals of $\lambda_0$. Minimality gives $\lambda_0(D_j)=\|V_j\mu\|_{\TV}<\delta_{q-1}$. If $q=1$, the sum over $l\ne j$ is empty, so $\mathbf1_{D_1}S\mu=\mathbf1_{D_1}\lambda_0=0$.

The $2^q$ choices of signs partition $A\setminus\bigcup_jD_j$ into the sets
\[
 D(\theta):=\{z\in A:\theta_j u_j(z)>0\text{ for }1\leq j\leq q\}.
\]
Choose $\theta$ maximizing $\lambda_0(D(\theta))$ and put $D:=D(\theta)$. By~\eqref{eq:6.2}, $q\delta_{q-1}\leq a\eta_q/10^6$ and $\delta_q/(2q^q)=50\cdot2^q a$. Consequently,
\[
 \lambda_0(D)\geq 2^{-q}\left(\lambda_0(A)-\sum_j\lambda_0(D_j)\right)
 \geq 2^{-q}\left(\frac{\delta_q}{2q^q}-q\delta_{q-1}\right)\geq a.
\]
We now take
\[
H\nu:=\frac{a}{\lambda_0(D)}\mathbf1_D S\nu.
\]
The multiplier $a\mathbf1_D\sigma/\lambda_0(D)$ has modulus at most one and preserves the support condition. Applying Lemma~\ref{lem:4.1} directly to $H_0$, we have $H\in\mathcal H_{\ell_q+1,q}=\mathcal H_{r,q}$. Moreover,
\[
 h=\frac{a}{\lambda_0(D)}\mathbf1_D\lambda_0,\qquad
 h_j=\frac{a}{\lambda_0(D)}\mathbf1_D\widetilde h_j=u_jh.
\]
Thus $h$ satisfies \textup{(i)}. Since $\theta_j u_j>0$ on $D$, we have $\theta_jh_j=|h_j|\sim h$. Also, $(\pi_j)_*|h_j|\leq(\pi_j)_*|\widetilde h_j|\leq\gamma\restriction A_j$. Multiplying the representation of $\mathbf1_A S\nu$ by $a\mathbf1_D/\lambda_0(D)$ proves~\eqref{eq:6.6}.
\end{proof}

\subsection{An estimate for a second operator}\label{sec:6.2}

Let $W\in\mathcal H_{r+4,q}$. We shall estimate the $h$-measure of the set on which the $j$th term of $P_hW$ is large compared with the $j$th term of $H$.

\begin{lemma}\label{lem:6.2}
With the data of Lemma~\ref{lem:6.1}, suppose that $W\in\mathcal H_{r+4,q}$ satisfies
\[
\|(W\mu)\restriction A\|_{\TV}\leq\varepsilon'_q.
\]
For $1\leq j\leq q$, let
\[
w_j:=W(\gamma\restriction A_j)\restriction A,\quad w_j^a:=P_h w_j,
\]
and define
\[
E_j:=\left\{z\in A:\left|\frac{dw_j^a}{dh}(z)\right|\geq\eta_q\left|\frac{dh_j}{dh}(z)\right|\right\}.
\]
Then for every $j$,
\begin{equation}\label{eq:6.7}
h(E_j)\leq(1+\eta_q^{-1})\delta_{q-1}+\eta_q^{-1}\varepsilon'_q.
\end{equation}
\end{lemma}

\begin{proof}
Fix $j$. Since $h$ is carried by $A$, we have for every $l$
\[
 P_hW(\gamma\restriction A_l)
 =P_h\bigl(W(\gamma\restriction A_l)\restriction A\bigr)=w_l^a.
\]
By Lemma~\ref{lem:4.2},
\[
 P_hW\nu=\sum_{l=1}^q f_\nu(z_l)w_l^a,\qquad
 (\pi_l)_*|w_l^a|\leq\gamma\restriction A_l.
\]
By~\eqref{eq:6.6}, $|dh_j/dh|>0$ $h$-almost everywhere. Hence on $E_j$, the denominator in
\[
g:=\frac{\,\frac{dh_j}{dh}\,}{\,\frac{dw_j^a}{dh}\,}
\]
is nonzero $h$-almost everywhere. Take a Borel version of $g$ on this set and put $g=0$ elsewhere. We may assume that $|g|\leq\eta_q^{-1}$ everywhere. Then
\[
 \mathbf1_{E_j}(h_j-gw_j^a)
 =\mathbf1_{E_j}\left(\frac{dh_j}{dh}-g\frac{dw_j^a}{dh}\right)h=0.
\]
Put
\[
T:=\frac{\mathbf1_{E_j}}{1+\eta_q^{-1}}(H-gP_hW).
\]
For every $\nu\in M(K)$, $T\nu\ll h$ and
\[
 \|T\nu\|_{\TV}
 \leq\frac{\|H\nu\|_{\TV}+\eta_q^{-1}\|P_hW\nu\|_{\TV}}{1+\eta_q^{-1}}
 \leq\|\nu\|_{\TV}.
\]
Using the representations of $H$ and $P_hW$ and the preceding equality on $E_j$, we have
\[
T\nu=\frac{\mathbf1_{E_j}}{1+\eta_q^{-1}}\sum_{l\ne j}f_\nu(z_l)(h_l-gw_l^a).
\]
On the other hand, since $H\mu=h$ and $\|P_hW\mu\|_{\TV}\leq\|(W\mu)\restriction A\|_{\TV}$, we get
\[
 \begin{aligned}
 (1+\eta_q^{-1})(T\mu)(K^q)
 &=h(E_j)-\int_{E_j}g\,d(P_hW\mu)\\
 &\geq h(E_j)-\eta_q^{-1}\|P_hW\mu\|_{\TV}\\
 &\geq h(E_j)-\eta_q^{-1}\varepsilon'_q.
 \end{aligned}
\]

Assume first that $q>1$ and let $p$ delete coordinate $j$. If $\nu$ is carried by $U$, then for each $l\ne j$ the measure $f_\nu(z_l)(h_l-gw_l^a)$ is carried by $\{z:z_l\in U\}$. Indeed, $f_\nu$ vanishes $\gamma$-almost everywhere off $U$, and both $(\pi_l)_*|h_l|$ and $(\pi_l)_*|w_l^a|$ are dominated by $\gamma$. Thus $p_*T\nu$ is carried by $[U]_{q-1}$. Furthermore, $|p_*T\nu|\leq p_*|T\nu|\ll p_*h$, so all its marginals are absolutely continuous with respect to $\gamma$.

We may regard $H$ and $W$ as members of $\mathcal H_{r+4,q}$. The sum of the supremum norms of the two multipliers defining $T$ is at most $(1+\|g\|_\infty)/(1+\eta_q^{-1})\leq1$. Applying Lemma~\ref{lem:4.1} with the same map $p$ in both terms gives
\[
p_*T\in\mathcal H_{r+5,q-1}\subset\mathcal H_{\ell_{q-1},q-1}.
\]
By minimality and the definition of pushforward,
\[
 \delta_{q-1}>\|p_*T\mu\|_{\TV}
 \geq |(p_*T\mu)(K^{q-1})|=|(T\mu)(K^q)|.
\]
Consequently,
\[
 h(E_j)\leq(1+\eta_q^{-1})(T\mu)(K^q)+\eta_q^{-1}\varepsilon'_q
 \leq(1+\eta_q^{-1})\delta_{q-1}+\eta_q^{-1}\varepsilon'_q.
\]
If $q=1$, the sum over $l\ne j$ is empty and $T=0$. The lower estimate for $(T\mu)(K)$ now gives $h(E_1)\leq\eta_1^{-1}\varepsilon'_1$, which is~\eqref{eq:6.7} since $\delta_0=0$.
\end{proof}

\subsection{Finite bounds on a partition}\label{sec:6.3}
We first deduce an integral estimate from Lemma~\ref{lem:6.2}. Since $h\ll|h_j|$ by~\eqref{eq:6.6}, the function $dh/d|h_j|$ belongs to $L^1(|h_j|)$. By density, we can choose nonnegative rational clopen step functions $L_j$ on $A$ such that
\begin{equation}\label{eq:6.8}
\int_A\left|L_j-\frac{dh}{d|h_j|}\right|\,d|h_j|\leq \frac{a}{10^6q}.
\end{equation}
Let $L_*:=\max(1,\max_j\|L_j\|_\infty)$. Let $W\in\mathcal H_{r+4,q}$ be as in Lemma~\ref{lem:6.2}. If $0\leq\theta_jw_j\leq|h_j|$ for every $j$, then
\begin{equation}\label{eq:6.9}
\sum_j\int L_j\,d(\theta_jw_j)\leq\sum_j\left(\eta_qa+h(E_j)+\frac{a}{10^6q}\right)<\frac{a}{10^4}.
\end{equation}
Indeed, $\theta_jw_j=|w_j|\leq|h_j|\ll h$ implies $w_j^a=w_j$. Thus, by~\eqref{eq:6.8},
\[
 \int_A L_j\,d|w_j|
 \leq\int_A \frac{dh}{d|h_j|}\,d|w_j|+\frac{a}{10^6q}
 =\int_A \frac{d|w_j|}{d|h_j|}\,dh+\frac{a}{10^6q}.
\]
Since $|h_j|\sim h$, we have $h$-almost everywhere on $A$
\[
 \frac{d|w_j|}{d|h_j|}
 =\frac{|dw_j^a/dh|}{|dh_j/dh|}
 \leq \eta_q\mathbf1_{A\setminus E_j}+\mathbf1_{E_j}.
\]
This proves the first inequality in~\eqref{eq:6.9}. By~\eqref{eq:6.7} and $\delta_{q-1}\leq\varepsilon'_q$,
\[
 h(E_j)\leq(1+2\eta_q^{-1})\varepsilon'_q
 =\frac{(2+\eta_q)a}{10^6q}.
\]
Summing over $j$ and using $q\eta_q=10^{-5}$ gives the upper bound
$a(10^{-5}+(2+\eta_q)10^{-6}+10^{-6})<a/10^4$.

We shall keep the assumption $\theta_jw_j\geq0$ and replace $\theta_jw_j\leq|h_j|$ by finitely many upper bounds. Choose $p$ so that each $A_j$ belongs to $\mathcal F_p$ and the $L_j$ are constant on the atoms of $\mathcal F_p^q$ in $A$. Denote the partition of $A$ into these atoms by $\mathcal P$. For $B\in\mathcal P$, put
\[
b_{jB}:=\frac{d(\pi_j)_*(|h_j|\restriction B)}{d\gamma},\quad
L_{jB}:=L_j|_B\ \text{(constant)}.
\]
We choose nonnegative rational clopen step functions $B_{jB}$ supported on $A_j$, with $\sum_B B_{jB}\leq1$ pointwise, such that
\begin{equation}\label{eq:6.10}
\sum_{j,B}\int|B_{jB}-b_{jB}|\,d\gamma\leq \frac{a}{10^6 L_*}.
\end{equation}
Indeed, by~\eqref{eq:6.6},
\[
\sum_{B\in\mathcal P}b_{jB}=\frac{d(\pi_j)_*|h_j|}{d\gamma}
\leq\mathbf1_{A_j}\quad\text{$\gamma$-almost everywhere}.
\]
Fix $n\geq p$. On each atom of $\mathcal F_n$ of positive $\gamma$-measure, replace each $b_{jB}$ by its average. On the remaining atoms, set the approximation equal to zero. These averages converge in $L^1(\gamma)$ as $n\to\infty$ to $b_{jB}$, and their sum over $B$ is bounded by $\mathbf1_{A_j}$ everywhere. Choose $n$ so large that the sum of the errors is less than $a/(2\cdot10^6 L_*)$. Rounding the finitely many averages down to nonnegative rationals with total $L^1(\gamma)$ error less than the same bound proves~\eqref{eq:6.10}. In particular, $n$ may be larger than $p$.

We can choose the depth $p$ of $\mathcal P$ and then the functions $B_{jB}$ so that the following implication holds for every $W\in\mathcal H_{r+4,q}$.
\begin{equation}\label{eq:6.11}
\left.
\begin{array}{l}
\|(W\mu)\restriction A\|_{\TV}\leq\varepsilon'_q,\\
\theta_jw_j\geq 0,\\
\theta_jw_j(B)\leq\int B_{jB}\,d\gamma\quad(j,B)
\end{array}
\right\}
\quad\Longrightarrow\quad
\sum_{j,B}L_{jB}\theta_j w_j(B)\leq\frac{a}{1000}.
\end{equation}
Suppose otherwise. Keeping the $L_j$ fixed, take $p\to\infty$ and choose the functions $B_{jB}$ so that the left hand side $e_p$ of~\eqref{eq:6.10} tends to zero. This is possible by the preceding approximation. At each depth, let $W_p$ violate~\eqref{eq:6.11} and set $w_{p,j}:=W_p(\gamma\restriction A_j)\restriction A$. By compactness, we may pass to a subnet converging pointwise weak-star to $W\in\mathcal H_{r+4,q}$. Since $A$ is clopen, along this subnet
\[
 (W_p\mu)\restriction A\xrightarrow{w^*}(W\mu)\restriction A,\qquad
 w_{p,j}\xrightarrow{w^*}w_j:=W(\gamma\restriction A_j)\restriction A.
\]
For a fixed clopen set $D\subset A$ and every sufficiently large $p$, $D$ is a union of cells $B$ of $\mathcal P$. Since $\int b_{jB}\,d\gamma=|h_j|(B)$, the hypotheses on $W_p$ give
\[
 \begin{aligned}
 0\leq\theta_jw_{p,j}(D)&\leq\sum_{B\subset D}\int B_{jB}\,d\gamma\\
 &\leq
\sum_{B\subset D}\int b_{jB}\,d\gamma+e_p=|h_j|(D)+e_p.
 \end{aligned}
\]
Passing to the limit gives $0\leq\theta_j w_j(D)\leq |h_j|(D)$ for every clopen $D\subset A$. By uniform approximation of nonnegative continuous functions by nonnegative clopen step functions, we obtain $0\leq\theta_jw_j\leq|h_j|$. By weak-star lower semicontinuity, $\|(W\mu)\restriction A\|_{\TV}\leq\varepsilon'_q$. Finally, $L_j$ is a fixed clopen step function and
\[
 \sum_j\int L_j\,d(\theta_jw_{p,j})
 =\sum_{j,B}L_{jB}\theta_jw_{p,j}(B)>\frac{a}{1000}.
\]
Letting $p$ tend to infinity along the subnet gives
\[
\sum_j\int L_j\,d(\theta_jw_j)\geq\frac{a}{1000},
\]
contrary to~\eqref{eq:6.9}.

\subsection{Uniform choices on part of the law}\label{sec:6.4}
The integers, rational numbers, clopen sets and rational clopen step functions occurring above range over countable sets. Hence there are only countably many possible lists
\begin{equation}\label{eq:6.12}
(r_0,q_0,d_0,q,A_j,\theta_j,L_j,p,B_{jB}).
\end{equation}
Each list includes all the members of the indicated finite families and determines the constants in~\eqref{eq:6.1}--\eqref{eq:6.4}.

In the following proposition, we choose one such list on a set of positive probability.

\begin{proposition}\label{prop:6.3}
We can choose a list as in~\eqref{eq:6.12}, a measurable set $T$ with $\chi(T)>0$ and measurable kernels $h_t,h_{t,j}$ on $T$ with the following properties for every $t\in T$.
\begin{enumerate}
\item[\textup{(i)}] The measures satisfy the mass, support, sign, equivalence and marginal conditions of Lemma~\ref{lem:6.1} and the approximations~\eqref{eq:6.8} and~\eqref{eq:6.10}.
\item[\textup{(ii)}] With $\gamma=\gamma_t$ and $\mu=\mu_t$, implication~\eqref{eq:6.11} holds for every $W\in\mathcal H_{r+4,q}$.
\item[\textup{(iii)}] For some $H\in\mathcal H_{r,q}$, the operator $T_t$ defined in~\eqref{eq:6.13} below satisfies
\[
T_t=P_{h_t}H,\quad T_t\mu_t=h_t.
\]
\end{enumerate}
\end{proposition}

\begin{proof}
Let $S$ be the set of positive probability given by Lemma~\ref{lem:5.2}. By Section~\ref{sec:5.2}, we may choose a Borel subset $S_0\subset S$ with $\chi(S\setminus S_0)=0$ on which $\mu_t$, $\gamma_t$ and all the $\mu_{t,l}$ agree pointwise with their Borel versions. We use this same parameter space $S_0$ for every list~\eqref{eq:6.12} and define both $E$ and $F$ below as subsets of $S_0$.

Fix a list~\eqref{eq:6.12}. Let $E$ consist of those $t\in S_0$ for which there exist measures $h_{t,j}$ on $A$ and a single $H\in\mathcal H_{r,q}$ with
\[
h_{t,j}=H(\gamma_t\restriction A_j)\restriction A\quad(1\le j\le q)
\]
such that the tuple, together with
\[
h_t:=\sum_j\left(\frac{dP_{\gamma_t}\mu_t}{d\gamma_t}\right)(z_j)h_{t,j},
\]
satisfies \textup{(i)}. We show that $E$ is universally measurable and that the measures can be selected measurably.

For each $j$, use the entire output measure $y_j:=H(\gamma_t\restriction A_j)$ as a variable and write $h_{t,j}=y_j\restriction A$. By Section~\ref{sec:5.2}, the set of $(t,(y_j)_j)$ for which a single $H$ realizes the tuple is Borel. First impose the conditions $(\pi_j)_*|h_{t,j}|\leq\gamma_t\restriction A_j$. They can be tested on the countable family of clopen subsets of $K$. On the resulting set, for every $u\in L^1(\gamma_t)$, we have
\[
\int |u(z_j)|\,d|h_{t,j}|\leq\int_{A_j}|u|\,d\gamma_t.
\]
Put $f_t:=dP_{\gamma_t}\mu_t/d\gamma_t$ and $f_t^{(n)}:=\max(-n,\min(n,f_t))$. The integrals defining $\sum_j f_t^{(n)}(z_j)h_{t,j}$ on clopen sets are Borel functions of the variables. Moreover,
\[
 \left\|h_t-\sum_j f_t^{(n)}(z_j)h_{t,j}\right\|_{\TV}
 \leq\sum_j\int_{A_j}|f_t-f_t^{(n)}|\,d\gamma_t
 \leq\|f_t-f_t^{(n)}\|_{L^1(\gamma_t)}\longrightarrow0.
\]
Thus $h_t$ is a Borel function of the same variables. Mass, positivity, support and sign can be tested on clopen sets. For positive measures $\xi,\rho$, the condition $\xi\ll\rho$ is equivalent to $P_\rho\xi=\xi$. This gives Borel tests for the remaining marginal and equivalence conditions. The errors in~\eqref{eq:6.8} and~\eqref{eq:6.10} are Borel as well, by Section~\ref{sec:5.2}, using truncation for nonnegative integrands. Projecting this Borel relation onto the parameter space proves the assertion about $E$. The selection result of Section~\ref{sec:5.2} gives a measurable choice of the tuple on $E$.

Let $F$ be the set of $t\in S_0$ for which \textup{(ii)} fails. For the fixed list, this means that there exists $W\in\mathcal H_{r+4,q}$ satisfying the three hypotheses in~\eqref{eq:6.11} and
\[
 \sum_{j,B}L_{jB}\theta_j
 \bigl(W(\gamma_t\restriction A_j)\bigr)(B)>\frac{a}{1000}.
\]
All four conditions are Borel in $t$ and the tuple
\[
 \bigl(W\mu_t,W(\gamma_t\restriction A_1),\ldots,W(\gamma_t\restriction A_q)\bigr).
\]
It follows from Section~\ref{sec:5.2} that $F$ is universally measurable. Observe that the definition of $F$ involves neither $h_t$ nor the $h_{t,j}$. Thus on $E\setminus F$, the selected tuple satisfies \textup{(i)} and \textup{(ii)} holds for every $W$.

For $\chi$-almost every $t\in S_0$, Lemma~\ref{lem:6.1} gives $H,h,h_j$ satisfying~\eqref{eq:6.6}. In particular, the formula defining $h_t$ holds with $h_t=h$ and $h_{t,j}=h_j$. The choices in~\eqref{eq:6.8}--\eqref{eq:6.11} then give a list for which $t\in E\setminus F$. Since there are only countably many lists, $\chi(E\setminus F)>0$ for at least one of them. Fix this list. Take a Borel subset $T\subset E\setminus F$ of the same measure on which the selected kernels have Borel versions, discarding a null set if necessary.

For $t\in T$ and $\nu\in M(K)$, define
\begin{equation}\label{eq:6.13}
T_t\nu:=\sum_j\left(\frac{dP_{\gamma_t}\nu}{d\gamma_t}\right)(z_j)\,h_{t,j}.
\end{equation}
Fix $t\in T$ and let $H$ realize the selected tuple. By \textup{(i)}, $h_t$ is carried by $A$ and $h_{t,j}\ll h_t$. The part of $H(\gamma_t\restriction A_j)$ outside $A$ is singular to $h_t$. Consequently,
\[
P_{h_t}H(\gamma_t\restriction A_j)=P_{h_t}h_{t,j}=h_{t,j}.
\]
Since $(\pi_j)_*h_t\ll\gamma_t$, Lemma~\ref{lem:4.2} applied with $\rho=h_t$ and $\gamma=\gamma_t$ gives
\[
 P_{h_t}H\nu
 =\sum_j\left(\frac{dP_{\gamma_t}\nu}{d\gamma_t}\right)(z_j)
     P_{h_t}H(\gamma_t\restriction A_j)
 =T_t\nu.
\]
Taking $\nu=\mu_t$ in~\eqref{eq:6.13} yields $T_t\mu_t=h_t$ by the definition of $h_t$. This proves \textup{(iii)}. In particular, $T_t$ is a contraction satisfying the support condition and has the form~\eqref{eq:4.1} with input rank $r$. The truncation argument above applies to any measurable input $\nu_t$ in~\eqref{eq:6.13}. Thus $t\mapsto T_t\nu_t$ is measurable without choosing $H$ measurably.
\end{proof}

In the sequel, we use the minimality of $q$ only through~\eqref{eq:6.11}.

\section{A uniform estimate for a sum of forests}\label{sec:7}

Suppose that a number of forests have already been chosen. To add one more, we shall have to estimate what the preceding forests contribute on each cell. Their contributions are added, with no division by the number of forests. The purpose of Lemma~\ref{lem:7.1} is to obtain an estimate independent of this number. We first fix $x\in C$ and the data of Proposition~\ref{prop:6.3}. At the end of the section, we shall see how to use the same restrictions at different points of $C$.

Let $\mathbb P:=\chi\restriction T/\chi(T)$. For $l\ge1$, define
\begin{equation}\label{eq:7.1}
 \rho_{t,l}:=\sum_{j=1}^q(\pi_j)_*|T_t\mu_{t,l}|,\quad
 \bar\rho_l:=\int_T \rho_{t,l}\,d\mathbb P(t).
\end{equation}
Since $T_t$ is contractive and $\|\mu_{t,l}\|_{\TV}\le M_l$, both measures have mass at most $qM_l$. We also use the measure
\[
\beta_t:=\sum_j(\pi_j)_*h_t,\quad
\beta_t(K)=qa,\quad \beta_t\ll\gamma_t,
\]
where the last two assertions follow from Proposition~\ref{prop:6.3}\textup{(i)}.

\subsection{The form of the terminal arrays}

Consider forests admitted by rule S at rank $r+2$ and arity $2q$. We retain the full interval and use the ordinary arrays. At each nonempty terminal slot, we have two lists
\[
(F_u^+,\tau_u^+)_u,\quad (F_v^-,\tau_v^-)_v,\quad \tau_u^+,\tau_v^-\in A\subset K^q,
\]
where all the functions are rational clopen step functions. In each list, we allow rational coefficients of either sign, subject to
\begin{equation}\label{eq:7.2}
 m^\pm:=\sum_u m_u^\pm\ge m_0,\quad \sum_u |m_u^\pm|\le M_0.
\end{equation}
Here and below, the sums defining $m^\pm$ refer to the respective lists in a single slot. The ordinary array pairs the two lists. Its entries are
\begin{equation}\label{eq:7.3}
 B_{uv}:=c(m_v^- F_u^+-m_u^+ F_v^-),\quad \text{label }(\tau_u^+,\tau_v^-).
\end{equation}
The alternative entries and the common terminal envelope are, respectively,
\[
(cF_u^+,(\tau_u^+,\tau_u^+))_u,\quad
\sum_u|F_u^+|+\sum_v|F_v^-|.
\]
Both lists are empty and the envelope is zero at an empty slot.

Consider a finite list of $n$ such forests. Let $\omega$ denote the weight in~\eqref{eq:2.3} of a terminal slot in its own forest. In $\sum_{\omega,u}$, we sum over every slot in every forest and over both lists in that slot. We denote an entry of either list by $(F_u,\tau_u)$, and we display the weight in the summand. For $z\in K$, $B\in\mathcal P$ and $t\in T$, define
\begin{equation}\label{eq:7.4}
\begin{split}
O_B(z):=&\sum_{\omega,u:\,\tau_u\in B}\omega|F_u(z)|,\quad
O(z):=\sum_{B\in\mathcal P}O_B(z),\\
\mathcal L_t(O):=&\sum_{j,B}L_{jB}\int_{A_j} O_B\,d\gamma_t.
\end{split}
\end{equation}
In the cost $\mathcal L_t(O)$, the argument stands for the family $(O_B)$. The weights average the roots within each forest. We add the contributions of different forests without any further averaging.

\subsection{A finite list of restrictions}

For an integer $N\ge p$, we impose three conditions on the finite list.
\begin{enumerate}
\item[\textup{(i)}] There is an integer $s\ge N$ such that
\[
na_{\mathrm S}\le G(s),\quad u_{r+3}(U)\ge2s\quad\text{for every forest array $U$ in the list}.
\]
\item[\textup{(ii)}] We require $O\le 1+1/N$ on $K$. On $A_j$, for all $j$ and $B$, we require
\begin{equation}\label{eq:7.5}
 O_B\le B_{jB}+\frac{1}{N},\quad \sum_{\omega,u}\omega(|F_u|-\theta_j F_u)\le \frac{1}{N}.
\end{equation}
At every $z\in K$, we also have
\begin{equation}\label{eq:7.6}
 \sum_{\omega,u:\,\tau_u\notin [I_N(z)]_q}\omega|F_u(z)|\le \frac{1}{N}.
\end{equation}
\item[\textup{(iii)}] In each nonempty terminal slot, for each sign, every $U\in\mathcal F_N$ and $1\le l\le N$, we require
\begin{equation}\label{eq:7.7}
 \sum_{\tau_u^\pm\in[U]_q}|m_u^\pm|\le 4\bar\rho_l(U)+a_{\mathrm F}2^{-l}+\frac{3}{N}.
\end{equation}
\end{enumerate}

The next lemma allows us to choose $N$ before specifying how many forests we shall use.

\begin{lemma}\label{lem:7.1}
For the fixed law and data above, there is an integer $N\ge p$ such that for every finite list satisfying \textup{(i)--(iii)} we have
\begin{equation}\label{eq:7.8}
 \int_T\mathcal L_t(O)\,d\mathbb P(t)\le \frac{a}{200}.
\end{equation}
\end{lemma}

\begin{proof}
Suppose that for every integer $N\ge p$ there is a list satisfying \textup{(i)--(iii)} for which
\[
\int_T\mathcal L_t(O)\,d\mathbb P(t)>\frac{a}{200}.
\]
Choose one such list for each $N$. The number $n$ of forests, the start $s$ in \textup{(i)} and the functions $O_B$ may vary with $N$. We first combine the paired entries and then recover the two separate lists on suitable clopen sets. By taking common convex combinations of their moments, we shall obtain a single operator to which~\eqref{eq:6.11} applies.

The order of the choices will be important. The convex combinations will be chosen simultaneously for countably many scalar functions, before fixing $t$. For almost every fixed $t$, we shall then select clopen sets using singularity. This second choice only serves to verify an inequality at $t$.

\headnote{Recovering the separate lists from paired entries.}
We concatenate the ordinary arrays of all the forests, keeping their weights within each forest. We claim that the resulting array $D_N$ satisfies rule G at rank $r+3$, arity $2q$ and start $s$. By \textup{(i)}, the test defined by each mask is a sum of $n$ tests usable at $2s$ with total cost at most $na_{\mathrm S}\le G(s)$. By~\eqref{eq:7.2} and~\eqref{eq:7.3}, in each slot
\[
\sum_{u,v}|B_{uv}|\leq cM_0\left(\sum_u|F_u^+|+\sum_v|F_v^-|\right).
\]
Taking the weighted sum and using~\eqref{eq:6.3}, we obtain an absolute sum at most $cM_0 O\le 1$. Each forest starts at depth at least $2s$, so~\eqref{eq:2.1} and $n\le G(s)\le s^{1/10}$ yield a leakage at depth $s$ of at most $n2^{-2s}\le 2^{-s}$. We take a common end large enough for all the forests.

For the two separate lists, define
\[
W_N^0\nu:=\sum_{\omega,u}\omega\nu(F_u)\delta_{\tau_u}\in M(K^q)
\quad(\nu\in M(K)).
\]
For a clopen $U\subset K$, we define another operator $W_N^U$ from the paired entries. For $g\in C(K^q)$, let
\begin{equation}\label{eq:7.9}
 \begin{split}
 (W_N^U\nu)(g):=&\sum_{\text{nonempty slots}}\frac{\omega}{c}\sum_{u,v}\nu(B_{uv})\\
 &\quad\cdot\left(\frac{\mathbf1_{[U]_q}(\tau_u^+)g(\tau_u^+)}{m^-}
 -\frac{\mathbf1_{[U]_q}(\tau_v^-)g(\tau_v^-)}{m^+}\right).
 \end{split}
\end{equation}
Here the superscript $0$ denotes the operator of the separate lists, and $W_N^\varnothing=0$. Let $\phi_{N,U,g}$ denote the function integrated against $\nu$ in~\eqref{eq:7.9}. If $\|g\|_\infty\le1$, each coefficient on a weighted entry of $D_N$ has modulus at most
\[
\frac{1}{c}\left(\frac{1}{m^-}+\frac{1}{m^+}\right)
\leq\frac{2}{cm_0}=P_0.
\]
If $g$ is a rational clopen step function with $\|g\|_\infty\le1$, then by~\eqref{eq:6.3} and the choice of $m_u^\pm$ the coefficients divided by $P_0$ belong to $\mathbb Q\cap[-1,1]$. Thus $\phi_{N,U,g}/P_0$ is a mask of $D_N$. For real coefficients, we approximate each of the finitely many normalized coefficients in $[-1,1]$ by rational ones. The bounds pass to the limit, also for the supremum below since the decay estimate is uniform over the masks. By~\eqref{eq:2.4} and $s\ge N$,
\[
\|\phi_{N,U,g}\|_{Z^*}\le P_0 a_{\mathrm B},\quad
\sup_{U,\ \|g\|_\infty\le1}|y(\phi_{N,U,g})|\to0\quad(y\in Z).
\]
For $f\in L^1(\mathbb P)$, we have
\[
y_f:=\int_T f(t)e_t\,d\mathbb P(t)\in Z.
\]
Indeed, for each nonzero part $f^\pm$ of $f=f^+-f^-$, the function
\[
 \frac{\mathbf1_T f^\pm}{\chi(T)\|f^\pm\|_{L^1(\mathbb P)}}
\]
is a probability density relative to $\chi$ after extension by zero. By~\eqref{eq:5.1}, $y_f$ is therefore a linear combination of at most two points of $C$. Since $(W_N^U\mu_t)(g)=(b\mu_t)(\phi_{N,U,g})$, the error is the integral of $f(t)(b\mu_t-e_t)(\phi_{N,U,g})$. By~\eqref{eq:5.2},
\[
\left|\int_T f(t)(W_N^U\mu_t)(g)\,d\mathbb P(t)-y_f(\phi_{N,U,g})\right|
\le P_0 a_{\mathrm B}\varepsilon\|f\|_1.
\]
Consequently, for each fixed clopen $U$,
\begin{equation}\label{eq:7.10}
 \limsup_N\left|\int f(t)(W_N^U\mu_t)(g)\,d\mathbb P(t)\right|
 \le P_0 a_{\mathrm B}\varepsilon\|f\|_1\quad(\|g\|_\infty\le 1).
\end{equation}
We now estimate the pointwise error in recovering $W_N^0$. Group the terms in~\eqref{eq:7.9} by summing over $v$ for a fixed $u$ and over $u$ for a fixed $v$. Before multiplication by $\omega$, the two entries are
\begin{equation}\label{eq:7.11}
 F_u^+-\frac{m_u^+}{m^-}\sum_v F_v^-,\quad F_v^--\frac{m_v^-}{m^+}\sum_u F_u^+,
\end{equation}
at the plus and minus labels, respectively, that meet $U$. Thus \eqref{eq:7.9} is $W_N^0$ restricted in its output to $[U]_q$, plus the error terms in \eqref{eq:7.11}. The grouping is important because the $m_u^\pm$ can have either sign. All masks are still allowed on the grouped entries, even at repeated labels.

For a clopen set $U$, let
\[
d_N(U):=\min_{1\leq l\leq N}
\left(4\bar\rho_l(U)+a_{\mathrm F}2^{-l}+\frac{3}{N}\right).
\]
Suppose now that $U\in\mathcal F_N$. By~\eqref{eq:7.2} and~\eqref{eq:7.7}, in each nonempty slot the absolute sum of the errors in the first list of~\eqref{eq:7.11} satisfies
\[
\frac{\sum_{\tau_u^+\in[U]_q}|m_u^+|}{m^-}
\left|\sum_v F_v^-\right|
\leq \frac{d_N(U)}{m_0}\sum_v|F_v^-|.
\]
Interchanging the signs, we obtain the corresponding estimate for the second list. After multiplication by the weights and summation over the slots, the total error is at most $d_N(U)O/m_0$. Hence the absolute sum and the leakage at depth $N$ of the list for $W_N^U$ are at most
\[
\left(1+\frac{d_N(U)}{m_0}\right)O
\quad\text{and}\quad
\frac{1}{N}+\frac{d_N(U)}{m_0}O,
\]
respectively, by~\eqref{eq:7.6}.

We also need to estimate the contribution of the omitted labels. For $z\in U$, the assumption $U\in\mathcal F_N$ implies $I_N(z)\subset U$. By~\eqref{eq:7.6} on $U$ and $O\leq 2$ on its complement,
\[
\sum_{\omega,u:\ \tau_u\notin[U]_q}\omega|F_u(z)|
\leq \frac{1}{N}\mathbf 1_U(z)+2\mathbf 1_{K\setminus U}(z).
\]
For a positive input $\nu$, the variation of the error is bounded by the sum of the integrals of the absolute values of all the error terms. This estimate is valid even if several entries have the same label. The omitted terms thus cost at most $2\nu(K\setminus U)+\nu(U)/N$, while the corrections in~\eqref{eq:7.11} cost at most
\[
 \frac{d_N(U)}{m_0}\int_K O\,d\nu\le\frac{2d_N(U)}{m_0}\|\nu\|_{\TV}.
\]
It follows that for every $U\in\mathcal F_N$,
\begin{equation}\label{eq:7.12}
\|W_N^U\nu-W_N^0\nu\|_{\TV}
\leq 2\nu(K\setminus U)+
\left(\frac{1}{N}+\frac{2d_N(U)}{m_0}\right)\|\nu\|_{\TV}.
\end{equation}

\headnote{Simultaneous convergence of the moments.}
For every clopen $U$, even when $U\notin\mathcal F_N$, and every $\nu\in M(K)$, we have
\[
\|W_N^U\nu\|_{\TV}\leq P_0\|\nu\|_{\TV},
\quad \|W_N^0\nu\|_{\TV}\leq 2\|\nu\|_{\TV}.
\]
The first estimate follows from the mask calculation after~\eqref{eq:7.9} and the absolute sum estimate for $D_N$. The second follows from $O\leq 2$.

Consider the scalar moments on clopen subsets of $K^q$ of
\[
W_N^0(\gamma_t\restriction A_j),\quad
W_N^U(\gamma_t\restriction A_j),\quad W_N^U\mu_t
\quad (1\leq j\leq q,\ U\ \mathrm{clopen}).
\]
Enumerate these moments as $f_{N,h}(t)$, $h\geq 1$. They are uniformly bounded in $L^\infty(\mathbb P)$, since both input kernels have uniformly bounded variation. Weak sequential compactness of closed balls in the Hilbert space $L^2(\mathbb P)$ and a diagonal argument yield a common subsequence along which
\[
f_{N,h}\to f_h\quad\text{weakly in $L^2(\mathbb P)$ for every $h$.}
\]
For each $m$, the vector of the first $m$ limits belongs to the norm-closed convex hull of every tail of the corresponding vectors in $L^2(\mathbb P)^m$. Otherwise, Hahn--Banach separation would contradict weak convergence. This is the assertion of Mazur's lemma in this case. We can choose successive finite blocks $J_m$ of original indices and rational convex weights $\lambda_{mN}$ with
\[
\max J_m<\min J_{m+1},\quad
\lambda_{mN}\geq 0,\quad \sum_{N\in J_m}\lambda_{mN}=1,
\]
such that
\[
\max_{1\leq h\leq m}\left\|\sum_{N\in J_m}\lambda_{mN}f_{N,h}-f_h\right\|_2<2^{-m}.
\]
Indeed, we first require an error less than $2^{-m-1}$ and then approximate the finite vector of coefficients by rational convex weights. In particular, the same weights work for all the first $m$ coordinates. For fixed $h$, Tonelli's theorem gives
\[
 \int_T\sum_{m\ge h}\left|\sum_{N\in J_m}\lambda_{mN}f_{N,h}(t)-f_h(t)\right|^2\,d\mathbb P(t)
 \le\sum_{m\ge h}4^{-m}<\infty.
\]
The summands tend to zero for almost all $t$. Taking the intersection over $h$ gives simultaneous convergence on a single conull set.

For any sequence $(T_N)$ of operators, let
\[
\overline T_m:=\sum_{N\in J_m}\lambda_{mN}T_N.
\]
By uniform approximation with clopen step functions and the variation estimates above, on this conull set we have the weak-star limits
\[
\overline W_m^0(\gamma_t\restriction A_j)\to w_{t,j},\quad
\overline W_m^U(\gamma_t\restriction A_j)\to w^U_{t,j},\quad
\overline W_m^U\mu_t\to v_t^U.
\]
We explain why the third limit satisfies a uniform variation bound. If $g$ is a rational clopen step function with $\|g\|_\infty\le1$, evaluation at $g$ is a finite linear combination of the moments just considered. Hence, for a measurable $D\subset T$, the integral over $D$ of the block average converges to $\int_D v_t^U(g)\,d\mathbb P(t)$. This follows also by bounded convergence. Each block integral is a convex combination of the original integrals with $N\ge\min J_m$. Applying~\eqref{eq:7.10} with $f=\mathbf1_D$ yields
\[
\left|\int_D v_t^U(g)\,d\mathbb P(t)\right|
\leq P_0a_{\mathrm B}\varepsilon\,\mathbb P(D).
\]
Taking for $D$ the sets where $v_t^U(g)$ exceeds $P_0a_{\mathrm B}\varepsilon$ or is less than $-P_0a_{\mathrm B}\varepsilon$, we obtain $|v_t^U(g)|\leq P_0a_{\mathrm B}\varepsilon$ almost surely. We intersect the conull sets over the countably many pairs $(U,g)$ and use norm density in $B_{C(K^q)}$. Then almost surely
\begin{equation}\label{eq:7.13}
\|v_t^U\|_{\TV}\leq P_0a_{\mathrm B}\varepsilon
\quad\text{for every clopen $U$.}
\end{equation}

\headnote{One operator at a fixed parameter.}
Fix $t$ in this conull set such that $\gamma_t\perp\bar\rho_l$ for all $l$. This is possible by Lemma~\ref{lem:5.2}\textup{(i)}, since the family in~\eqref{eq:7.1} is countable. For each $b\geq 1$, regularity and the singularity of $\gamma_t$ to $\sum_{l=1}^b\bar\rho_l$ allow us to choose a clopen set $U_b$ with
\[
\gamma_t(K\setminus U_b)<\frac{1}{b},
\quad \sum_{l=1}^b\bar\rho_l(U_b)<\frac{1}{b}.
\]
Indeed, choose a compact subset of a carrier of $\gamma_t$ that is null for $\sum_{l=1}^b\bar\rho_l$, leaving out less than $1/b$ of the $\gamma_t$-mass. Then choose a clopen neighborhood of this compact set on which the sum has mass less than $1/b$. The sets $U_b$ may depend on $t$, since the convergence just proved holds simultaneously for all clopen sets.

For each fixed $b$, choose $s_b$ with $U_b\in\mathcal F_{s_b}$. If $N\geq\max\{s_b,b\}$, then $U_b\in\mathcal F_N$ and the term $l=b$ in the minimum yields
\[
0\leq d_N(U_b)
\leq 4\bar\rho_b(U_b)+a_{\mathrm F}2^{-b}+\frac{3}{N}
\leq \frac{4}{b}+a_{\mathrm F}2^{-b}+\frac{3}{N}.
\]
Thus
\[
\limsup_{N\to\infty}d_N(U_b)\leq\frac{4}{b}+a_{\mathrm F}2^{-b},\quad
\lim_{b\to\infty}\limsup_{N\to\infty}d_N(U_b)=0.
\]
Still keeping $b$ fixed, we apply~\eqref{eq:7.12} with $\nu=\gamma_t\restriction A_j$ to each index of a sufficiently late block $J_m$. By convexity of the norm and weak-star lower semicontinuity,
\begin{align*}
\|w^{U_b}_{t,j}-w_{t,j}\|_{\TV}
\leq& \liminf_{m\to\infty}
\bigl\|(\overline W_m^{U_b}-\overline W_m^0)(\gamma_t\restriction A_j)\bigr\|_{\TV}\\
\leq& 2\gamma_t(K\setminus U_b)
+\frac{2\|\gamma_t\|_{\TV}}{m_0}\limsup_{N\to\infty}d_N(U_b).
\end{align*}
Here $\min J_m\to\infty$, so the average of $1/N$ tends to zero and the upper limit of the block averages of $d_N(U_b)$ is at most $\limsup_N d_N(U_b)$. We now let $b\to\infty$. Since $q$ is finite,
\[
\max_{1\leq j\leq q}\|w^{U_b}_{t,j}-w_{t,j}\|_{\TV}\to 0.
\]
For this fixed $t$, we claim that a single operator $W\in\mathcal H_{r+4,q}$, allowed to depend on $t$, satisfies
\begin{equation}\label{eq:7.14}
W(\gamma_t\restriction A_j)=w_{t,j}\quad(1\leq j\leq q),
\quad \|W\mu_t\|_{\TV}\leq P_0a_{\mathrm B}\varepsilon.
\end{equation}

Choose a sequence $(g_h)_{h\geq 1}$ that is norm dense in $B_{C(K^q)}$. Let $d$ tend to infinity through integers with $G(d)>P_0a_{\mathrm B}$. For each such $d$, choose $b=b(d)$ so large that
\[
\limsup_{N\to\infty}d_N(U_b)<m_0 2^{-d-5},
\quad \max_j\|w_{t,j}^{U_b}-w_{t,j}\|_{\TV}<\frac{1}{d}.
\]
For this fixed $U_b$, choose one block $J_m$, with $m=m(d)$ so large that every $N\in J_m$ satisfies
\[
N\geq\max\{2d,s_b,b\},\quad U_b\in\mathcal F_N,\quad
\frac{1}{N}<2^{-d-3},\quad \frac{d_N(U_b)}{m_0}<2^{-d-3}.
\]
By the simultaneous convergence, we may also require, for $1\leq h\leq d$ and all $j$,
\[
\left|(\overline W_m^{U_b}\mu_t-v_t^{U_b})(g_h)\right|<\frac{1}{d},
\quad \left|\bigl(\overline W_m^{U_b}(\gamma_t\restriction A_j)-w_{t,j}^{U_b}\bigr)(g_h)\right|<\frac{1}{d}.
\]

We now verify the rank of the operator obtained from this block. Concatenate the lists in~\eqref{eq:7.11} with weights $\lambda_{mN}$, retaining labels in $[U_b]_q$. Let $\Phi$ be the function given by an arbitrary rational mask of the resulting array. In one slot, let $\alpha_u,\beta_v$ denote its coefficients on the two recovered lists, extended by zero at omitted labels. With the block weight factored out, the coefficient on $\omega B_{uv}$ after division by $P_0$ is
\[
 \xi_{uv}=\frac{1}{cP_0}\left(\frac{\alpha_u}{m^-}-\frac{\beta_v}{m^+}\right)
 \in[-1,1]\cap\mathbb Q,
 \qquad |\xi_{uv}|\le\frac{2}{cm_0P_0}=1.
\]
Let $\Phi_N$ be the test on $D_N$ obtained by making these choices in all its slots. The array $D_N$ has rank $r+3$ and usable start at least $N\ge2d$ for rank $r+4$. By the normalization in Section~\ref{sec:2},
\[
 \Phi=\sum_{N\in J_m}\lambda_{mN}P_0a_{\mathrm B}\widehat\Phi_N,\qquad
 \sum_{N\in J_m}\lambda_{mN}P_0a_{\mathrm B}=P_0a_{\mathrm B}<G(d).
\]
Thus $\Phi/G(d)\in\mathcal A_{r+4}(d,D)$ for a sufficiently large common end $D$. The number of forests does not occur in this bound, since we formed $D_N$ before recovering the lists. Put $\eta_d=2^{-d-3}$. As $I_N(z)\subset I_d(z)$, the leakage at depth $d$ is at most that at depth $N$ in each summand. The estimates preceding~\eqref{eq:7.12} and the choice of $J_m$ give
\[
 \text{leakage at depth }d\le\eta_d+2\eta_d<2^{-d},\qquad
 \text{absolute sum}\le(1+\eta_d)^2.
\]
These bounds pass to the convex combination. Scaling by the rational factor $(1+\eta_d)^{-2}$ preserves the representation bound and makes the absolute sum at most one. Consequently,
\[
Q_d:=(1+2^{-d-3})^{-2}\overline W_{m(d)}^{U_{b(d)}}
\]
is represented by a rule G array of rank $r+4$ and usable start $d$, with a common end chosen sufficiently large.

Consider the product of weak-star compact balls used in Section~\ref{sec:4}. The closures of the tails of $(Q_d)$ form a decreasing family of nonempty compact sets. We can therefore choose
\[
 W\in\bigcap_{s\ge1}\overline{\{Q_d:d\ge s\}}^{\,\mathrm{prod}}
 \subset\mathcal H_{r+4,q}.
\]
The inclusion follows from the usable starts just verified. We check the values of this one operator on all $q+1$ inputs in~\eqref{eq:7.14}. For each fixed $h$, the triangle inequality gives, for $d\ge h$,
\[
\left|\bigl(\overline W_{m(d)}^{U_{b(d)}}(\gamma_t\restriction A_j)-w_{t,j}\bigr)(g_h)\right|
\leq \frac{1}{d}+\|w_{t,j}^{U_{b(d)}}-w_{t,j}\|_{\TV}<\frac{2}{d}.
\]
On $\mu_t$, by~\eqref{eq:7.13},
\[
|(Q_d\mu_t)(g_h)|\leq P_0a_{\mathrm B}\varepsilon+\frac{1}{d}.
\]
The factor $(1+\eta_d)^{-2}$ tends to one and the measures in the first estimate are uniformly bounded. Since evaluation on a fixed input and a fixed $g_h$ is continuous in the product topology, the two estimates imply
\[
 (W(\gamma_t\restriction A_j))(g_h)=w_{t,j}(g_h),\qquad
 |(W\mu_t)(g_h)|\le P_0a_{\mathrm B}\varepsilon .
\]
Density of $(g_h)$ proves~\eqref{eq:7.14}. We have made no sequential compactness assumption on the full product.

\headnote{Checking the hypotheses of~\eqref{eq:6.11}.}
All the $w_{t,j}$ are carried by $A$ since the labels lie in $A$. To check the sign and cell inequalities, let $\nu_j:=\gamma_t\restriction A_j$. For each clopen set $D\subset A$, the sign error in~\eqref{eq:7.5} implies
\[
0\leq\sum_{\omega,u:\,\tau_u\in D}\omega\nu_j(|F_u|)
-\theta_j(W_N^0\nu_j)(D)\leq\frac{\|\nu_j\|_{\TV}}{N}.
\]
For $D=B\in\mathcal P$, the first sum is $\nu_j(O_B)$, and by~\eqref{eq:7.5},
\[
\nu_j(O_B)\leq\int B_{jB}\,d\gamma_t+\frac{\|\nu_j\|_{\TV}}{N}.
\]
Passing to the common convex combinations and their limits gives the sign inequality on every clopen $D\subset A$. Since the measures are carried by $A$, regularity extends positivity to all Borel sets. The upper bounds are needed only on $\mathcal P$. We have
\[
\theta_j w_{t,j}\ge 0,\qquad\theta_j w_{t,j}(B)\le\int B_{jB}\,d\gamma_t\quad(B\in\mathcal P).
\]
Moreover, summing the sign error over the partition with weights $L_{jB}\le L_*$ and using~\eqref{eq:7.5} on all of $A_j$, we get
\[
\left|\mathcal L_t(O)-\sum_{j,B}L_{jB}\theta_j(W_N^0\nu_j)(B)\right|
\le \frac{qL_*\|\gamma_t\|_{\TV}}{N}.
\]

Let $C_N(t)$ denote the cost $\mathcal L_t(O)$ for the $N$th list. By~\eqref{eq:7.14} and~\eqref{eq:6.4}, one operator $W$ for this $t$ satisfies
\[
 W(\gamma_t\restriction A_j)=w_{t,j}\quad(1\le j\le q),\qquad
 \|(W\mu_t)\restriction A\|_{\TV}\le\|W\mu_t\|_{\TV}
 \le P_0a_{\mathrm B}\varepsilon<\varepsilon'_q.
\]
Applying~\eqref{eq:6.11} to this $W$ now yields
\[
\lim_{m\to\infty}\sum_{N\in J_m}\lambda_{mN} C_N(t)
=\sum_{j,B}L_{jB}\theta_jw_{t,j}(B)\leq\frac{a}{1000}
\]
for almost every $t$. The functions we integrate are the measurable costs $C_N$, so no measurable choice of $W$ as a function of $t$ is needed. Since $0\le C_N(t)\le 2qL_*\|\gamma_t\|_{\TV}$ and the right side is uniformly bounded, bounded convergence gives
\[
 \frac a{200}\le
 \lim_{m\to\infty}\sum_{N\in J_m}\lambda_{mN}\int_T C_N\,d\mathbb P
 \le\frac a{1000}.
\]
The first inequality follows from our choice of the lists. This is impossible since $a>0$.
\end{proof}

\subsection{Making the restrictions common to different points}

For each $x\in C$, we have obtained the law, a set $T$ of positive measure, the list \eqref{eq:6.12}, and an integer $N$ in Lemma~\ref{lem:7.1}. Choose a rational lower bound $p_0>0$ for $\chi(T)$ and rational numbers $b_l(U)$ with
\begin{equation}\label{eq:7.15}
 4\bar\rho_l(U)\le b_l(U)\le 4\bar\rho_l(U)+\frac{1}{N}\quad(l\le N,\ U\in\mathcal F_N).
\end{equation}
Replace \eqref{eq:7.7} by the common bound
\begin{equation}\label{eq:7.16}
 \sum_{\tau_u^\pm\in[U]_q}|m_u^\pm|\le b_l(U)+a_{\mathrm F}2^{-l}+\frac{1}{N}.
\end{equation}
By~\eqref{eq:7.15}, the right side is at most $4\bar\rho_l(U)+a_{\mathrm F}2^{-l}+2/N$, so~\eqref{eq:7.7} follows. The advantage of~\eqref{eq:7.16} is that we can keep its rational constants fixed as the law changes.

\begin{proposition}\label{prop:7.2}
There are a nonempty relatively open set $\mathcal V\subset C$ and a dense subset $\mathcal G\subset\mathcal V$ for which the same data
\[
 \eqref{eq:6.12},\quad N,\quad p_0,\quad (b_l(U))_{l\le N,\ U\in\mathcal F_N}
\]
can be used. Every finite list of forests satisfying \textup{(i)}, \textup{(ii)} and \eqref{eq:7.16} has \eqref{eq:7.8} for the chosen law at every $x\in\mathcal G$.
\end{proposition}

\begin{proof}
The data in~\eqref{eq:6.12} range over a countable set. Once $N$ is fixed, $\mathcal F_N$ is finite and only finitely many rational numbers have been added. Thus the enlarged list also ranges over a countable set. For each choice $\xi$, let $C_\xi$ be the set of points in $C$ admitting a law and the preceding construction with these data, including~\eqref{eq:7.15} and $\chi(T)\ge p_0$. Since
\[
C=\bigcup_\xi C_\xi=\bigcup_\xi\overline{C_\xi}^{\,C}
\]
and $C$ is complete in the norm of $Z$, the Baire category theorem yields a choice $\xi$ for which
\[
\mathcal V:=\operatorname{int}_C\overline{C_\xi}^{\,C}\ne\varnothing,\quad
\mathcal G:=C_\xi\cap\mathcal V
\]
satisfy the required density condition. Choose a witnessing law separately for each $x\in\mathcal G$. No measurable dependence on $x$ is required. For each such law,~\eqref{eq:7.15} ensures that~\eqref{eq:7.16} implies~\eqref{eq:7.7}. Lemma~\ref{lem:7.1} therefore applies regardless of the laws used to construct the forests.
\end{proof}

\section{Constructing a change of barycenter}\label{sec:8}

Fix $x\in\mathcal G$ and its law as in Proposition~\ref{prop:7.2}. We shall add a forest to a finite list satisfying \textup{(i)}, \textup{(ii)} of Section~\ref{sec:7} and~\eqref{eq:7.16}. The list may be empty, and the earlier forests may have been constructed with different laws. Let $O_B$ be the sum in~\eqref{eq:7.4} for this list. The new forest must satisfy the hypotheses of Lemma~\ref{lem:3.1}. We also require its contribution in each cell to be at most $D_{jB}$ up to an arbitrarily small additive error, where
\begin{equation}\label{eq:8.1}
 D_{jB}:=(B_{jB}-O_B)_+ \quad\text{on } A_j.
\end{equation}
Here $u_+:=\max(u,0)$, so the $D_{jB}$ are clopen step functions. The reason for this choice is the identity
\[
 O_B+D_{jB}=\max\{O_B,B_{jB}\}\quad\text{on }A_j.
\]
An estimate for the new contribution by $D_{jB}$ thus prevents a fresh contribution on the part where the old sum has already reached $B_{jB}$. We first derive such an estimate for measures on $K^q$, then transfer it to the functions at each terminal slot.

\subsection{Discarding a small part of each output measure}

We first restrict the parameters to
\[
 T_0:=\{t\in T:\mathcal L_t(O)\le \frac{a}{32}\}.
\]
By Proposition~\ref{prop:7.2} and~\eqref{eq:7.8},
\[
 \mathbb P(T\setminus T_0)\le\frac{32}{a}\int_T\mathcal L_t(O)\,d\mathbb P(t)
 \le\frac{32}{200}<\frac{1}{2}.
\]
For $t\in T_0$, let $E_t$ consist of the tuples $z\in A$ left after the following exclusions. In each $B\in\mathcal P$, we discard $z\in B$ if some $j$ satisfies at least one of
\begin{equation}\label{eq:8.2}
 b_{jB}(z_j)>2B_{jB}(z_j),\quad O_B(z_j)> \frac{B_{jB}(z_j)}{2},
\end{equation}
where $b_{jB}$ is the density from Section~\ref{sec:6.3} for $h_{t,j},\gamma_t$. We estimate the loss of $h_t$-mass in two steps. On the set where the first inequality holds,
\[
 b_{jB}\le 2|b_{jB}-B_{jB}|.
\]
To pass from this inequality to an estimate for $h_t$, put
\[
 H_{jB}=\{u\in A_j:b_{jB}(u)>2B_{jB}(u)\},\qquad
 H_j=\bigcup_{B\in\mathcal P}\bigl(B\cap\pi_j^{-1}(H_{jB})\bigr).
\]
By the definition of the marginal density and the fact that $L_j$ equals $L_{jB}$ on $B$,
\[
 (L_j|h_{t,j}|)(H_j)
 =\sum_B L_{jB}\int_{H_{jB}} b_{jB}\,d\gamma_t
 \le 2L_*\sum_B\int|b_{jB}-B_{jB}|\,d\gamma_t .
\]
By~\eqref{eq:6.8}, the error in replacing $h_t$ by $L_j|h_{t,j}|$ is at most $a/(10^6q)$ on the entire set $H_j$. Thus the error occurs just once for each $j$. Summing over $j$ and using~\eqref{eq:6.10}, we see that $h_t(\bigcup_j H_j)$ is at most
\[
 2L_*\sum_{j,B}\int|b_{jB}-B_{jB}|\,d\gamma_t+\frac{a}{10^6}
 \le\frac{3a}{10^6}.
\]
On the remaining tuples, the second inequality in~\eqref{eq:8.2} implies $b_{jB}\le 2B_{jB}<4O_B$ at $z_j$. The same approximation now yields a loss of at most
\[
 4\sum_{j,B}L_{jB}\int_{A_j}O_B\,d\gamma_t+\frac{a}{10^6}
 =4\mathcal L_t(O)+\frac{a}{10^6}.
\]
Combining these estimates, we obtain
\[
 h_t(A\setminus E_t)\le\frac{4a}{10^6}+\frac{a}{8}<\frac{a}{4}.
\]

On $B\cap E_t$, neither exclusion applies. At the point $z_j$, we therefore have
\[
 D_{jB}\ge B_{jB}/2,\qquad b_{jB}\le2B_{jB}\le4D_{jB}.
\]
The restricted marginal is dominated by $b_{jB}\gamma_t$ and is carried by the set where $b_{jB}\le4D_{jB}$. Hence
\begin{equation}\label{eq:8.3}
 (\pi_j)_*(|h_{t,j}|\restriction(B\cap E_t))\le4D_{jB}\gamma_t.
\end{equation}
This estimate holds even on cells where $B_{jB}$ is arbitrarily small.

\subsection{One terminal slot}

For a probability density $f$ with respect to $\mathbb P$ supported on $T_0$, let
\[
 y(f):=\int_T f(t)e_t\,d\mathbb P(t)\in C.
\]
Indeed, $f\mathbf1_T/\chi(T)$ is a probability density with respect to $\chi$, so~\eqref{eq:5.1} applies. To keep track of~\eqref{eq:7.16}, we use the finite vector of moments
\begin{equation}\label{eq:8.4}
 Q(f)_{l,U}:=\int_T f(t)\rho_{t,l}(U)\,d\mathbb P(t),\quad 1\le l\le N,\quad U\in\mathcal F_N.
\end{equation}
For an empirical probability, we replace the integrals in~\eqref{eq:8.4} by the corresponding sample means, retaining the notation $Q$. Let
\[
 f_0:=\frac{\mathbf1_{T_0}}{\mathbb P(T_0)},\quad
 M_{\mathrm{tr}}:=\max_{1\le l\le N}qM_l,\quad
 \Delta(f):=\frac{1}{8N}-\|Q(f)-Q(f_0)\|_\infty.
\]
Since $\mathbb P(T_0)\ge1/2$ and $\rho_{t,l}(K)\le qM_l$,
\[
 Q(f_0)_{l,U}\le2\bar\rho_l(U),\quad
 \|Q(f)-Q(g)\|_\infty\le M_{\mathrm{tr}}\|f-g\|_1.
\]
We require $\Delta(f)>0$ whenever we sample from $f\,d\mathbb P$. The next lemma constructs one slot in which the ordinary entries have small evaluations at both endpoints, while the plus entries have a large sum at the output.

\begin{lemma}\label{lem:8.1}
Let $f$ be as above with $\Delta(f)>0$. Suppose $F\subset K$ is clopen and $\beta_t(F)\le a/32$ for $f\,d\mathbb P$-almost every $t$. Fix finite lists of positive finite measures on $K$, points of $Z$ and clopen step functions on $K$. For any $0<\alpha<\Delta(f)$, we can choose a terminal slot of the form~\eqref{eq:7.3}, with arbitrarily late start $d_v$, and an output probability density $f'$ such that $f'\,d\mathbb P\ll f\,d\mathbb P$. The slot and the density have the following properties.
\begin{enumerate}
\item[\textup{(a)}] For every $u$ that is a prescribed function or a normalized test ending before $d_v$,
\[
 |(y(f')-y(f))(u)|<\alpha,\quad \|Q(f')-Q(f)\|_\infty<\alpha.
\]
Both empirical vectors in the construction are also within $\alpha$ of $Q(f)$. The slot satisfies~\eqref{eq:7.16}.
\item[\textup{(b)}] At the output, we have
\[
 \sum_{u,v}|y(f')(B_{uv})|<\alpha,\quad y(f')\left(\sum_u F_u^+\right)\ge m_0.
\]
For $z=y(f)$ and every prescribed point $z\in Z$,
\[
 \sum_{u,v}|z(B_{uv})|+\sum_u|z(F_u^+)|<\alpha.
\]
\item[\textup{(c)}] Let
\[
 O_B^v:=\sum_{\pm,u:\,\tau_u^\pm\in B}|F_u^\pm|,\quad O^v:=\sum_B O_B^v.
\]
There is a clopen $V_v\subset K\setminus F$ of arbitrarily small mass for each prescribed measure, with the mass tolerances fixed in advance, such that
\[
 O^v\le\frac{1}{2}\ \text{on }K,\quad O^v\le\alpha\ \text{on }K\setminus V_v.
\]
On each $A_j$, we have
\[
 O_B^v\le D_{jB}+\alpha,\quad
 \sum_{\pm,u}(|F_u^\pm|-\theta_j F_u^\pm)\le\alpha.
\]
The raw entries satisfy
\[
 \sum_{\pm,u:\,\tau_u^\pm\notin[I_{d_v}(z)]_q}|F_u^\pm(z)|\le 2^{-d_v}
 \quad(z\in K).
\]
\end{enumerate}
\end{lemma}

\begin{proof}
We first approximate the input by two samples. We shall realize an array for each sample, choose the coefficients in~\eqref{eq:7.3} to make the ordinary evaluations small, and finally replace the samples by a density.

\headnote{Choice of the samples.}
Fix $d_v$ as large as desired. Let $J_+$ and $J_-$ denote two independent samples of $J$ parameters each from $f\,d\mathbb P$. For either sign, let $Q^\pm$ be the empirical vector and let
\[
 w^\pm:=\frac{1}{J}\sum_{t\in J_\pm}e_t,\quad w:=\frac{w^++w^-}{2}.
\]
For each prescribed function $u$, we require
\[
 \|Q^\pm-Q(f)\|_\infty<\frac{\alpha}{4},\quad
 |(w^\pm-y(f))(u)|<\frac{\alpha}{4}.
\]
For the atoms $I$ of $\mathcal F_{d_v}$, we require
\[
 \sum_I|(w^\pm-y(f))(\mathbf1_I)|<\frac{\alpha}{4}.
\]
Indeed, if $u=\sum_I u_I\mathbf1_I$ with $|u_I|\le1$, then
\[
 |(w^\pm-y(f))(u)|\le
 \sum_I |u_I|\,|(w^\pm-y(f))(\mathbf1_I)|<\frac{\alpha}{4}.
\]
This covers all normalized tests ending before $d_v$. There are only finitely many atoms, prescribed functions and coordinates of $Q$. By the law of large numbers applied to these bounded variables, all requirements hold simultaneously with positive probability for sufficiently large $J$.

We also impose two conditions of probability one. First, each sampled $\gamma_t$ is singular to every prescribed measure and, for each other observation $t'$,
\[
 \gamma_t\perp\gamma_{t'},\quad
 \gamma_t\perp|\mu_{t'}|,\quad
 \gamma_t\perp|\mu_{t',l}|\quad(1\le l\le N).
\]
This follows from Lemma~\ref{lem:5.2}\textup{(i)}, independence and Fubini's theorem. Singularity of positive measures is Borel, since $\rho\perp\nu$ is equivalent to $\|\rho-\nu\|_{\TV}=\rho(K)+\nu(K)$. Second, each observed tuple
\[
 \left((e_t(\mathbf1_U))_{U\ \mathrm{clopen}},\,
       (\rho_{t,l}(U))_{l\le N,\,U\in\mathcal F_N}\right)
\]
lies in the support of its distribution under $f\,d\mathbb P$. Indeed, the product space has a countable base, so the union of all open sets of measure zero has measure zero. We can therefore prescribe finitely many further clopen moments after the samples have been chosen.

We may assume $\beta_t(F)\le a/32$ at each observation. Since $\beta_t\ll\gamma_t$ and $\beta_t(K)=qa>0$, the measures $\gamma_t$ are nonzero and their mutual singularity implies that all observations are distinct. Choose pairwise disjoint clopen sets $V_t$ with
\[
 V_t\subset K\setminus F,\quad
 \beta_t(K\setminus V_t)<\frac{a}{8},\quad
 V_v:=\bigcup_{t\in J_+\cup J_-}V_t
\]
so that $V_v$ meets all the prescribed mass tolerances. Indeed, the $\gamma_t$ have disjoint Borel carriers null for all the prescribed measures. Outside $F$, choose compact subsets of these carriers missing less than $a/8$ of the respective $\beta_t$-masses in $K$. By regularity, we may surround them by disjoint clopen neighborhoods of sufficiently small prescribed masses. Let $E'_t:=E_t\cap V_t^q$. By the definition of $\beta_t$,
\[
 h_t(E'_t)\ge a-h_t(A\setminus E_t)-\beta_t(K\setminus V_t)
 \ge a-\frac{a}{4}-\frac{a}{8}>\frac{a}{2}.
\]

\headnote{Realization of the two arrays.}
For each sign, define
\begin{equation}\label{eq:8.5}
S^\pm\nu:=\frac{1}{8}\sum_{t\in J_\pm}\mathbf1_{E'_t}T_t\nu.
\end{equation}
By~\eqref{eq:6.13}, $T_t\nu=T_tP_{\gamma_t}\nu$. Since the input bands are mutually singular and $T_t$ is contractive,
\[
 \|S^\pm\nu\|_{\TV}\le\frac{1}{8}\sum_{t\in J_\pm}\|P_{\gamma_t}\nu\|_{\TV}
 \le\frac{1}{8}\|\nu\|_{\TV}.
\]
The support condition passes to the restricted sum. In particular, $S^\pm$ vanishes on inputs carried by $K\setminus V_v$, since every retained tuple belongs to $V_v^q$. For $\nu\ge0$, let $\nu_j:=\nu\restriction A_j$. By~\eqref{eq:6.6} and~\eqref{eq:6.13}, $\theta_j S^\pm\nu_j\ge0$. To see the quantitative estimate, let $g_{t,j}=d(P_{\gamma_t}\nu_j)/d\gamma_t$. Only the $j$th coordinate contributes for this input, since the $A_j$ are disjoint. Consequently,
\[
 |T_t\nu_j|(B\cap E'_t)
 =\int_{B\cap E'_t} g_{t,j}(z_j)\,d|h_{t,j}|(z)
 \le4\int_{A_j} D_{jB}\,dP_{\gamma_t}\nu_j
\]
by~\eqref{eq:8.3} and $E'_t\subset E_t$. The positive measures $P_{\gamma_t}\nu_j$ are mutually singular and each is dominated by $\nu_j$, so their sum is also dominated by $\nu_j$. We obtain
\[
 |S^\pm\nu_j|(B)\le\frac{1}{8}\sum_{t\in J_\pm}4\int_{A_j}D_{jB}\,dP_{\gamma_t}\nu_j
 \le\frac{1}{2}\int_{A_j}D_{jB}\,d\nu.
\]

Let $\mu_w,\mu_{w,l}$ denote the averages of the $2J$ measures $\mu_t,\mu_{t,l}$, respectively. The singularity conditions imply $T_t\mu_{t'}=T_t\mu_{t',l}=0$ for $t'\ne t$ and $l\le N$. As $T_t\mu_t=h_t$, we have
\[
 S^\pm\mu_w=\frac{1}{16J}\sum_{t\in J_\pm}\mathbf1_{E'_t}h_t\ge0.
\]
Using $h_t(E'_t)\ge a/2$ and~\eqref{eq:7.1} for the two averages, respectively, we obtain
\begin{equation}\label{eq:8.6}
\begin{split}
 (S^\pm\mu_w)(A)\ge&\,\frac{a}{32}=4m_0,\\
 |S^\pm\mu_{w,l}|([U]_q)\le&\,\frac{1}{16J}\sum_{t\in J_\pm}\rho_{t,l}(U)
 \quad(l\le N,\ U\in\mathcal F_N).
\end{split}
\end{equation}
Indeed, upon expanding both averages, the terms with unequal sample indices vanish. The coefficient of each remaining term is $(1/8)(1/(2J))$. For the second line, use
\[
 \mathbf1_{[U]_q}(z)\le\sum_{j=1}^q\mathbf1_U(z_j)
\]
and observe that restricting to $E'_t$ can only decrease the variation.

By Proposition~\ref{prop:6.3}\textup{(iii)}, each sum in~\eqref{eq:8.5} has the form~\eqref{eq:4.1} at input rank $r$. Before applying Lemma~\ref{lem:4.1}, choose a common start $d'$ for the two arrays so that
\[
 d'\ge\max(2d_v,N,p),\quad G(d')>\frac{Ja(r,q)}{8}.
\]
By the decay following~\eqref{eq:2.4}, we can at the same time require
\[
 \sup_{d(\phi)\ge d'}|z(\widehat\phi)|<
 \frac{\alpha}{2(1+cM_0)a_{\mathrm F}}
\]
for $z=y(f)$ and for every prescribed point $z\in Z$. There are only finitely many such points. Put
\[
 \tau_*:=\min\left\{m_0,\frac{a_{\mathrm F}}{2},\frac{1}{2N},\frac{\alpha}{8ca_{\mathrm F}}\right\}.
\]
For each sign, apply Lemma~\ref{lem:4.1} to $S^\pm$ at this $d'$ with tolerance $\tau_*/2$, reserving the other half for rounding. We obtain a rule G array $(F_u^\pm,\tau_u^\pm)$ of rank $r+1$, with one entry for each retained atom $B_u^\pm$ of $\mathcal F_{d'}^q$. We omit the zero targets outside $A$. Thus
\[
 \sum_u\bigl|\nu(F_u^\pm)-(S^\pm\nu)(B_u^\pm)\bigr|<\frac{\tau_*}{2}
 \quad\bigl(\nu\in\{\mu_w,\mu_{w,1},\ldots,\mu_{w,N}\}\bigr).
\]

Let $0<\lambda'<\min(1/8,\alpha/2)$. By the last part of Lemma~\ref{lem:4.1}, we may require each array to satisfy
\[
 \sum_u|F_u^\pm|\le\frac{1}{8}+\lambda'\ \text{on }K,\quad
 \sum_u|F_u^\pm|\le\lambda'\ \text{off }V_v,
\]
and on $A_j$,
\[
 \sum_{\tau_u^\pm\in B}|F_u^\pm|\le\frac{1}{2} D_{jB}+\lambda',\quad
 \sum_u(b_u-\theta_j)F_u^\pm\le\lambda'
 \quad(b_u\in\{-1,1\}).
\]
Indeed, each absolute sum is the maximum over the sign choices. For the target measures, all these linear inequalities hold with $\lambda'=0$ by the estimates above on positive inputs restricted to the indicated clopen sets. Adding the two estimates for each sign choice proves the envelope and sign assertions in (c). By~\eqref{eq:2.1}, the combined leakage at depth $d_v$ is at most $2\cdot2^{-d'}\le2^{-d_v}$.

For each of the points $z$ above, choose the signs in each array to agree with the signs of $z(F_u^\pm)$. Each resulting masked sum is a test with actual start $d'$ and normalizing factor $a_{\mathrm F}$. Our choice of $d'$ therefore gives
\[
 (1+cM_0)\sum_{\pm,u}|z(F_u^\pm)|
 \le 2(1+cM_0)a_{\mathrm F}\sup_{d(\phi)\ge d'}|z(\widehat\phi)|<\alpha,
\]
independently of the number of entries.

\headnote{Rounding the coefficients.}
For each array, choose rational numbers $m_u^\pm$ such that
\[
 \sum_u|m_u^\pm-w(F_u^\pm)|<\frac{\tau_*}{2}.
\]
For each measure and each array, the combined error in realization and rounding is therefore less than $\tau_*$. By independent sign masks and~\eqref{eq:5.2},
\begin{align*}
 \sum_u |w(F_u^\pm)-\mu_w(F_u^\pm)|\le&\,a_{\mathrm F}\varepsilon,\\
 \sum_u |w(F_u^\pm)-\mu_{w,l}(F_u^\pm)|\le&\,a_{\mathrm F}2^{-l}.
\end{align*}
Indeed, the first sum is at most $a_{\mathrm F}\|w-b\mu_w\|$ and the second at most $a_{\mathrm F}\|w-b\mu_{w,l}\|$. Similarly, $\sum_u|w(F_u^\pm)|\le a_{\mathrm F}$ since $\|w\|\le1$. Combining~\eqref{eq:6.4} and~\eqref{eq:8.6} with our choice of errors, we obtain
\[
 m^\pm\ge4m_0-a_{\mathrm F}\varepsilon-m_0>2m_0,\quad
 \sum_u|m_u^\pm|\le\frac{3}{2}a_{\mathrm F}<M_0.
\]
Thus~\eqref{eq:7.2} holds, and the same lower estimate applies to $w(\sum_u F_u^\pm)$.

For $l\le N$ and $U\in\mathcal F_N$, the set $[U]_q$ is a union of depth $d'$ atoms. By the choice of the samples and $\Delta(f)>\alpha$,
\[
 Q^\pm_{l,U}\le Q(f_0)_{l,U}+\|Q(f)-Q(f_0)\|_\infty+\frac{\alpha}{4}
 \le2\bar\rho_l(U)+\frac{1}{8N}.
\]
The second inequality in~\eqref{eq:8.6} therefore implies
\[
 \sum_{\tau_u^\pm\in[U]_q}|m_u^\pm|\le
 \frac{1}{16}\left(2\bar\rho_l(U)+\frac{1}{8N}\right)+a_{\mathrm F}2^{-l}+\frac{1}{2N}.
\]
Here the last term absorbs the total error in realizing the atom masses and in rounding the coefficients. Since $1/(128N)+1/(2N)<1/N$, we obtain~\eqref{eq:7.16} from~\eqref{eq:7.15}.

To verify admissibility, take a mask $(b_{uv})$ in~\eqref{eq:7.3}. The coefficients on $F_u^+$ and $F_v^-$ satisfy
\[
 \left|c\sum_v b_{uv}m_v^-\right|\le cM_0,\quad
 \left|c\sum_u b_{uv}m_u^+\right|\le cM_0.
\]
Since $d'\ge2d_v$, the cost in $\mathcal A_{r+2}(d_v,D_v)$ is at most $2cM_0a_{\mathrm F}\le1$. The alternative array costs at most $ca_{\mathrm F}\le1$. Their absolute sums are at most $cM_0O^v$ and $cO^v$, respectively, hence at most $O^v$ by~\eqref{eq:6.3}. Both satisfy the required leakage estimate, since a paired label missing $I_{d_v}(z)$ has both components missing that atom. We may take any sufficiently large common end $D_v$.

Let
\[
 s_u^\pm:=w(F_u^\pm),\quad \mathbf s^\pm:=(s_u^\pm)_u,\quad \mathbf m^\pm:=(m_u^\pm)_u.
\]

The purpose of the paired entries can now be seen directly. By~\eqref{eq:7.3},
\[
 w(B_{uv})=c\bigl((m_v^--s_v^-)s_u^+-(m_u^+-s_u^+)s_v^-\bigr).
\]
The two terms containing $s_u^+s_v^-$ have cancelled. Summing the absolute values gives
\[
 \sum_{u,v}|w(B_{uv})|\le c\left(\|\mathbf s^+\|_1\|\mathbf m^- -\mathbf s^-\|_1+
 \|\mathbf s^-\|_1\|\mathbf m^+-\mathbf s^+\|_1\right),
\]
which is less than $\alpha/4$ by the choice of rounding errors.

\headnote{Return to a density.}
For each observation $t$, let $H_t$ be the inverse image of a neighborhood of its moment tuple. Since each tuple belongs to the support of its distribution, $\int_{H_t} f\,d\mathbb P>0$. Define
\[
 f':=\frac{1}{2J}\sum_{t\in J_+\cup J_-}
 \frac{\mathbf1_{H_t}f}{\int_{H_t}f\,d\mathbb P}.
\]
Then $f'\,d\mathbb P\ll f\,d\mathbb P$. We can choose the neighborhoods so small that
\[
 \left\|Q(f')-\frac{Q^++Q^-}{2}\right\|_\infty<\frac{\alpha}{4},\quad
 \sum_{u\in\mathcal D}|(y(f')-w)(u)|<\min\left\{\frac{\alpha}{4},m_0\right\},
\]
where $\mathcal D$ lists the prescribed functions, the indicators of the atoms of $\mathcal F_{d_v}$, the ordinary entries and the plus entries. Indeed, each function in this finite list is a finite linear combination of clopen indicators. In particular, we may take neighborhoods defined by these finitely many coordinates. Before averaging, we can therefore make the error for each observation and each function as small as desired. The triangle inequality now gives
\[
 \sum_{u,v}|y(f')(B_{uv})|<\frac{\alpha}{4}+\frac{\alpha}{4},
 \qquad y(f')\Bigl(\sum_u F_u^+\Bigr)>2m_0-m_0.
\]
Applying the same argument to the prescribed functions and the atom indicators proves (a), using the estimate for $Q(f')$ above. Finally, for each old point $z$, including $y(f)$,
\[
 \sum_{u,v}|z(B_{uv})|+\sum_u|z(F_u^+)|
 \le (1+cM_0)\sum_{\pm,u}|z(F_u^\pm)|<\alpha
\]
by the choice of $d'$. This proves (b).
\end{proof}

\subsection{Filling the ordered trees}

Fix $i$ large enough that $r+2,2q\le L_i$. Let $k:=k_i$ and $L:=L_i$. We use the forest of Section~\ref{sec:3} at rank $r+2$ and arity $2q$, with the prescribed empty first root. The input to its second root will be $y^1=y(f_0)$.

For a terminal slot or a subtree $D$, let $U_D$ be its ordinary array and let $P_D$ be its list of raw plus functions. Let $p_D:=\sum_{u\in P_D}u$. At a node of code $m$, we concatenate the lists of its slots $v$, multiplying each entry by $1/R_m$. In particular,
\[
 p_D=\frac{1}{R_m}\sum_v p_v,\quad |z|_{U_D}=\frac{1}{R_m}\sum_v |z|_{U_v}.
\]
We use the same recursion for the cell sums $O_B^D$, the envelope $O^D=\sum_B O_B^D$ and the sign errors of Lemma~\ref{lem:8.1}\textup{(c)}. These objects include all weights within $D$. The factors from strict ancestors and the factor $1/k$ are omitted. For a finite list $P$ of functions, write $|z|_P:=\sum_{u\in P}|z(u)|$, counting occurrences, as for arrays in Section~\ref{sec:3}.

We now use Lemma~\ref{lem:8.1} to construct an entire forest to which Lemma~\ref{lem:3.1} applies.

\begin{lemma}\label{lem:8.2}
Fix $\alpha>0$, a finite list of clopen step functions and a finite list of points of $Z$. The forest can be filled with a system of points of $C$ satisfying exactly the recursion \eqref{eq:3.1}, the window bounds \eqref{eq:3.2}, and the ordinary array bounds \eqref{eq:3.3}. It has the following additional properties.
\begin{enumerate}
\item[\textup{(a)}] For every prescribed function $u$,
\[
 |(y^k-y^1)(u)|<\alpha.
\]
\item[\textup{(b)}] On $A_j$, the new forest satisfies
\[
 O_B^{\mathrm{new}}\le D_{jB}+\alpha,\quad
 \sum_{\omega,u}\omega(|F_u|-\theta_j F_u)\le\alpha.
\]
All nonempty terminal slots satisfy \eqref{eq:7.16} and the raw leakage bound of Lemma~\ref{lem:8.1}\textup{(c)}.
\item[\textup{(c)}] The clopen step function
\begin{equation}\label{eq:8.7}
 \psi:=\sum_{v\text{ terminal}}\omega_v\sum_u F_u^+
\end{equation}
satisfies
\[
 y^k(\psi)\ge\frac{m_0}{2},\quad |z(\psi)|<\alpha\text{ for each specified }z,\quad
 \|\psi\|_{Z^*}\le\frac{k a_{\mathrm S}}{c}.
\]
\end{enumerate}
In (b) and (c), the whole forest is taken with the weights \eqref{eq:2.3}.
\end{lemma}

\begin{proof}
A slot will often be constructed on a conditional probability to avoid the sets used by earlier slots of its round. To recover the exact input required by~\eqref{eq:3.1}, we keep the complementary part fixed throughout that slot. We first describe the resulting affine maps and then construct the trees by induction on their height.

\headnote{Restoring the full input.}
Suppose that a density $f$ on $T_0$ is written
\[
 f=(1-\rho)f^++\rho f^-,\quad 0\le\rho<1,
\]
where $f^+$ and $f^-$ are probability densities. For $\rho=0$, all maps below are the identity and we omit $f^-$. For $\rho>0$, let $z_-:=y(f^-)\in C$ and define
\begin{equation}\label{eq:8.8}
 \mathcal R(u):=(1-\rho)u+\rho f^-,\quad A(w):=(1-\rho)w+\rho z_-.
\end{equation}
Thus $\mathcal R(f^+)=f$, $y(\mathcal R(u))=A(y(u))$ and $A(C)\subset C$. Construct the slot on $f^+$. If it returns a density $g$, the output used by its parent is $\mathcal R(g)$. For the system of points in Section~\ref{sec:3}, apply $\mathcal R$ to \emph{every} recorded density in the slot. This includes each initial copy, each intermediate density and each final average at every depth. The functions and the forest record are left unchanged.

For any $n$ recorded densities $u_b$,
\[
 \mathcal R\left(\frac{1}{n}\sum_{b=1}^n u_b\right)=\frac{1}{n}\sum_{b=1}^n\mathcal R(u_b),\quad
 A(w')-A(w)=(1-\rho)(w'-w).
\]
If the slot is a node of code $j$ and its local increments before this operation are $v_{\ell b}^{(j)}$, then
\begin{equation}\label{eq:8.9}
 \begin{split}
 y(\mathcal R(g))-y(f)=&\,(1-\rho)(y(g)-y(f^+))\\
 =&\,\frac{1}{N_j}\sum_{\ell,b}(1-\rho)v_{\ell b}^{(j)}.
 \end{split}
\end{equation}
Each initial copy now equals $y(\mathcal R(f^+))=y(f)$, and each summand is the increment of the corresponding transformed copy. Thus the increment of the parent slot equals the difference of the child's output and input, as required in~\eqref{eq:3.1}. The same identity holds at all lower nodes. Each previously established bound in \eqref{eq:3.2} is preserved, since every increment is multiplied by $1-\rho$. For a terminal slot, just the first equality is needed. Also, $g\,d\mathbb P\ll f^+\,d\mathbb P$ implies $\mathcal R(g)\,d\mathbb P\ll f\,d\mathbb P$. The relations
\[
 \|Q(f^+)-Q(f)\|_\infty\le 2\rho M_{\mathrm{tr}},\quad Q(\mathcal R(g))-Q(f)=(1-\rho)(Q(g)-Q(f^+))
\]
will control the sample means and the recorded densities, respectively. In particular, estimates for the change on any given function pass to the full input with the factor $1-\rho$, independently of the norm of the function.

\headnote{Induction on the height.}
The induction concerns a single terminal slot or subtree. We allow an arbitrary preceding record consistent with its address only for the purposes of coding and ordering the time intervals. At each node, we apply the coding function fixed in Section~\ref{sec:2} to the parameters, the address and the entire record available when we reach that node. The parent node verifies the joint envelope bound for the slots it constructs in each round. The induction requires no extension of an arbitrarily prescribed partial round.

Let $\tau:=a/(64(k+1))$. Consider a terminal slot or a subtree $D$ in one of the roots $2,\ldots,k$, with $d_*$ strict node ancestors. The root has $d_*=0$ and a terminal slot has $d_*\le k$. Its input consists of a density $f$ with $\Delta(f)>0$ and a clopen set $F$ satisfying
\[
 \beta_t(F)\le d_*\tau \quad\text{for }f\,d\mathbb P\text{-almost every }t.
\]
We may prescribe finite lists of clopen step functions, points of $Z$ and positive finite measures on $K$. For each such measure, we may prescribe a positive upper bound on the mass of $V_D$ in (3) below. For each $0<\delta<\min(1/8,\Delta(f))$, we claim that $D$ can be constructed with the following properties.
\begin{enumerate}
\item[\textup{(1)}] The output density $f'$ satisfies $f'\,d\mathbb P\ll f\,d\mathbb P$. The change from $y(f)$ to $y(f')$ is at most $\delta$ in absolute value on each prescribed function. The same estimate holds for every normalized test of rank at most $L$ ending before the start of $D$. For this purpose, the start of a node of code $m$ is $N_m$. The $Q$-vectors of all sampling inputs, all densities in the recorded system and both empirical probabilities at each terminal slot lie within $\delta$ of $Q(f)$ in the supremum norm.
\item[\textup{(2)}] On the output,
\[
 |y(f')|_{U_D}\le\delta,\quad y(f')(p_D)\ge m_0-\delta.
\]
On $y(f)$ and on every prescribed point $z$, we have $|z|_{U_D}\le\delta$ and $|z|_{P_D}\le\delta$.
\item[\textup{(3)}] The envelope satisfies $O^D\le 1/2+\delta$ everywhere and $O^D\le\delta$ off a clopen $V_D$ disjoint from $F$. The mass of $V_D$ for each prescribed measure is less than its specified bound. On $A_j$, we have $O_B^D\le D_{jB}+\delta$ and sign error at most $\delta$.
\end{enumerate}
The system recorded in $D$ must satisfy \eqref{eq:3.1} at every node and \eqref{eq:3.2} for every slot \emph{inside} $D$. A bound for the increment across $D$ itself will be imposed by its parent. The auxiliary densities $f^-$ in \eqref{eq:8.8} are used only to define the affine maps. They are never sampling inputs.

At a terminal slot, these assertions follow from Lemma~\ref{lem:8.1} since $d_*\tau<a/32$. Choose its start after all preceding ends and at least $N_j$ for each ancestor of code $j$. The conditions \eqref{eq:7.16} and the leakage estimate then hold at every terminal slot and persist under \eqref{eq:8.8}.

\headnote{One round of a node.}
Suppose $D$ has code $m$ and abbreviate $R=R_m$, $n=N_m$. Assume that (1)--(3) hold for its slots, which may all be terminal. Before constructing any of its slots, choose
\begin{equation}\label{eq:8.10}
 0<e<\min\left\{N_m^{-4},\frac{\delta}{16Rn^2}\right\},\quad
 0<\zeta<\frac{e}{8(1+M_{\mathrm{tr}}+m_0)}.
\end{equation}
Let $f_b^0:=f$ for $1\le b\le n$. We denote the density of copy $b$ after round $\ell$ by $f_b^\ell$. At the beginning of round $\ell$, let $f_b:=f_b^{\ell-1}$ for $1\le b\le n$. All these densities are known before the first slot of this round is filled. Densities at later rounds remain absolutely continuous relative to $f\,d\mathbb P$. In particular, the original bound on $\beta_t(F)$ continues to hold.

Process the slots in the order $1,\ldots,n$. When constructing slot $h$, require its set $V_h$ from (3) to have mass less than $\zeta\tau/n$ for each of the finite measures
\[
 \nu_b:=\int f_b(t)\beta_t\,d\mathbb P(t),\quad h<b\le n.
\]
Here and below, the round index on $V_h$ is suppressed. We also divide each mass bound prescribed at $D$ among its $Rn$ slots. To construct slot $b$, let
\[
 F'_b:=\bigcup_{h<b} V_h,\quad E_b:=\{t:\beta_t(F'_b)\le\tau\},\quad
 \rho_b:=\int_{E_b^c} f_b\,d\mathbb P.
\]
For $b>1$, Markov's inequality yields
\[
 \rho_b\le\frac{\nu_b(F'_b)}{\tau}
 \le\frac{1}{\tau}\sum_{h<b}\nu_b(V_h)<\frac{b-1}{n}\zeta<\zeta.
\]
For $b=1$, we have $\rho_1=0$. We use the conditional densities
\[
 f_b^+:=\frac{\mathbf1_{E_b}f_b}{1-\rho_b},\quad
 f_b^-:=\frac{\mathbf1_{E_b^c}f_b}{\rho_b}\quad(\rho_b>0\ \text{for the second formula}).
\]
The forbidden set for the next depth satisfies
\[
 \beta_t(F\cup F'_b)\le d_*\tau+\tau=(d_*+1)\tau
 \quad\text{for }f_b^+\,d\mathbb P\text{-almost every }t.
\]

We apply the induction hypothesis to this slot with
\[
 \text{input }f_b^+,\qquad
 \text{forbidden set }F\cup F'_b,\qquad
 \text{tolerance }e/4.
\]
We verify below that $\Delta(f_b^+)>e/4$. In addition to the inherited points of $Z$, prescribe $y(f)$, $y(f_b)$, and $y(f_b^-)$ when it is defined. We also prescribe the other current copies, namely
\[
 y(f_h^\ell)\quad(1\le h<b),\qquad
 y(f_h^{\ell-1})\quad(b<h\le n).
\]
The copies with $h<b$ have already been updated in this round, whereas the copies with $h>b$ are still at their initial values for the round. Thus all the prescribed points are known before the recursive call. Keep the inherited list of functions. For every previously completed slot $D'$ of this node, including those from earlier rounds, add the functions
\[
 p_{D'}\quad\text{and}\quad \sum_{u\in U_{D'}}\sigma_u u \quad(\sigma_u\in\{-1,1\}).
\]
In this notation, $u$ ranges over the functions in the array, with multiplicity. This list is finite at the time of use. Its size and the norms of its functions need no advance bound. The tolerance in \eqref{eq:8.10} was fixed before any of them were chosen.

Apply \eqref{eq:8.8} to the returned system with $\rho=\rho_b$ and $f^-=f_b^-$. If $g$ is its conditional output, the updated copy is
\[
 f_b^\ell:=\mathcal R(g)=(1-\rho_b)g+\rho_b f_b^-,
\]
where the last term is omitted for $\rho_b=0$. Absolute continuity relative to $f_b\,d\mathbb P$ holds by construction. The extra condition defining $E_b$ was used only for sampling inside this slot. This copy is next used in a new round, where the union of preceding sets starts afresh.

\headnote{Verification of the induction.}
We first justify every use of the moment tolerance. In round $\ell$, the current moments of each incoming copy differ from $Q(f)$ by at most $(\ell-1)e$, by induction on the rounds. Conditioning changes those moments by at most $2\zeta M_{\mathrm{tr}}<e/4$. More precisely, by~\eqref{eq:8.10},
\[
 \Delta(f_b^+)\ge\Delta(f)-(\ell-1)e-2\zeta M_{\mathrm{tr}}
 >\delta-(R-1)e-\frac{e}{4}>\frac{e}{4}.
\]
All sampling inputs and sample means in the recursive construction are then within $(\ell-1)e+e/2$ of $Q(f)$. If $u$ is any density recorded by the recursive call, then
\[
 \|Q(\mathcal R(u))-Q(f_b)\|_\infty=(1-\rho_b)\|Q(u)-Q(f_b^+)\|_\infty\le \frac{e}{4}.
\]
This applies to the output in particular. It proves the estimate for the next round and establishes (1) for the moments, since $Re<\delta$.

By~\eqref{eq:8.9} and its terminal version, the change on each prescribed function is at most $e/4$. The same bound holds for each normalized test of rank at most $L$ ending before this slot. Averaging the final copies, we obtain
\[
 f':=\frac{1}{n}\sum_{b=1}^n f_b^R,\quad
 y(f')-y(f)=\frac{1}{n}\sum_{\ell=1}^R\sum_{b=1}^n
 \bigl(y(f_b^\ell)-y(f_b^{\ell-1})\bigr).
\]
This is~\eqref{eq:3.1} at $D$. Every slot starts at or after $N_m$. For each prescribed function and for every normalized test of rank at most $L$ ending before $N_m$, the absolute change is therefore at most $Re/4<\delta$. This proves (1).

For each individual slot, the estimate $e/4<N_m^{-4}$ proves~\eqref{eq:3.2} for tests ending before its start. Once its output is fixed, the decay following~\eqref{eq:2.4} allows us to extend the last terminal end $t_v$ until
\[
 \sup_{d(\phi)>t_v}|(y(f_b^\ell)-y(f_b^{\ell-1}))(\widehat\phi)|\le N_m^{-4}.
\]
Make this extension as soon as the slot returns its output, before computing the next code. If the slot is the last one at several levels, enlarge its last terminal end successively to meet the requirements at all those levels. A larger end leaves the earlier choices admissible and only reduces the family of tests in the last supremum. We then use this final end in the record on which the next code is evaluated. By~\eqref{eq:8.9}, subsequent affine maps preserve the averaging identities and multiply each increment by a factor in $[0,1]$. This proves both window estimates for the completed system.

We now verify the rule S bound at the parent node $D$. Fix a round $\ell$. By (3) with tolerance $e/4$, the slots constructed in this round satisfy
\[
 O^{(\ell,b)}(z)\le \tfrac12\mathbf1_{V_b}(z)+\tfrac e4\quad(z\in K).
\]
Since each $V_b$ was chosen disjoint from $\bigcup_{h<b}V_h$, summing over the slots gives
\[
 \sum_b O^{(\ell,b)}(z)\le
 \frac12\sum_b\mathbf1_{V_b}(z)+\frac{ne}{4}
 \le\frac12+\frac{ne}{4}\le1
\]
by~\eqref{eq:8.10}. For $z\in A_j$, we use (3) on $V_b$ and the bound $O_B^{(\ell,b)}(z)\le O^{(\ell,b)}(z)\le e/4$ off $V_b$. Thus
\[
 \sum_b O_B^{(\ell,b)}(z)
 \le D_{jB}(z)\sum_b\mathbf1_{V_b}(z)+\frac{ne}{4}
 \le D_{jB}(z)+\frac{ne}{4}.
\]
The sign errors also sum to at most $ne/4$. Average these estimates over the $R$ rounds and let $V_D$ be the union of the sets $V_b$ over all rounds. Since $ne/4<\delta$ and the prescribed mass bounds were divided among the $Rn$ slots, this proves (3).

To prove (2), fix a single slot $D'$ of $D$. Just after its update, the ordinary absolute sum on the updated copy is at most $e/4$. Indeed, the conditional output and $y(f_b^-)$ both have this bound whenever the second point occurs. Its plus sum on the updated copy is at least
\[
 (1-\rho_b)(m_0-\frac{e}{4})-\rho_b\frac{e}{4}=m_0-\frac{e}{4}-\rho_b m_0\ge m_0-e.
\]
On each other copy, both absolute sums are at most $e$. The finite list prescribed above includes $p_{D'}$ and all signed sums of $U_{D'}$. Each subsequent update of a copy changes the evaluation of each of these functions by at most $e$. There are at most $R$ such updates per copy. For the ordinary list, we use the identity
\[
 |z|_{U_{D'}}=\max_{\sigma_u=\pm1}z\left(\sum_{u\in U_{D'}}\sigma_u u\right).
\]
It follows that the same bound on the change holds for the maximum over the signs. Just after this slot, the sum of the evaluations of $p_{D'}$ on the $n$ copies is at least $(m_0-e)-(n-1)e$. The ordinary absolute sum is at most $e$ on each copy. Each copy subsequently loses at most $Re$ in either estimate. Thus, before the weight $1/R$ is applied,
\[
 y(f')(p_{D'})\ge\frac{(m_0-e)-(n-1)e}{n}-Re=\frac{m_0}{n}-(1+R)e,\qquad
 |y(f')|_{U_{D'}}\le(1+R)e.
\]
Summing over the $Rn$ slots with weight $1/R$, we obtain
\[
 y(f')(p_D)\ge m_0-n(1+R)e,\quad |y(f')|_{U_D}\le n(1+R)e.
\]
Here $1/n$ comes from the average of the copies and $1/R$ from the array at the node. In particular, the accumulated error is
\[
 \frac{Rn}{R}(1+R)e=n(1+R)e
 <\frac{1+R}{16Rn}\delta\le\frac{\delta}{8n}.
\]
On $y(f)$ and the other prescribed points, both absolute sums are at most $(Rn/R)e=ne<\delta$. This proves (2).

This completes the induction. We use (1)--(3) when the corresponding subtree returns its output. In particular, the lower estimate for $p_D$ is local to this step. Later affine maps on a larger tree preserve the averaging identities and the window bounds throughout the recorded system. They do not require a new application of the sampling construction to the transformed points.

\headnote{Successive roots.}
Starting with $f_0$, use the construction on roots $2,\ldots,k$ in order with $F=\varnothing$. Choose positive root tolerances $\delta_g$ with
\[
 \sum_{g=2}^k\delta_g<\min\left\{\alpha,\frac{1}{8N},\frac{1}{k},\frac{m_0}{8}\right\}.
\]
Let $f^1:=f_0$ and let $f^g$ be the full output density of root $g$ with input $f^{g-1}$. By (1),
\[
 \Delta(f^{g-1})\ge\frac{1}{8N}-\sum_{h=2}^{g-1}\delta_h>\delta_g.
\]
Thus every root is admissible and $y^g=y(f^g)$. Include the initially prescribed points and functions throughout, adding the plus sums of all previous roots to the functions. By (2), the two ordinary absolute sums in \eqref{eq:3.3} add to at most $2\delta_g<2/k$. Part (a) follows by summing (1). Averaging (3) over the roots, including the empty root, proves (b).

Let $D_g$ denote root $g$. By (2) at root $g$ and (1) at each subsequent root,
\[
 y^k(p_{D_g})\ge m_0-\sum_{h=g}^k\delta_h>\frac{7m_0}{8}\quad(2\le g\le k).
\]
Since $k\ge3$, averaging with the empty root yields
\[
 y^k(\psi)\ge\frac{k-1}{k}\frac{7m_0}{8}\ge\frac{m_0}{2},\quad
 |z(\psi)|\le\frac{1}{k}\sum_{g=2}^k\delta_g<\alpha
\]
for each prescribed point $z$, where the second estimate follows from (2). Finally, for a single root $D$, the function $c\,p_D/k$ is a scalar test of the completed forest. Use the alternative arrays in that root and retain precisely its interval. By normalization,
\[
 \left\|\frac{c\,p_D}{k a_{\mathrm S}}\right\|_{Z^*}\le1,\quad
 \|\psi\|_{Z^*}\le\frac{1}{k}\sum_{g=2}^k\|p_{D_g}\|_{Z^*}\le\frac{k a_{\mathrm S}}{c}.
\]
For the last inequality, we use the estimate for one root at a time and the triangle inequality. This proves (c).
\end{proof}

\section{Iteration and contradiction}\label{sec:9}

The preceding construction produces one new function and makes its evaluation large at the new point. We now repeat it $i$ times. There are two requirements on the iteration. At the next point, the old forests must still satisfy the hypotheses of Proposition~\ref{prop:7.2}. At the last point, the evaluations of all the earlier functions must still be large. These are the two estimates needed for~\eqref{eq:1.1}.

\begin{proof}[Proof of Theorem~\ref{thm:1}]
By Section~\ref{sec:2}, $X$ is a separable real Banach space with separable dual. The absolutely continuous $X$-valued measure $\mathbf m$ has bounded variation and no Bochner density. It remains to prove KMP.

Suppose KMP fails. By the reduction after Theorem~\ref{thm:1}, there is a nonempty closed bounded convex set $H\subset X$ with no extreme points. Choose $\lambda'>0$ so small that
\[
 \lambda'H\subset B_X,\quad C:=J(\lambda'H)\subset B_Z.
\]
By Section~\ref{sec:2}, $C$ is closed in $Z$. The map $x\mapsto\lambda'Jx$ is injective and linear, so $C$ has no extreme points. Thus $C\subset\mathcal K\cap Z$ satisfies the hypotheses of Section~\ref{sec:5}.

Apply Proposition~\ref{prop:7.2} and fix $x_1\in\mathcal G$. Since $\mathcal V$ is relatively open in $C$, we may choose $\varrho>0$ such that
\[
 C\cap B_Z(x_1,\varrho)\subset\mathcal V,
\]
where the ball is open. With the common data fixed, let
\[
 \kappa:=\frac{p_0m_0}{16}>0,\quad C_2:=\frac{a_{\mathrm S}}{c}.
\]
Both constants are independent of $i$. For arbitrarily large $i$, we shall construct $i$ forests with the same parameter $k=k_i$.

\headnote{Parameters and preservation of the restrictions.}
Choose $i$ large enough that
\[
 \max(r+2,2q)\le L_i,\quad k_i\ge N,\quad ia_{\mathrm S}\le i^2,\quad i\xi_i<\frac{\varrho}{2},\quad
 i\sum_{d\ge 2k_i}2^{-d}<\frac{1}{N}.
\]
These choices are possible since $L_i=i^2$, $k_i>2^{(i+2)^8}$ and $i\xi_i\to0$ by Lemma~\ref{lem:3.1}. We take $i$ large enough for that lemma and Lemma~\ref{lem:8.2} to apply. We then choose
\[
 0<\alpha<\min\left\{\frac{1}{2Ni|\mathcal P|},\frac{\kappa}{4i}\right\}.
\]
We verify by induction that the list after each step satisfies (i), (ii) of Section~\ref{sec:7} and \eqref{eq:7.16}. This holds for the empty list. Each new forest has its full interval retained, including the empty first root. Its usable start for rank $r+3$ is at least $2k_i$. For any list of at most $i$ such forests, condition (i) therefore holds with $s=k_i$, since $G(k_i)=i^2$.

Let $O_B$ denote the current cell sum and $O_B^{\mathrm{new}}$ the contribution of the next forest. On $A_j$, Lemma~\ref{lem:8.2}\textup{(b)} and~\eqref{eq:8.1} give
\[
 O_B+O_B^{\mathrm{new}}\le O_B+(B_{jB}-O_B)_++\alpha=\max(O_B,B_{jB})+\alpha.
\]
The sign error increases by at most $\alpha$ at each step. Thus after $h\le i$ steps, the sums for the enlarged list satisfy
\[
 O_B\le B_{jB}+h\alpha,\quad
 \sum_{\omega,u}\omega(|F_u|-\theta_jF_u)\le h\alpha\quad\text{on }A_j.
\]
In particular, the individual errors are at most $1/N$. Summing over $B$ and using $\sum_B B_{jB}\le1$ gives
\[
 O\le\sum_B B_{jB}+h|\mathcal P|\alpha
 \le1+i|\mathcal P|\alpha<1+\frac1{2N}
 \quad\text{on }A_j .
\]
This proves~\eqref{eq:7.5} and the absolute sum bound on $\bigcup_j A_j$.

Within each forest, the terminal starts are strictly successive and at least $2k_i\ge N$. Starts in different forests may coincide, so we first sum within one forest. A label missing $I_N(z)$ also misses $I_{d_v}(z)$. By the leakage estimate in Lemma~\ref{lem:8.2}\textup{(b)} and $\omega_v\le1$,
\[
 \sum_{\omega,u:\,\tau_u\notin[I_N(z)]_q}\omega|F_u(z)|
 \le h\sum_{d\ge2k_i}2^{-d}<\frac{1}{N}.
\]
This proves~\eqref{eq:7.6}. Outside $\bigcup_j A_j$, every raw label misses $I_N(z)$, since $N\ge p$ and the labels lie in $A$. Hence $O\le1/N$ there. This proves (ii), and the new slots satisfy~\eqref{eq:7.16} by Lemma~\ref{lem:8.2}\textup{(b)}. The enlarged list can therefore be used at any subsequent point of $\mathcal G$.

\headnote{The change at one point.}
Suppose the current point is $x_h\in\mathcal G$. For its own law, the existing list satisfies \eqref{eq:7.8} by Proposition~\ref{prop:7.2}. Use $T_0$ and $f_0$ of Section~\ref{sec:8} for that law. We have
\[
 x_h=p_*y^1+(1-p_*)z,\quad y^1=y(f_0),\quad p_*=\chi(T)\mathbb P(T_0)\ge\frac{p_0}{2}.
\]
Indeed, $p_*=\chi(T_0)$ and $\mathbb P(T_0)\ge1/2$. For $p_*<1$, the complementary mean is taken with respect to the original law,
\[
 z:=\frac{1}{1-p_*}\int_{T_0^c} e_t\,d\chi(t)\in C
\]
by~\eqref{eq:5.1}. When $p_*=1$, we omit the term involving $z$ throughout.

Apply Lemma~\ref{lem:8.2} with tolerance $\alpha$, prescribing the earlier functions $\psi_1,\ldots,\psi_{h-1}$ in (a) and the point $z$, when present, in (c). Let $\psi_h$ be the resulting function. Set
\[
 x'_h:=p_*y^k+(1-p_*)z\in C.
\]
We apply Lemma~\ref{lem:3.1} to the system with root endpoints $y^1,\ldots,y^k$ furnished by Lemma~\ref{lem:8.2}. Indeed, the identities~\eqref{eq:8.9} give~\eqref{eq:3.1} for the full inputs to the slots, and~\eqref{eq:3.2} and~\eqref{eq:3.3} hold for this system. We obtain $\|y^k-y^1\|_Z\le\xi_i$. Only now do we use the outer convex combination. Since $x'_h-x_h=p_*(y^k-y^1)$, we have
\[
 \begin{aligned}
 \|x'_h-x_h\|_Z&=p_*\|y^k-y^1\|_Z\le p_*\xi_i\le\xi_i,\\
 x'_h(\psi_h)&\ge p_*\frac{m_0}{2}-(1-p_*)\alpha\ge 4\kappa-\alpha\ge 3\kappa.
 \end{aligned}
\]
For $j<h$, Lemma~\ref{lem:8.2}\textup{(a)} yields
\[
 |(x'_h-x_h)(\psi_j)|=p_*|(y^k-y^1)(\psi_j)|<\alpha.
\]

Before choosing the next point, we use the displacement estimates through step $h$, including the $h-1$ previous moves back to $\mathcal G$. They imply
\[
 \|x'_h-x_1\|_Z\le h\xi_i+(h-1)\frac{\varrho}{4i}<\frac{3\varrho}{4}.
\]
In particular, $x'_h\in\mathcal V$. If $h<i$, density of $\mathcal G$ in $\mathcal V$ gives $x_{h+1}\in\mathcal G$ with
\[
 \|x_{h+1}-x'_h\|_Z<
 \min\left\{\frac{\varrho}{4i},\frac{\kappa}{4iC_2k_i}\right\}.
\]
By Lemma~\ref{lem:8.2}\textup{(c)}, $\|\psi_j\|_{Z^*}\le C_2k_i$ for every $j\le h$. Thus this one choice gives
\[
 \|x_{h+1}-x'_h\|_Z<\frac{\varrho}{4i},\quad
 |(x_{h+1}-x'_h)(\psi_j)|<\frac{\kappa}{4i}\quad(1\le j\le h).
\]
The law at $x_{h+1}$ may differ from the law at $x_h$. The preceding verification of the restrictions allows us to continue the construction.

\headnote{A single approximation at the endpoint.}
Write $y=x'_i$ for the point denoted by $y_i$ in Section~\ref{sec:1}. Fix $h\le i$. The difference between the last point and the point where $\psi_h$ was chosen is
\[
 y-x'_h=\sum_{j=h}^{i-1}\bigl[(x_{j+1}-x'_j)+(x'_{j+1}-x_{j+1})\bigr].
\]
On $\psi_h$, the first term in each bracket is bounded in modulus by $\kappa/(4i)$, and the second by $\alpha$. The sum is empty if $h=i$. Hence
\[
 |(y-x'_h)(\psi_h)|\le(i-h)\left(\alpha+\frac{\kappa}{4i}\right)<\frac{\kappa}{2}.
\]
By~\eqref{eq:8.7}, each $|\psi_h|$ is at most the envelope of its forest. Combining this observation with (ii) and Lemma~\ref{lem:8.2}\textup{(c)}, we obtain~\eqref{eq:1.1},
\[
 y(\psi_h)\ge\kappa,\quad \|\psi_h\|_{Z^*}\le C_2k_i,\quad
 \sum_{h=1}^i|\psi_h|\le O\le 2.
\]
All these evaluations are at the same point $y\in C$. Applying~\eqref{eq:2.6} once, at $y$ with index $i$, we find a measure $\mu_i$ such that
\[
 \|\mu_i\|_{\TV}\le i^{\frac{3}{4}},\quad
 \|y-b\mu_i\|_{Z^{**}}\le\epsilon_i\le k_i^{-5}.
\]
Consequently,
\begin{align*}
 \kappa i\le&\, y\left(\sum_{h=1}^i\psi_h\right)\\
 \le&\,\int_K\sum_{h=1}^i|\psi_h|\,d|\mu_i|+\epsilon_i\sum_{h=1}^i\|\psi_h\|_{Z^*}\\
 \le&\,2i^{\frac{3}{4}}+\epsilon_i\, i k_i \frac{a_{\mathrm S}}{c}.
\end{align*}
Dividing by $i$, we obtain
\[
 0<\kappa\le2i^{-\frac{1}{4}}+C_2k_i^{-4}\to0,
\]
a contradiction. This proves KMP.
\end{proof}

\appendix

\section{Restriction of measures and extreme points}\label{sec:A}

We shall use Lemma~\ref{lem:3.1} to prove that the extreme points of the set $Y$ in Remark~\ref{rem:2.3} contain a dense $G_\delta$ subset of $Y$. We also show that $b\mu\in Z$ need not imply $b(\mu\restriction U)\in Z$ even for a clopen set $U$. The proof uses only Sections~\ref{sec:2} and~\ref{sec:3} and is independent of Theorem~\ref{thm:1}. We identify $X$ with its image under $J$.

\begin{proposition}\label{prop:A.1}
One has
\[
 Y=\{b\mu\in Z:\mu\text{ is a Borel probability on }K\}.
\]
The relative $X$-norm and $Z$-norm topologies on $Y$ agree. There is a dense $G_\delta$ subset $Y_0$ of $Y$ such that for every $b\mu\in Y_0$,
\begin{equation}\label{eq:A.1}
 h\in L^1(\mu),\quad b(h\mu)\in Z\quad\Longrightarrow\quad
 h\text{ is constant $\mu$-almost everywhere}.
\end{equation}
In particular, $Y_0\subset\ext Y$.
\end{proposition}
\begin{proof}
Let $\mathcal D$ be the set of images of probability densities and $\mathcal M_1$ the set of Borel probabilities on $K$,
\[
 \mathcal D:=\{b(f\lambda):f\ge0,\ \|f\|_1=1\},\quad
 \mathcal M_1:=\{\mu\in M(K):\mu\ge0,\ \mu(K)=1\}.
\]
Each $\mu\in\mathcal M_1$ has cylinder approximations $\mu_s$ as in Lemma~\ref{lem:2.1}\textup{(ii)}, with $b\mu_s\in\mathcal D$ and $b\mu_s\xrightarrow{w^*}b\mu$. Conversely, $b(\mathcal M_1)$ is weak-star compact and contains $\mathcal D$. Thus
\[
 \overline{\mathcal D}^{w^*}=b(\mathcal M_1),\quad
 \overline{\mathcal D}^{\|\cdot\|_Z}=b(\mathcal M_1)\cap Z.
\]
Indeed, the relative weak-star topology on $Z\subset Z^{**}$ is the weak topology of $Z$. It follows from the convexity of $\mathcal D$ and the Hahn--Banach separation theorem that
\[
 b(\mathcal M_1)\cap Z
 =\overline{\mathcal D}^{w^*}\cap Z
 =\overline{\mathcal D}^{w}
 =\overline{\mathcal D}^{\|\cdot\|_Z}.
\]

Every $z$ in the $Z$-norm closure belongs to $D$ of Section~\ref{sec:2}. Hence
\[
 |z|_n\le\frac{1}{A_n},\quad \|z\|_X\le\Lambda:=\left(\sum_{n\ge1}A_n^{-2}\right)^{\frac{1}{2}}.
\]
For any two points $z,w$ in this closure, we have
\[
 |z-w|_n\le\min\{\epsilon_n^{-1}\|z-w\|_Z,\ |z|_n+|w|_n\}
 \le\min\{\epsilon_n^{-1}\|z-w\|_Z,\ 2/A_n\}.
\]
Splitting the sum defining $\|z-w\|_X^2$ at $m$, we obtain
\[
 \|z-w\|_X^2\le\left(\sum_{n=1}^m\epsilon_n^{-2}\right)\|z-w\|_Z^2
 +4\sum_{n>m}A_n^{-2}.
\]
Since $\sum_n A_n^{-2}<\infty$, we can make the second term arbitrarily small by choosing $m$ large. With $m$ fixed, we can then make the first term small by taking $\|z-w\|_Z$ sufficiently small. The converse implication follows from $\|z-w\|_Z\le\|J\|\|z-w\|_X$. Thus the two topologies agree on $\overline{\mathcal D}^{\|\cdot\|_Z}$, which therefore coincides with $Y=\overline{\mathcal D}^{\|\cdot\|_X}$. In particular, $Y$ is complete for the $Z$-norm.

\headnote{Open sets of approximants.}
Fix a nonempty proper clopen set $U\subset K$ and an integer $s\ge1$. Let $\mathcal O(U,s)$ consist of all $b\mu\in Y$ for which some \emph{unnormalized} rule S test $\Phi$ of rank two, arity two and actual start at least $s$ satisfies
\begin{equation}\label{eq:A.2}
 \int_K\left|\Phi-\frac{1}{2}(\mathbf 1_U-\mu(U))\right|\,d\mu<\frac{1}{s}.
\end{equation}
For fixed $\Phi$, choose $D$ so that $\Phi$ and $\mathbf1_U$ are constant on each atom $I$ of $\mathcal F_D$, with values $\Phi_I$ and $u_I$, respectively. The integral in~\eqref{eq:A.2} equals
\[
 \sum_I \left|\Phi_I-\frac12\bigl(u_I-\mu(U)\bigr)\right|\mu(I).
\]
Since $\mu(I)=(b\mu)(\mathbf1_I)$ is continuous on $Y$ for each clopen $I$, this expression is continuous. Taking the union over $\Phi$ shows that $\mathcal O(U,s)$ is relatively open in $Y$.

We next prove that $\mathcal O(U,s)$ is dense. We shall approximate $b\nu$ by a point $b\nu'$ with $\nu'(U)=\nu(U)$, constructing at the same time a test $\Phi$ satisfying~\eqref{eq:A.2} for $\nu'$.

It suffices to consider $\nu$ with a strictly positive rational clopen step density. Indeed, given a probability density $f$, choose strictly positive rational clopen step functions $g_n$ with $\|g_n-f\|_1\to0$. Since each cylinder has rational $\lambda$-measure, $c_n=\int g_n\,d\lambda$ is rational. Moreover,
\[
 \|g_n/c_n-f\|_1
 \le |1-c_n|+\|g_n-f\|_1\le2\|g_n-f\|_1.
\]
The assertion follows from the continuity of $f\mapsto b(f\lambda)$ from $L^1(\lambda)$ into $X$. Fix such a $\nu$ and choose
\[
 p:=\nu(U),\quad 0<\eta<\min\left(p,1-p,\frac{1}{2s}\right).
\]
Use the reference forest of Section~\ref{sec:3} for rank and arity two, with $i$ arbitrarily large, $k=k_i$ and first start at least $s$. Since $Y\subset D\subset B_Z$ and $\Lambda\ge1$, the preceding norm estimate allows us to use the convex set
\[
 \Lambda^{-1}Y\subset J(B_X)\cap B_Z\subset\mathcal K\cap Z
\]
in Lemma~\ref{lem:3.1}. All probabilities $\sigma$ in this construction have rational clopen step densities and satisfy $\sigma(U)=p$.

\headnote{One terminal slot.}
Given the current probability $\sigma$ and a forbidden clopen set $F$ with $\sigma(F)<\eta$, choose $d_v$ satisfying the time requirements and resolving $U,F$. List all atoms $C_h$ of $\mathcal F_{d_v}$ outside $F$ with $m_h=\sigma(C_h)>0$. Call the atoms in $U$ positive and the others negative, using superscripts $+$ and $-$, respectively. Both lists are nonempty since $\sigma(F)<\min(p,1-p)$.

Choose $d'\ge2d_v$ with $G(d')$ at least the number of listed atoms. In each $C_h$, choose a subcylinder $V_h$ of a common depth $D_v^0\ge2d'$ and an eventually zero label in $V_h$. If the number of listed atoms is $l$, then
\[
 V:=\bigcup_h V_h,\qquad \lambda(V)=l\,2^{-D_v^0}.
\]
Given a finite family of positive measures absolutely continuous with respect to $\lambda$, we can therefore make the mass of $V$ arbitrarily small for all of them by increasing $D_v^0$. Fix this depth and the subcylinders. Put
\[
 \sigma':=\sigma\restriction F+\sum_h m_h\frac{\lambda\restriction V_h}{\lambda(V_h)}.
\]
Since $V_h\subset C_h$ and $V\cap F=\varnothing$, we have
\[
 \sigma'\restriction F=\sigma\restriction F,\quad
 \sigma'(C)=\sigma(C)\quad(C\in\mathcal F_{d_v}),\quad
 \sigma'(V)=1-\sigma(F)>1-\eta.
\]
In particular, $\sigma'(U)=p$, and the density remains a rational clopen step function.

Each list $(\mathbf1_{V_u^+})_u$ and $(\mathbf1_{V_w^-})_w$ defines a rule G array of rank one and arity one at $[d',D_v^0]$. Indeed, the cylinders are disjoint and the leakage is zero. The indicators are rank zero tests with usable start $D_v^0\ge2d'$, and for each mask the sum of the absolute values of its coefficients is at most $l\le G(d')$. Initially, put $D_v=D_v^0$. For the ordinary array at $[d_v,D_v]$, take the entries
\[
 B_{uw}:=\frac{1}{2}(m_w^-\mathbf1_{V_u^+}-m_u^+\mathbf1_{V_w^-})
\]
with the corresponding paired labels. Take the alternative array empty and put $W_v=\mathbf1_V$. Write
\[
 M_+:=\sum_u m_u^+=\sigma(U\setminus F),\qquad
 M_-:=\sum_w m_w^-=\sigma(U^c\setminus F).
\]
Both numbers are positive and rational, and $M_++M_-=1-\sigma(F)$. Since all the cylinders are disjoint,
\[
 \sum_{u,w}|B_{uw}|=
 \frac{M_-}{2}\sum_u\mathbf1_{V_u^+}
 +\frac{M_+}{2}\sum_w\mathbf1_{V_w^-}\le W_v.
\]
Whenever $B_{uw}(z)\ne0$, one coordinate of its label belongs to $I_{d_v}(z)$. Thus the leakage is zero.

For a rational mask $(b_{uw})$, put
\[
 \alpha_u:=\frac1{M_-}\sum_w b_{uw}m_w^-,
 \qquad
 \beta_w:=-\frac1{M_+}\sum_u b_{uw}m_u^+.
\]
Then $\alpha_u,\beta_w\in[-1,1]\cap\mathbb Q$. Let $\theta_+=\sum_u\alpha_u\mathbf1_{V_u^+}$ and $\theta_-=\sum_w\beta_w\mathbf1_{V_w^-}$. Since $a(1,1)=2$,
\[
 \sum_{u,w} b_{uw}B_{uw}
 =\tfrac12(M_-\theta_++M_+\theta_-)
 = M_-\widehat\theta_+ + M_+\widehat\theta_-
 \in\mathcal A_2(d_v,D_v).
\]
Here we used $u_2(\theta_\pm)=d'\ge2d_v$ and $M_++M_-\le1$. By the definition of $\sigma'$, we have $\sigma'(V_h)=m_h$. Consequently,
\[
 \sigma'(B_{uw})=\frac{1}{2}(m_w^-m_u^+-m_u^+m_w^-)=0.
\]
Taking all $b_{uw}=1$ and putting $\Phi_v:=\sum_{u,w}B_{uw}$, we get
\[
 \Phi_v=\tfrac12\bigl(M_-\mathbf1_U-M_+\mathbf1_{U^c}\bigr)W_v.
\]
Substituting the values of $M_+$ and $M_-$ yields
\[
 \begin{aligned}
  \Phi_v&=\frac12\bigl((1-\sigma(F))\mathbf1_U-\sigma(U\setminus F)\bigr)W_v,\\
 \left|\Phi_v-\tfrac12(\mathbf1_U-p)W_v\right|&\le\tfrac{\eta}{2}W_v.
 \end{aligned}
\]

Indeed, the difference in the last inequality is $\tfrac12\bigl(\sigma(U\cap F)-\sigma(F)\mathbf1_U\bigr)W_v$ before taking absolute values, and $\sigma(F)<\eta$.

\headnote{Passing to the forest.}
Let $D'$ be a subtree or a terminal slot in one of the roots $2,\ldots,k$. Denote by $d$ the number of its strict node ancestors and by $s_{D'}$ the start of its window. Write $W_{D'}$ for its envelope and $U_{D'}$ for its ordinary list, including the factors $1/R_m$ within $D'$. Let $V_{D'}$ be the union of the supports $V$ of its terminal slots. In particular, $0\le W_{D'}\le\mathbf1_{V_{D'}}$.

We prove the following assertion by induction on the height, beginning with the terminal slots. Suppose that $\sigma$ is an input probability as above and that $F$ is a clopen set such that
\[
\sigma(F)\leq\frac{d\eta}{k+1}.
\]
Then we can choose the data of $D'$ and an output probability $\sigma'$ of the same form such that
\[
\sigma'\restriction F=\sigma\restriction F,\quad
\sigma'(U)=\sigma(U)=p,\quad
\sigma'(C)=\sigma(C)\quad(C\in\mathcal F_{s_{D'}}).
\]
For any prescribed $\delta>0$, we also require
\[
\sigma'(W_{D'})\geq 1-\eta,\quad
\sum_{u\in U_{D'}}|\sigma'(u)|<\delta.
\]
Given a finite family of positive measures $\rho_j\in M(K)$ with $\rho_j\ll\lambda$ and tolerances $\alpha_j>0$, we require
\[
V_{D'}\cap F=\varnothing,\quad \rho_j(V_{D'})<\alpha_j\quad\text{for all $j$}.
\]
At a terminal slot, we have $d\leq k$, so $\sigma(F)<\eta$. All the assertions follow from the preceding construction. In particular, the new cylinders lie outside $F$, and the term $\sigma\restriction F$ in the formula for $\sigma'$ preserves the whole restriction to $F$.

Consider a node of code $m$ with $n=N_m$ copies and $R=R_m$ rounds. Let $\sigma_{0,b}:=\sigma$ for $1\leq b\leq n$. In round $a$, the slot $v=(a,b)$ takes $\sigma_{a-1,b}$ to $\sigma_{a,b}$. Its forbidden set is
\[
F_v:=F\cup\bigcup_{c<b}V_{(a,c)}.
\]
At slot $(a,c)$, we prescribe the measures $\sigma_{a-1,b}$ for $c<b\le n$, with tolerance $\eta/((k+1)n)$. All these copies are still unchanged in round $a$. In particular, when we come to $v=(a,b)$, we have
\[
 \sigma_{a-1,b}(V_{(a,c)})<\frac{\eta}{(k+1)n}
 \quad(c<b),\qquad
 \sigma_{a-1,b}\restriction F=\sigma\restriction F.
\]
The equality follows because $F$ was included in the forbidden set at each earlier update of copy $b$. It follows that
\[
\sigma_{a-1,b}(F_v)
\leq\frac{d\eta}{k+1}+\frac{(b-1)\eta}{(k+1)n}
<\frac{(d+1)\eta}{k+1}.
\]
We may therefore apply the induction hypothesis at depth $d+1$. In particular,
\[
\sigma_{a,b}\restriction F_v=\sigma_{a-1,b}\restriction F_v
\quad\Longrightarrow\quad
\sigma_{a,b}\restriction F=\sigma_{a-1,b}\restriction F.
\]
Since $V_v\cap F_v=\varnothing$, the sets $V_{(a,b)}$ are pairwise disjoint in each round. Hence
\[
 \sum_{b=1}^n W_{(a,b)}
 \le\sum_{b=1}^n\mathbf1_{V_{(a,b)}}\le1.
\]
This gives the required inequality in rule S. By prescribing the tolerance $\alpha_j/(Rn)$ for $\rho_j$ at each slot, we also obtain $\rho_j(V_{D'})\le\sum_v\rho_j(V_v)<\alpha_j$.

For slot $v=(a,b)$, take $\delta/(2n)$ as the tolerance for the ordinary list on its own output. The other current copies are known when we construct $v$. We include them among the prescribed measures and require their masses on $V_v$ to be less than $\delta/(2n)$. Let $\tau_{v,c}$ denote the state of copy $c$ immediately after slot $v$, so that
\[
\tau_{v,c}:=
\begin{cases}
\sigma_{a,c},&c\leq b,\\
\sigma_{a-1,c},&c>b.
\end{cases}
\]
For $c\ne b$, the envelope inequality implies
\[
\sum_{u\in U_v}|\tau_{v,c}(u)|\leq\tau_{v,c}(W_v)
\leq\tau_{v,c}(V_v)<\frac{\delta}{2n}.
\]
The same strict upper bound holds for $c=b$ by the choice of the tolerance on the output.

Every later slot starts after the end of $v$. Its starting algebra therefore contains the level sets of $W_v$ and all $u\in U_v$. By the induction hypothesis, each later update preserves the integrals of these functions. Thus
\[
 \sigma_{R,c}(w)=\tau_{v,c}(w)
 \qquad(w\in U_v\cup\{W_v\},\ 1\le c\le n).
\]
For the final average
\[
\sigma':=\frac{1}{n}\sum_{c=1}^n\sigma_{R,c},
\]
we obtain
\[
\sigma'(W_v)\geq\frac{1}{n}\tau_{v,b}(W_v)\geq\frac{1-\eta}{n},
\quad
\sum_{u\in U_v}|\sigma'(u)|
\leq\frac{1}{n}\sum_{c=1}^n\sum_{u\in U_v}|\tau_{v,c}(u)|<\frac{\delta}{2n}.
\]
The averages over the $n$ copies have already been taken in $\sigma'$. The definition of the array at the node gives each of its $Rn$ slots the weight $1/R$. Thus
\[
\sigma'(W_{D'})=\frac{1}{R}\sum_v\sigma'(W_v)\geq 1-\eta,
\quad
\sum_{u\in U_{D'}}|\sigma'(u)|
=\frac{1}{R}\sum_v\sum_{u\in U_v}|\sigma'(u)|<\frac{\delta}{2}.
\]
Every slot preserves the restriction to $F$ and the mass of $U$. Its start is at least $N_m=s_{D'}$, so it also preserves the masses of all sets in $\mathcal F_{s_{D'}}$. In particular,
\[
 \sigma'\restriction F
 =\frac{1}{n}\sum_{c=1}^n\sigma_{R,c}\restriction F
 =\frac{1}{n}\sum_{c=1}^n\sigma_{0,c}\restriction F=\sigma\restriction F.
\]
The same average preserves $\sigma(U)$ and the masses on $\mathcal F_{s_{D'}}$. This completes the induction.

Starting at $\nu$, we apply the induction to each root after the empty one, using the preceding output as the next input. We take $F=\varnothing$ and $\delta=1/k$ and require the root support to have mass less than $1/k$ for the root input. For a root $D'$ with input $\sigma$ and output $\sigma'$,
\[
 |\Lambda^{-1}b\sigma|_{U_{D'}}+|\Lambda^{-1}b\sigma'|_{U_{D'}}
 \le\frac{1}{\Lambda}\left(\sigma(V_{D'})+\sum_{u\in U_{D'}}|\sigma'(u)|\right)
 \le\frac{2}{k}.
\]
This verifies~\eqref{eq:3.3}. At every node, averaging over the $n$ copies yields~\eqref{eq:3.1} by linearity,
\[
 \frac{b\sigma'-b\sigma}{\Lambda}
 =\frac{1}{\Lambda n}\sum_{a=1}^R\sum_{c=1}^n
 (b\sigma_{a,c}-b\sigma_{a-1,c}).
\]
We verify~\eqref{eq:3.2}. For a slot $D'$ of a node of code $m$, let $\sigma,\sigma'$ be its input and output and put $v_*=(b\sigma'-b\sigma)/\Lambda$. If $D(\phi)<s_{D'}$, then $\widehat\phi$ is $\mathcal F_{s_{D'}}$-measurable. Thus the preservation of the masses on this algebra gives
\[
 v_*(\widehat\phi)=\Lambda^{-1}(\sigma'-\sigma)(\widehat\phi)=0.
\]
For the other inequality, let $v$ be the last terminal slot of $D'$, with $v=D'$ in case $D'$ itself is terminal. Once $\sigma'$ has been chosen, $v_*\in Z$ is fixed. By the decay following~\eqref{eq:2.4}, we can increase $D_v$ so that
\[
 \sup_{d(\phi)>D_v}|v_*(\widehat\phi)|\le N_m^{-4}.
\]
This changes neither $D_v^0$ nor the cylinders $V_h$ nor the measures. Both rank one arrays end at $D_v^0\le D_v$, so the same representations still belong to $\mathcal A_2(d_v,D_v)$. If several slots have the same last terminal slot, we may increase $D_v$ successively for all of them. Each increase preserves the inequalities already obtained. We use the final value of $D_v$ in the preceding record when evaluating the coding function at the next node.

We can now apply Lemma~\ref{lem:3.1} to the points in $\Lambda^{-1}Y$. For the final probability $\nu'$, we obtain
\[
 \|b\nu'-b\nu\|_Z\le\Lambda\xi_i,\quad \nu'(U)=p.
\]
Take the entire forest with the ordinary arrays and all signs positive. With $\Phi_v=W_v=0$ at the slots of the first root, put
\[
 \Phi:=\sum_v\omega_v\Phi_v,\quad W:=\sum_v\omega_v W_v.
\]
Rule S gives $0\le W\le1$. For $2\le g\le k$, let $W_g$ be the envelope of root $g$ and $\sigma_g$ its output. Since every later root preserves its integral, $\nu'(W_g)=\sigma_g(W_g)\ge1-\eta$. The first root has zero envelope. Consequently,
\[
 \begin{aligned}
 \nu'(W)&=\frac1k\sum_{g=2}^k\nu'(W_g)\ge\frac{k-1}{k}(1-\eta),\\
 \left|\Phi-\tfrac12(\mathbf1_U-p)W\right|
 &\le\sum_v\omega_v\left|\Phi_v-\tfrac12(\mathbf1_U-p)W_v\right|
 \le\tfrac{\eta}{2}W.
 \end{aligned}
\]
The second inequality follows from the estimates at the terminal slots. Since $|\mathbf1_U-p|\le1$, we have
\[
 \int_K|\Phi-\frac{1}{2}(\mathbf1_U-p)|\,d\nu'
 \le\frac{\eta}{2}+\frac{1}{2}(1-\nu'(W))\le\eta+\frac{1}{2k}.
\]
Recall that $\eta<1/(2s)$ and $\nu'(U)=p$. For all sufficiently large $i$, $\eta+1/(2k_i)<1/s$ and the actual start of $\Phi$ is at least $s$. Thus $b\nu'\in\mathcal O(U,s)$. Since $\|b\nu'-b\nu\|_Z\le\Lambda\xi_i\to0$, this proves density.

\headnote{The extreme points.}
Since $K$ has only countably many clopen subsets and $Y$ is complete, Baire's theorem implies that
\[
 Y_0:=\bigcap_{U,s}\mathcal O(U,s)
\]
is a dense $G_\delta$ in $Y$. Fix $b\mu\in Y_0$ and let $h\in L^1(\mu)$ with $b(h\mu)\in Z$. For a fixed nonempty proper clopen $U$, choose $\Phi_s$ as in~\eqref{eq:A.2} for each $s$. Since $a(2,2)=6$ and $d(\Phi_s)\ge s$, the decay following~\eqref{eq:2.4} gives
\[
 \left|\int_K h\Phi_s\,d\mu\right|
 =6\bigl|b(h\mu)(\widehat\Phi_s)\bigr|
 \le6\sup_{d(\phi)\ge s}|b(h\mu)(\widehat\phi)|\longrightarrow0.
\]
Put $g=(\mathbf1_U-\mu(U))/2$. We have $\|\Phi_s-g\|_{L^1(\mu)}<1/s$ and $\|\Phi_s-g\|_\infty\le2$. Splitting the integral over $\{|h|\le M\}$ and its complement, we obtain for every $M>0$
\[
 \left|\int h(\Phi_s-g)\,d\mu\right|
 \le\frac{M}{s}+2\int_{\{|h|>M\}}|h|\,d\mu.
\]
Letting first $s\to\infty$ and then $M\to\infty$, we conclude that
\[
 0=\frac{1}{2}\left(\int_U h\,d\mu-\mu(U)\int_K h\,d\mu\right).
\]
The same identity holds trivially for $U=\varnothing,K$. Since clopen sets determine a finite signed measure, we have $h\mu=(\int_K h\,d\mu)\mu$. Uniqueness of the Radon--Nikod\'ym derivative proves~\eqref{eq:A.1}. Suppose now that $b\mu$ is the midpoint of $b\mu_1,b\mu_2\in Y$. By linearity and injectivity of $b$,
\[
 \mu_1+\mu_2=2\mu,\quad 0\le\mu_j\le2\mu\quad(j=1,2).
\]
Since $b\mu_j\in Z$, we can apply~\eqref{eq:A.1} to $d\mu_j/d\mu$. For $j=1,2$, we obtain
\[
 \frac{d\mu_j}{d\mu}=c_j\quad\mu\text{-almost everywhere},\qquad
 c_j=\int_K\frac{d\mu_j}{d\mu}\,d\mu=\mu_j(K)=1.
\]
Thus $\mu_1=\mu_2=\mu$.
\end{proof}

\headnote{The weak-star closure of $Y$.}
Let $L=\overline Y^{w^*}$ in $X^{**}$. We verify the assertion in the introduction about preserved extreme points. Since $J^*Z^*$ is norm dense in $X^*$, the kernel of $J^{**}$ is zero. The set $L$ is weak-star compact and $J^{**}$ is weak-star continuous. In particular, its image is closed and
\[
 J^{**}L=\overline{JY}^{w^*}=b(\mathcal M_1).
\]
For the second equality, the proof of Proposition~\ref{prop:A.1} gives
$\mathcal D\subset JY\subset b(\mathcal M_1)$ and $\overline{\mathcal D}^{w^*}=b(\mathcal M_1)$ in $Z^{**}$.

The extreme points of $\mathcal M_1$ are the point masses. Indeed, if the support of $\mu$ contains two distinct points, some clopen set $U$ separates them. With $a=\mu(U)\in(0,1)$, we have the nontrivial decomposition
\[
 \mu=a\,\frac{\mu\restriction U}{a}
       +(1-a)\,\frac{\mu\restriction(K\setminus U)}{1-a}.
\]
Conversely, both probability measures in any proper convex decomposition of $\delta_t$ must be carried by $\{t\}$. Since $J^{**}$ and $b$ are injective and linear, they preserve extreme points in both directions on these sets. Hence
\[
 J^{**}(\ext L)=\{b\delta_t:t\in K\}.
\]
For each $t\in K$, we have $(b\delta_t)(\mathbf1_{I_s(t)})=1$ for all $s$. By the decay following~\eqref{eq:2.4}, the same evaluations tend to zero on every element of $Z$. Thus $J^{**}(\ext L)$ misses $Z$. Since $JY\subset Z$, we conclude that $Y\cap\ext L=\varnothing$.

We now apply~\eqref{eq:A.1} to the indicator of a clopen set.

\begin{corollary}\label{cor:A.2}
For a nonempty proper clopen $U$, there is no bounded linear map $P:X\to Z$ satisfying
\[
 P(b(f\lambda))=b(\mathbf1_U f\lambda)\quad(f\in L^1(\lambda)).
\]
\end{corollary}

\begin{proof}
By Proposition~\ref{prop:A.1}, we can choose $b\mu\in Y_0$ with $0<\mu(U)<1$, since this condition is open on $Y$ and holds at $b\lambda$. Choose probability densities $f_n$ such that $b(f_n\lambda)\to b\mu$ in $X$. If $P$ existed, we would have for every clopen $V$
\[
 P(b\mu)(\mathbf1_V)
 =\lim_n\int_{U\cap V}f_n\,d\lambda
 =\mu(U\cap V)=b(\mu\restriction U)(\mathbf1_V).
\]
Indeed, the first equality follows from the continuity of $P$, and the second follows from
\[
 \int_{U\cap V}f_n\,d\lambda
 =J(b(f_n\lambda))(\mathbf1_{U\cap V})
 \longrightarrow (b\mu)(\mathbf1_{U\cap V}).
\]
By Lemma~\ref{lem:2.1}\textup{(i)}, the clopen indicators span a norm-dense subspace of $Z^*$. Thus $b(\mathbf1_U\mu)=P(b\mu)\in Z$. By~\eqref{eq:A.1} with $h=\mathbf1_U$, the function $\mathbf1_U$ is constant $\mu$-almost everywhere. This contradicts $0<\mu(U)<1$.
\end{proof}

\section*{Index of notation}
\begingroup\small\renewcommand{\arraystretch}{1.16}\noindent\begin{tabular*}{\textwidth}{@{\extracolsep{\fill}}lll@{}}
\hline
\textbf{Symbol}&\textbf{Meaning}&\textbf{Section}\\ \hline
$K,\lambda$&Cantor space and fair product measure&\ref{sec:2}\\
$\mathcal F_s,I_s(z),[U]_q$&Cylinder algebra, atom and tuples meeting $U$&\ref{sec:2}\\
$a(r,q),\widehat\phi$&Normalizing factor and normalized scalar test&\ref{sec:2}\\
$d,D,u_l$&Actual start, end and usable start for rank $l$&\ref{sec:2}\\
$\mathcal A_l(s,D),G(s)$&Allowed combinations and coefficient in rule G&\ref{sec:2}\\
$R_m,N_m,\omega_v$&Rounds, slots per round and terminal weight&\ref{sec:2}\\
$k_i,L_i$&Number of roots and height after the first root&\ref{sec:2}\\
$b,J$&Maps from $M(K)$ into $Z^{**}$ and from $X$ into $Z$&\ref{sec:2}\\
$A_n,\epsilon_n$&Variation and error bounds in \eqref{eq:2.6}&\ref{sec:2}\\
$V_m,\xi_i$&Node increment and norm bound for one forest&\ref{sec:3}\\
$\mathcal H_{r,q},P_\rho$&Operator limits and projection onto the band of $\rho$&\ref{sec:4}\\
$e_t,\mu_t,\gamma_t$&Bidual point, approximant and singular measure&\ref{sec:5}\\
$\theta,S_t$&Common input measure and operator in Lemma~\ref{lem:5.2}&\ref{sec:5}\\
$\ell_q,\delta_q$&Rank and detection threshold at arity $q$&\ref{sec:6}\\
$h_t,h_{t,j},T_t$&Output measure, coordinate measures and operator&\ref{sec:6}\\
$B_{jB},L_{jB}$&Bound and weight for a coordinate and a cell&\ref{sec:6}\\
$O_B,O,\mathcal L_t(O)$&Cell sum, total envelope and integral in \eqref{eq:7.4}&\ref{sec:7}\\
$N,p_0$&Common depth and lower bound for the probability&\ref{sec:7}\\
$\mathcal G,\mathcal V$&Dense subset and relatively open set in Proposition~\ref{prop:7.2}&\ref{sec:7}\\
$D_{jB},Q(f)$&Remaining cell bound and finite vector of moments&\ref{sec:8}\\
$\mathcal R,A$&Affine maps restoring the full input in \eqref{eq:8.8}&\ref{sec:8}\\
$\psi_h,\kappa$&Functions and common lower bound in \eqref{eq:1.1}&\ref{sec:9}\\
$Y,Y_0$&Convex set and dense $G_\delta$ of extreme points&\ref{sec:A}\\ \hline
\end{tabular*}\endgroup

\section*{AI declaration}
Our interest in Problem~\ref{prob:A} dates back to 2011. During the preparation of this manuscript, the authors acknowledge the use of AI tools, including GPT-6.2 Astra and GPT-6.3 Astra, for drafting, proof revision and bibliographic checks. The authors take full responsibility for all mathematical content in the final manuscript.

\end{document}